\documentclass[english]{amsart}

\usepackage[all,cmtip]{xy}
\usepackage{hyperref}
\hypersetup{pdftitle={Jet estimates and canonical non-vanishing -- A survey},pdfauthor={Junyan Cao and Mihai Păun}}

\usepackage{xcolor}
\hypersetup{colorlinks=true,linkcolor=blue!45!black,citecolor=blue!45!black,urlcolor=blue!45!black}

\usepackage{geometry}
\usepackage{tikz, tikz-cd}
\usepackage{amsmath,amssymb,amscd,amsfonts}

\usepackage{babel}
\usepackage{mathrsfs}
\usepackage{amstext}
\usepackage{amsmath}
\usepackage{amsfonts}
\usepackage{latexsym}
\usepackage{ifthen}

\usepackage[all,cmtip]{xy}
\xyoption{all}
\usepackage{enumitem}
\setlist[enumerate]{label=(\thethm.\arabic*), before={\setcounter{enumi}{\value{equation}}}, after={\setcounter{equation}{\value{enumi}}}}

\renewcommand{\u}{\textbf{u}}
\renewcommand{\P}{\mathbb{P}}

\newcommand{\CC}{\mathbb{C}}
\newcommand{\Q}{\mathbb{Q}}

\renewcommand{\O}{\mathcal{O}}

\newcommand{\ep}{\varepsilon}
\renewcommand{\epsilon}{\varepsilon}

\renewcommand{\ker}{\mathrm{Ker} \,}

\renewcommand{\ge}{\geqslant}
\renewcommand{\le}{\leqslant}
\renewcommand{\leq}{\leqslant}
\renewcommand{\geq}{\geqslant}

\newcommand{\cod}{\mathrm{codim}}
\newcommand{\Div}{\mathrm{Div}}

\newcommand{\ddc}{dd^c}

\newcommand{\F}{\mathscr{F}}

\newcommand{\Supp}{\mathrm {Supp}}
\newcommand{\lct}{\mathrm {lct}}

\newcommand{\vol}{\mathrm{vol}}
\newcommand{\codim}{\mathrm{codim}}

\renewcommand{\F}{\mathscr{F}}

\newcommand{\pr}{\mathrm{pr}}

\renewcommand{\u}{\mathbf{u}}

\newcommand{\II}{\mathcal I}

\newcommand{\ord}{\operatorname{ord}}

\newtheorem{thm}{Theorem}[section]

\newtheorem{lemme}[thm]{Lemma}
\newtheorem{proposition}[thm]{Proposition}

\newtheorem{claim}[thm]{Claim}

\newtheorem{defn}[thm]{Definition}
\newtheorem{cor}[thm]{Corollary}

\newtheorem{remark}[thm]{Remark}

\usepackage{amssymb}

\numberwithin{equation}{thm}

\title{Jet estimates and canonical non-vanishing \\ --A survey--}
\author{Junyan Cao, Mihai P{\accent21 a}un}

\address{Université Côte d’Azur, CNRS, LJAD, France}
\email{junyan.cao@univ-cotedazur.fr}

\address{Universit\"at Bayreuth, Lehrstuhl Mathematik VIII, Germany}
\email{mihai.paun@uni-bayreuth.de}

\DeclareTextSymbolDefault{\textsection}{OMS}

\begin{document}

\maketitle

\section*{Introduction}

\noindent
The main purpose of this survey is to explain the following non-vanishing theorem from \cite[Theorem~9.6]{source}.

\begin{thm}[Non-vanishing theorem]\label{non-vanishing}
Let $X$ be a projective manifold of dimension $n$. Assume that
good log minimal models exist for projective log canonical pairs
of dimension at most $n-1$ with real boundary and pseudo-effective
adjoint divisor. If $K_X$ is pseudo-effective, then
$\kappa(X,K_X)\geq 0$.
\end{thm}

One of the remarkable features of the proof of
Theorem~\ref{non-vanishing} is the way in which it brings together
several aspects of the theory of positivity of line bundles.
Questions concerning the asymptotic behaviour of linear systems,
the geometry of covering families of subvarieties and the
singularities of closed positive currents turn out to be intimately
related in this context.

Before entering into the details, we would like to explain the
main ideas of the proof and the role played by each of its
ingredients.

\medskip

\noindent\textbf{I. A criterion for finding null directions of $K_X$}

Suppose that $K_X$ is pseudo-effective and that it is not big.
A natural approach to the abundance conjecture is to identify
the directions in which the positivity of $K_X$ degenerates.
Ideally, one would like to exhibit a covering family of
subvarieties of $X$ such that the restriction of $K_X$ to a
general member $V$ of the family is numerically trivial.
From an analytic point of view, given a closed positive current
$T\in c_1(K_X)$, a closely related problem is to find a covering
family as above for which
\[
T|_{V\cap X_0}=0
\]
on some nonempty Zariski open subset $X_0\subset X$.

The difficulty is that the failure of bigness is an asymptotic
property, whereas the existence of such a family constitutes a
rather precise geometric statement. An important step in the
proof is to bridge these two aspects of the problem.

The criterion established in Theorem~\ref{prop:curve} can be
stated as follows. Fix an ample line bundle $A_X$ on $X$. Assume
that, for each positive integer $k$, there exists a covering
family of curves on $X$ whose general member $C_k$ satisfies
\begin{equation}\label{curvecriteria}
g(C_k^\nu)\leq M,
\qquad\text{and}\qquad
\lim_{k\to+\infty}
\vol_{X\mid C_k}\left(K_X+\frac{1}{k}A_X\right)=0,
\end{equation}
where $M$ is a constant independent of $k$. Here $C_k^\nu$
denotes the normalisation of $C_k$, $g$ its genus, and
$\vol_{X\mid C_k}$ the restricted volume along $C_k$.
Then for each positive current $T\in c_1 (K_X)$, there exists 
a nonempty Zariski open set $X_0\subset X$ such that
\[
 T|_{C_k\cap X_0}=0
\]
for almost every member of the covering family for $k\gg 1$.

It is worth stressing that the curves $C_k$ are allowed to
vary with $k$, and that no uniform bound on their degrees with
respect to $A_X$ is required. The uniform bound on their genera
is, on the other hand, an essential ingredient of the argument.
The proof of the above criterion is based on the ACC property for closed positive currents established in Section~\ref{sec:acc}, which enables us to pass from the asymptotic vanishing in \eqref{curvecriteria} to the exact
vanishing of the restriction of $T$.

Once such a covering family of curves has been obtained, the
web construction in Section~\ref{sec:web} yields an algebraic
quotient of $X$ whose fibres contain the chains of curves
belonging to the family and whose vertical directions are
annihilated by $T$ on a suitable Zariski open subset of $X$.

\medskip

\noindent\textbf{II. Reductions}

Before addressing the construction of the covering curves, it
is useful to dispose of a few cases in which the geometry of
$X$ already provides sufficient information to conclude.

For example, if the irregularity $q(X)$ is positive, the
Albanese map, together with the results concerning Iitaka's
$C_{m,n}$ conjecture, yields $\kappa(X)\geq 0$.
We refer to Section~\ref{sec:nonvanishing} for the details.

Suppose next that $X$ admits a covering family of proper
subvarieties whose general member is not of general type after
desingularisation. Denote by $V$ a desingularisation of such a
member. Since $K_V$ is pseudo-effective, the abundance hypothesis
in dimensions strictly smaller than $n$ allows us to obtain,
by considering the Iitaka fibrations of the members of the
family, a covering family of subvarieties of numerical dimension
zero. Passing to the quotient generated by chains of these subvarieties, we can show that a general quotient fibre still has numerical dimension zero. When the base is positive-dimensional, we can then apply \cite[Corollary~4.5]{GL13}. When the quotient is a point, the support theorem for currents gives the desired conclusion directly.

We may therefore assume throughout the remaining part of the
argument that $q(X)=0$ and that the general member of every
covering family of positive-dimensional proper subvarieties of
$X$ is of general type after desingularisation.
At first sight, the latter assumption might seem to make the
search for null directions of $K_X$ particularly difficult.
As we shall see, it is precisely this assumption that makes
available the uniformity results needed in the construction
of the covering curves.

\medskip

\noindent\textbf{III. Where do the covering curves come from?}

We now come to the main geometric construction in the proof
of Theorem~\ref{non-vanishing}. Under the assumptions of
Part~II, our aim is to produce covering families of curves
satisfying the two conditions in \eqref{curvecriteria}.

The starting point is a classical observation concerning the
local positivity of a big line bundle. A large volume ensures
the existence of sections vanishing to high order at a given
point. If, at the same time, the Seshadri constant at that
point is small, the vanishing of these sections must persist
along a positive-dimensional subvariety through the point.
This principle provides a natural way of constructing
subvarieties along which the positivity of the line bundle
is relatively small.

The main difficulty in applying this observation to our
situation is to find a line bundle for which the volume and
the moving Seshadri constant can be controlled independently.
A particularly ingenious idea of \cite{source} is to perform
the construction on the projective bundle
\[
Z_X=\P\!\left(
\pr_1^*\O_X(K_X)\oplus\pr_2^*\O_X(K_X)
\right)\longrightarrow X\times X,
\]
where $\pr_i\colon X\times X\to X$ denotes the $i$-th
projection.

Fix a small positive constant $\ep_0$ and choose $r(t)$ such
that
\[
\lim_{t\to 0^+}
r(t)\cdot\vol^{\frac{1}{n}}(K_X+tA_X)=\ep_0.
\]
For a positive integer $q$, consider the class
\[
M:=r(t)\left(
p_1^*(K_X+tA_X)+p_2^*(K_X+tA_X)
\right)+\mathcal{O}_{Z_X}(q),
\]
where $p_i\colon Z_X\to X$ is the composition of the bundle
projection with $\pr_i$. By construction, for fixed $q$ and
$t\to 0^+$, we have
\[
\vol(M)\sim C_n q\cdot\ep_0^{2n}.
\]

The interest of this construction lies in the rather different
behaviour of the two measures of positivity mentioned above.
Indeed, while the volume of $M$ can be made arbitrarily large
by increasing $q$, its moving Seshadri constant at a general
point is bounded above by $2n+2$, independently of $q$, provided
that $t$ is sufficiently small. This is the main result of Section~\ref{section:wronskian}. Its geometric content is quite natural. The contribution of
$\mathcal{O}_{Z_X}(q)$ to the positivity of $M$ along the
fibres of the projective bundle increases with $q$. Since
$K_X$ is not big, one expects that this additional positivity
cannot improve the separation of jets in all directions.
Making this intuition precise is one of the main difficulties
of the proof.

The argument in Section \ref{section:wronskian} consists in showing that, if the sections of
sufficiently divisible multiples of $M$ were able to separate
jets of too high an order at a general point of $Z_X$, their
Wronskian would give rise to a section on $X$ whose order of
vanishing exceeds the scalar bound established in
Section~\ref{section:scalar}. The corresponding estimate in
\cite{source} is obtained by a characteristic-$p$ argument.
Here we give a transcendental proof based on a Wronskian
construction.

We now fix $q$ sufficiently large so that
\[
q\cdot\ep_0^{2n}\gg 2n+2.
\]
The large volume of $M$ provides sections vanishing to high
order at a prescribed general point of $Z_X$, while the upper
bound on its moving Seshadri constant forces these sections
to vanish simultaneously along a positive-dimensional
subvariety through that point. By allowing the marked point
to vary, we obtain the covering family of centres constructed
in Section~\ref{section:centres}.

There remains a substantial difficulty. The centres obtained
in this way lie on $Z_X$, their dimension is a priori unknown,
and their geometry may vary as $t$ tends to zero. We need to
extract from them curves on $X$ for which both estimates in
\eqref{curvecriteria} hold simultaneously.

This is where the degree and adjunction estimates for the
centres in Section \ref{section:centres} come into play. By considering their images under the
two projections to $X$ and using the effective birationality
results of \cite{hmx}, we obtain covering families of curves
$C_t$ on $X$ such that both
\[
g(C_t^\nu)
\qquad\text{and}\qquad
\vol_{X\mid C_t}\bigl(r(t)(K_X+tA_X)\bigr)
\]
are bounded independently of $t$.

At this point the choice of the normalising factor $r(t)$
becomes apparent. Since $K_X$ is not big, we have
$r(t)\to+\infty$ as $t\to 0^+$. By homogeneity of the
restricted volume along curves, we obtain
\[
\vol_{X\mid C_t}(K_X+tA_X)
\leq \frac{C}{r(t)}
\longrightarrow 0.
\]
Taking $t=1/k$, we obtain precisely the two estimates required
in \eqref{curvecriteria}.

We first carry out this part of the argument in
Section~\ref{nefcase} under the additional assumption that
$K_X$ is nef. In this setting, the main geometric ideas of
the construction are particularly transparent. The general
case, in which one also has to deal with the singularities
of the relevant linear systems, is treated in
Section~\ref{section:jet}.

\medskip

\noindent\textbf{IV. Key tools used in Part III}

For the convenience of the reader, we briefly recall some of
the main results and techniques underlying the construction
described above.

\begin{itemize}

    \item The technique of differentiating sections with
    respect to a moving marked point, which plays a central
    role in the construction of the covering family of centres,
    goes back to the fundamental work of Ein, K\"uchle and
    Lazarsfeld \cite{EKL}.

    \item We make extensive use of the fundamental results
    of Siu and Demailly in the theory of closed positive
    currents, in particular in order to study the singularities
    of the currents associated with the linear systems
    occurring in the proof.

    \item Adjunction for the resulting centres relies on the
    work of Fujino and Hashizume \cite{FH23}.

    \item A dlt-type extension theorem is used to establish
    the bigness of certain adjoint bundles, cf.\
Theorem~\ref{prop:signed}. The proof of the corresponding
    result in \cite{source} relies on a formal extension
    argument. Here we give an analytic proof using
    Ohsawa--Takegoshi-type extension techniques, as developed
    in \cite{CP26}.

    \item Special termination with scaling, in the form of
    \cite[Proposition~6.9]{source}, is also used in the proof of
    Theorem~\ref{prop:signed}. The argument on the components of
    the reduced boundary goes back to Birkar \cite[Lemma~3.6]{Bir10}.

    \item Once the bigness of these adjoint bundles has been
    established, the effective log birationality theorem of
    Hacon, McKernan and Xu \cite{hmx} provides the uniformity
    needed to bound the genera of the resulting covering
    curves.

\end{itemize}

\medskip

\noindent\textbf{V. About this survey.}
As already mentioned, the overall strategy of the proof
presented here is due to \cite{source}. In writing this
survey, we have tried, as far as possible, to adopt what
might be called a ``positive'' approach to the various
steps of the argument. By this we mean that we have sought
to formulate and prove directly the geometric statements
underlying the proof, avoiding arguments by contradiction
whenever possible.

Our motivation for doing so goes somewhat beyond a matter
of exposition. Several of the intermediate results have a
natural formulation which is independent of the
non-vanishing problem. We believe that by isolating these
statements, and by making explicit the hypotheses under
which they hold, one can better appreciate both the scope
of the methods introduced in \cite{source} and their
potential applications to other questions in complex and
algebraic geometry.

\medskip

\noindent\textbf{VI. AI disclosure.} The preparation of this survey has benefited considerably from a sustained mathematical dialogue with OpenAI’s ChatGPT. Several arguments have been clarified, simplified or developed in the course of these exchanges. The authors assume full responsibility for the contents of the present article.

\tableofcontents

\part{Preliminaries}\label{part:preliminaries}

\section{Positive currents and algebraic webs}\label{sec:preliminaries}

We recall the properties of closed positive $(1,1)$-currents that will be used in the proof.

\subsection{ACC properties for positive currents}\label{sec:acc}

Let $X$ be a compact Kähler manifold and let $T \geq 0$ be a closed positive $(1,1)$-current on $X$. One important result, due to Y.-T. Siu, is the following decomposition theorem.

\begin{thm}
The current $T$ can be decomposed as
$$T= \sum_{i=1}^\infty a_i [D_i] + T_{\rm res} ,$$
where the first term is a possibly infinite sum over distinct prime divisors, $a_i=\nu_{D_i}(T)>0$, and $T_{\rm res}\geq0$ has zero generic Lelong number along every divisor. Equivalently, for $c>0$ the set $E_c(T_{\rm res})=\{x:\nu_x(T_{\rm res})\geq c\}$ has codimension at least two.
\end{thm}

In this article, a prime divisor $E$ over $X$ means that $E$ is a prime divisor on a smooth birational model $\pi:X'\to X$. We set
\[
 \nu_E(T) :=\nu_E(\pi^*T),\qquad
 A_X(E) :=1+\ord_E(K_{X'/X}).
\]
Here $\nu_E(\pi^* T)$ is the Lelong number of $\pi^* T$ at a generic point of $E$ and $A_X(E)$ is called the log discrepancy. In particular, if $E$ is a prime divisor on $X$, we have $A_X(E)=1$.
\medskip

\noindent Despite its simplicity, the following ACC property of a fixed positive current plays a key role in what follows.

\begin{proposition}\cite[Lemma 6.5]{source}
\label{prop:acc}
Let $X$ be a compact Kähler manifold and let $T \geq 0$ be a fixed closed positive $(1,1)$-current on $X$.
For every fixed constant $M>0$, the set
\begin{equation}\label{accset}
 \{\nu_E(T): E\text{ a prime divisor over }X,\ A_X( E) \leq M\}
\end{equation}
contains no infinite strictly increasing sequence.
\end{proposition}

\begin{proof}
Let $E$ be a prime divisor over $X$. We first show that
\begin{equation}\label{eq:skoda}
 \nu_E( T)\leq A_X(E)\nu_x(T) \qquad\text{for every } x \in \pi (E).
\end{equation}
Indeed, we consider a smooth birational model $\pi: X' \to X$ and let $E$ be a prime divisor on $X'$.  By Skoda's integrability theorem, we know that for every $t >0$, if $ t\nu_x(T)<1$, then we have
$$t\nu_E(\pi^* T) < A_X(E) .$$
Indeed, after pullback the Jacobian contributes order $A_X(E)-1$ along $E$. Letting $t$ increase to $1/\nu_x(T)$ gives \eqref{eq:skoda}. When $\nu_x(T)=0$, one may take $t$ arbitrarily large.
\medskip

We prove the proposition by induction on $\lfloor M\rfloor$. The proposition is trivial if $M<1$. We suppose by induction that the proposition holds for $\lfloor M\rfloor -1$.
Suppose, for a contradiction, that there exists a sequence of prime divisors $\{E_j\}_{j=1}^\infty$ over $X$ such that $\nu_{E_j}(T)$ is strictly increasing and $A_X (E_j) \leq M$ for every $j$. Here $E_j$ is a prime divisor on a smooth birational model $\pi_j: X_j \to X$. By discarding finitely many terms,  we have
$$\nu_{E_j}(T) > c \qquad\text{ for every } j$$
for some constant $c>0$.
By \eqref{eq:skoda}, we have
$$
 \cup_{j=1}^{+\infty} \pi_j (E_j) \subset \left\{x\in X: \nu_x(T)\geq \frac{c}{M}\right\}.
$$
A fundamental result of Siu shows that $\{x\in X: \nu_x(T)\geq \frac{c}{M}\}$ is a proper analytic subset in $X$.
By passing to some subsequence, we can suppose that $\cup_{j=1}^{+\infty} \pi_j (E_j)$ is contained in an irreducible component $Z$ of $\{x\in X: \nu_x(T)\geq \frac{c}{M}\}$. There are two possible cases:

If $\cod Z\geq 2$, let $\pi: X' \to X$ be a principalization of $\mathcal{I}_Z$ and set $\pi^* \mathcal{I}_Z =\mathcal{O}_{X'} (-\sum m_i F_i)$ for exceptional primes $F_i$ and positive integers $m_i$.
For each \(j\), we take a common resolution \(Y_j\) with maps
\(p_j:Y_j\to X_j\) and \(q_j:Y_j\to X'\), and let \(E'_j\) be the
strict transform of \(E_j\). The discrepancy transformation rule gives
\[
 A_{X'}(E'_j)
 = A_X(E_j)-\ord_{E'_j}(q_j^*K_{X'/X})\leq M-1 .
\]
Indeed, \(q_j(E'_j)\) lies in $\bigcup_i F_i$, and every prime
in that support has coefficient at least one in \(K_{X'/X}\).
Moreover, we have $\nu_{E'_j} (\pi^* T)= \nu_{E_j} (T)$.
By induction on $X'$ with respect to $\lfloor M\rfloor -1$, $\{\nu_{E'_j} (\pi^* T)\}_{j}$ cannot be an infinite strictly increasing sequence. We obtain a contradiction.

If $\cod Z=1$, we consider the decomposition
\[
 T=a[Z]+ \widetilde{T} \qquad \text{where }  \widetilde{T}\geq 0,\qquad \nu_Z(  \widetilde{T})=0.
\]
Let $\lct_X (Z)$ be the log canonical threshold of $Z$ in $X$.
We have
\[
 \lct_X (Z) \cdot \ord_{E_j}(Z) \leq A_X(E_j)\leq M .
\]
Thus the integers $\ord_{E_j}(Z)$ are uniformly bounded.
After passing to some subsequence, we can assume $\ord_{E_j}(Z)$ is constant. Then the sequence
\[
 \nu_{E_j}(\widetilde T)=\nu_{E_j}(T)-a\ord_{E_j}(Z)
\]
is still a positive strictly increasing sequence. We can thus assume that
$$\nu_{E_j}( \widetilde{T}) \geq c' $$
for every $j \geq N$, where $c'>0$ and $N\in\mathbb N^*$ is some large constant. As $\nu_Z( \widetilde{T})=0$, the centers
$$
\cup_{j\geq N} \pi_j(E_j) \subset Z\cap\{x:\nu_x( \widetilde{T})\geq c'/M\}.
$$
lie in a subvariety of codimension at least two.
By applying the preceding case, we obtain a contradiction.
\end{proof}
\medskip

\noindent As an application, we have the following statement, which will be extensively used here.
\begin{cor}\label{cor:exactzero}
Let $T$ be a fixed closed positive \((1,1)\)-current on a compact Kähler manifold $X$.
We fix a constant $c\in \mathbb R^+$, a constant $M>0$ and a constant $N\in\mathbb N$. Then there exists a constant $\ep_0 >0$ depending on \(T,c,M,N\), such that if
\begin{equation}\label{eq:gapabstract}
\sum_{i=1}^{N}
 m_{i} \cdot \nu_{E_{i}}(T) \in [c-\ep_0, c],
\end{equation}
for some primes $E_{i}$ over $X$ with $A_X (E_i) <M$ and some $m_i\in\mathbb N \cap [0, M]$,
then we have
$$c =\sum_{i=1}^{N}
 m_{i}\nu_{E_{i}}(T) .$$
\end{cor}
\begin{proof}
Suppose, for a contradiction, that there exists a sequence
$$\sum_{i=1}^{N}
 m_{i,k} \cdot \nu_{E_{i,k}}(T) < c$$
and
$$\lim_{k\to +\infty} \sum_{i=1}^{N}
 m_{i,k} \cdot \nu_{E_{i,k}}(T) =c. $$
Pass to a subsequence on which each integer weight \(m_{i,k}\)
is constant. Proposition~\ref{prop:acc}, applied successively to
the finitely many indices \(i\), gives a subsequence on which all
\(\nu_{E_{i,k}}(T)\) are nonincreasing. The weighted sums are then
nonincreasing. As the limit equals $c$, we know that
$$\sum_{i=1}^{N}
 m_{i,k} \cdot \nu_{E_{i,k}}(T) =c$$
 for $k$ large enough. We thus obtain a contradiction.
\end{proof}

\subsection{Duality and the movable cone}

Let $X$ be a projective manifold of dimension $n$. Let $N^1 (X) := H^{1,1} (X,\mathbb Q) \otimes_{\mathbb Q} \mathbb R$ and $N^{n-1} (X) := H^{n-1,n-1} (X,\mathbb Q) \otimes_{\mathbb Q} \mathbb R$ be the real spaces of numerical divisor and curve classes, respectively.
Let $\overline{\rm Eff} (X) \subset N^1 (X)$
be the closure of the cone generated by effective divisors in $X$. Let $\overline{\rm Mov}_{NS} (X) \subset N^{n-1} (X)$ be the dual cone of $\overline{\rm Eff} (X)$.
\medskip

\noindent We recall the following result.

\begin{thm}\cite{bdpp}
Let $X$ be a projective manifold. Then $\overline{\rm Mov}_{NS} (X)$ is the closure of the cone generated by mobile curves in $X$.
\end{thm}

\noindent The definition of the inverse image of a movable class  for a birational morphism is as follows.

\begin{defn}\label{pullbackdefn}
Let $\pi:X'\to X$ be a birational morphism of smooth projective $n$-folds. For $\gamma\in N^{n-1}(X)$ define $\pi^*\gamma\in N^{n-1}(X')$ by
\[
 (\pi^*\gamma)\cdot\alpha=\gamma\cdot\pi_*\alpha
 \qquad(\alpha\in N^1(X')).
\]
In particular, for  an exceptional divisor $D\subset X'$, we have $(\pi^* \gamma) ([D])=0$.
\end{defn}

The pullback preserves movability.

\begin{proposition}\label{pullback}
Let $X$ be a projective manifold and let $\pi: X' \to X$ be a smooth modification. Let $\gamma \in \overline{\rm Mov}_{NS} (X)$. Then $\pi^* \gamma \in \overline{\rm Mov}_{NS} (X')$.
\end{proposition}
\begin{proof}
The pushforward of an effective divisor is effective or zero. The assertion follows by continuity and duality.
\end{proof}

We recall here also the Khovanskii--Teissier inequality.

\begin{proposition}
Let $X$ be a projective manifold of dimension $d$.
Let $H,Q$ be two nef class and $Q$ is big.
We have
\begin{equation}\label{mixed}
 H^jQ^{d-j}\le
 \left(\frac{HQ^{d-1}}{Q^d}\right)^jQ^d
 \qquad(0\le j\le d).
\end{equation}
\end{proposition}

\subsection{Restricted volume}\label{restricvol}

Let $X$ be a projective manifold and let $L$ be a big $\mathbb Q$-line bundle on $X$. Let $C$ be a
curve which is not contained in the augmented base locus of $L$.
We define the restricted volume as
\begin{equation}\label{eq:resvol}
 \vol_{X\mid C}(L)=\limsup_{k\to\infty}\frac1k
 \dim\operatorname{Im}\bigl(H^0(X,kL)\longrightarrow H^0(C,kL|_C)\bigr),
\end{equation}
where the degrees $k$ are sufficiently divisible.

If $L$ is nef and $C$ is not contained in the augmented base locus of $L$, we have the following formula \cite[Cor 2.17]{ELMNP} to calculate the restricted volume
\begin{equation}\label{degreeint}
 \vol_{X\mid C}(L) = \vol (L |_C) =C\cdot L .
\end{equation}
For the general formula in terms of asymptotic multiplier ideals, see \cite[Thm 2.13]{ELMNP} for a precise formula.

\subsection{Algebraic webs}
\label{sec:web}

In the proof of the covering-curve criterion, we shall obtain a family of curves along which a canonical current has purely divisorial restriction. In other words, away from the divisorial contribution, the current vanishes along these curves. Several members of a covering family may pass through a general point. Slicing the parameter space leaves finitely many through such a point and gives an algebraic web. We shall show that the closures of the sets reached by chains of its members are the general fibres of a rational quotient, and that on a dense open set the current annihilates every tangent direction to these fibres.
\smallskip

\noindent {\bf Construction of the web.}
Start with a covering family of integral $d$-dimensional subvarieties
of a projective manifold $B$ of dimension $b$. Let
$T$ be an irreducible parameter space of the covering family and write its incidence as
\[
 \mathcal V\subset B\times T,\qquad
 p:\mathcal V\longrightarrow T,\qquad
 a:\mathcal V\longrightarrow B,
\]
where $a$ is dominant and the general fibre of $p$ is geometrically
integral of dimension $d$, $1\leq d\leq b$.
Now we choose $\dim\mathcal V-b$ general hyperplane sections of a projective completion of
$T$, and let $T'\subset T$ be their intersection. With
\[
 \mathcal V'=\mathcal V\times_T T',\qquad
 p':\mathcal V'\to T',\qquad a':\mathcal V'\to B,
\]
we have
\[
 \dim T'=b-d,\qquad \dim\mathcal V'=b,
 \qquad a'\text{ dominant and generically finite}.
\]
Indeed, the general fibre of $a$ has dimension $c=\dim\mathcal V-b$, and its
intersection with a general parameter slice consists of finitely
many points. The general $p'$-fibre still has dimension $d$.

Resolve the projective closures of the incidence and parameter spaces and the induced rational parameter map. We obtain the diagram
\[
\begin{tikzcd}
\widehat{\mathcal V} \arrow[r, "\widehat a"] \arrow[d, "\widehat p"'] & B \\
\widehat T &
\end{tikzcd}
\]

Let $H\subset\widehat T$ be a Zariski open subset over which $\widehat p$ is smooth. Let $B_0\subset B$ be a nonempty Zariski open subset such that
$\widehat a^{-1}(B_0)\to B_0$ is finite étale and
$\widehat a^{-1}(B_0)\subseteq\widehat p^{-1}(H)$.
The latter condition is achieved by removing the image of
$\widehat p^{-1}(\widehat T\setminus H)$, which is closed by
properness and has dimension less than $b$. Set
$U=\widehat a^{-1}(B_0)$, $e=\widehat a|_U$ and $\rho=\widehat p|_U$. We obtain the following diagram
\begin{equation}\label{diagramadd}
\begin{tikzcd}
U \arrow[r, "e"] \arrow[d, "\rho"'] & B_0 \\
H &
\end{tikzcd}
\end{equation}
Here $e\colon U\to B_0$ is finite étale, and
$\rho\colon U\to H$ is smooth of relative dimension $d$.

\medskip

We now consider the set
\[
 \mathcal W_x=\bigl\{de_u(T_{U/H,u}):u\in e^{-1}(x)\bigr\}
 \subset\operatorname{Gr}(d,T_{B,x})
\]
and the coherent subsheaf generated by $\mathcal W_x$ as
\[
 \mathcal G=\operatorname{Im}\left(
 e_*T_{U/H}\xrightarrow{de}e_*e^*T_{B_0}
 \simeq(e_*\mathcal O_U)\otimes T_{B_0}
 \xrightarrow{\operatorname{Tr}_e\otimes1}T_{B_0}
 \right).
\]
Since $\mathcal G$ need not be involutive, we consider its Lie closure.
Let $\mathcal L\subset T_{B_0}$ be the $\mathcal O_{B_0}$-module
generated by $\mathcal G$ and all iterated Lie brackets of its local sections. It is coherent by noetherianity on affine charts.
The identity
\[
 [fv,gw]=fg[v,w]+f\,v(g)w-g\,w(f)v
\]
shows that $\mathcal L$ is involutive. We consider the saturation of $\mathcal L$ in $T_B$ and denoted it by $\F$. After shrinking $B_0$, we may assume that $\F|_{B_0}=\mathcal L\subset T_{B_0}$ is a subbundle of rank $r$.
Thus $\F$ is the smallest saturated involutive subsheaf containing
the web directions, and on $B_0$ it is locally free and is closed by Lie brackets.

\medskip

In the remainder of this subsection, we prove the following proposition.

\begin{proposition}[Algebraic integrability and the web quotient]
\label{prop:web}
There is a dominant rational map with connected general fibre $q:B\dashrightarrow Q$ to an irreducible projective variety, with
\[
 \dim Q=b-r,\qquad \ker(dq)=\F
\]
on a nonempty Zariski open subset of $B$.
\end{proposition}

The construction in Proposition~\ref{prop:web} is related to the classical theory of quotients by algebraic relations developed by Campana \cite{Cam81,Cam92} and Koll\'ar \cite{Kol96}.
Following an argument similar to that of \cite[Proposition 4.4]{Hwa17}, we first establish the algebraic
integrability of $\F$ and the closure of the locus swept by chains
of web members coincides with the leaves of $\F$.
For the existence of the rational quotient, it follows from the standard
construction of the space of leaves of an algebraically integrable
foliation, for example \cite[Lemma 3.2]{AD13}.

\smallskip

\noindent \paragraph{\bf Chain correspondences}
Put
\[
 R=U\times_HU,\qquad
 s_R=e\circ\pr_1:R\to B_0,\qquad
 t_R=e\circ\pr_2:R\to B_0.
\]
Define the $k$-step correspondences by
\[
 R^{[0]}=B_0,\quad R^{[1]}=R,\qquad
 R^{[k+1]}=R^{[k]}\times_{t_k,B_0,s_R}R,
\]
with endpoint maps
\[
 s_{k+1}=s_k\circ\pr_1,\qquad
 t_{k+1}=t_R\circ\pr_2.
\]
The points reached from $x$ in $k$ steps form
\begin{equation}\label{eq:endpoints}
 E_k(x)=t_k\bigl(s_k^{-1}(x)\bigr).
\end{equation}
Here $s_0=t_0=\operatorname{id}_{B_0}$. Since the diagonal of
$U\times_HU$ allows stationary steps, $E_k(x)\subset E_{k+1}(x)$.

\begin{lemme}[Constructibility and dimension]
\label{lem:chain}
For $x\in B_0$, let $L_x$ be the connected analytic leaf of
$\F$ through $x$. Then for every $k\geq0$,
\[
 E_k(x)\text{ is constructible},\qquad
 E_k(x)\subset L_x,\qquad
 \dim\overline{E_k(x)}\leq r.
\]
\end{lemme}
\begin{proof}
The first assertion follows from Chevalley's theorem. The image of
any connected $\rho$-fibre is tangent to $\F$, hence lies in one
leaf; induction on $k$ gives the second assertion. For the third,
take a smooth irreducible open $O$ in any component of
$\overline{E_k(x)}$ with $O\subset E_k(x)$. In a Frobenius chart,
$L_x$ meets at most countably many plaques, so the holomorphic
transverse coordinate map on $O$ has countable image and is constant.
Thus $\dim O\leq r$.
\end{proof}

The dimension bound allows us to choose a chain component of maximal
dimension. We show that one further step leaves this component invariant
under every direction of the web.
\medskip

\noindent \paragraph{\bf Maximal chain components}
\begin{lemme}[Algebraic leaf closures]
\label{lem:maximal}\label{algleaf}
For every $x\in B_0$, the closure $V_x=\overline{L_x}$ is an
irreducible algebraic variety of dimension $r$, and $L_x$ contains
an analytic open subset of $V_x$.
\end{lemme}
\begin{proof}
Among the components of the closures \(\overline{E_k(x)}\), choose
one \(V\) of maximal dimension \(m\). Lemma~\ref{lem:chain} gives \(m\leq r\).
There is a nonempty smooth Zariski open
$O\subset V\cap B_0$ such that $O\subset E_k(x)$.

Put $U_O=U\times_{B_0}O$. For each connected component
$A\subset U_O$, which is irreducible and finite \'etale over $O$,
form
\[
 Z_A=A\times_HU,\qquad
 \pi_A:Z_A\to A,\qquad
 \tau_A:Z_A\to B_0,\quad(a,u)\mapsto e(u).
\]
The morphism $\pi_A$ is smooth with geometrically integral
fibres, hence $Z_A$ is irreducible. Moreover,
\[
 e(A)=O\subset\tau_A(Z_A)\subset E_{k+1}(x).
\]
Writing $W_A=\overline{\tau_A(Z_A)}$, maximality of $m$ gives
\[
 V\subset W_A\subset\overline{E_{k+1}(x)},
 \qquad \dim W_A\leq m=\dim V;
 \qquad W_A=V.
\]
Thus the endpoint map $\tau_A$ takes values in $V$. At $(a,a)\in Z_A$,
differentiation along $\pi_A$ yields
\[
 de_a(T_{U/H,a})\subset T_{V,e(a)}.
\]
All $a\in e^{-1}(y)$ occur, so $\mathcal G$ is tangent to $V$
on $O$. Its local sections preserve the reduced ideal
$\mathcal I_V$, as do their Lie brackets. Since
$\F|_{B_0}=\mathcal L$, we obtain $\F|_O\subset T_V|_O$.
Therefore $r\leq m$, whence $m=r$.

For $y\in O$, the $r$-dimensional leaf $L_y=L_x$ contains an
analytic open subset of $V$ near $y$. As $L_x$ is connected,
the inverse image of the analytic set $V\cap B_0$ in $L_x$
contains an open subset and hence equals $L_x$. Consequently
$L_x\subset V$ and $\overline{L_x}=V$.
\end{proof}

\begin{proof}[Proof of Proposition~\ref{prop:web}]
By Lemma~\ref{algleaf}, $\F$ is algebraically integrable.
By using \cite[Lemma 3.2]{AD13}, there exists an irreducible closed
subvariety $Q\subseteq\operatorname{Chow}(B)$ parametrizing
the closures of general leaves of $\F$, such that the evaluation
morphism $a$ of the corresponding universal family
\[
\begin{tikzcd}
\mathcal V \arrow[r, "a"] \arrow[d, "p"'] & B \\
Q &
\end{tikzcd}
\]
is birational. Set
\[
q:=p\circ a^{-1}\colon B\dashrightarrow Q.
\]
By construction, $q$ has irreducible general fibre of dimension
$r$, whose closure coincides with the closure of a general leaf
of $\F$. Consequently, we have
\[
\dim Q=b-r,\qquad \ker(dq)=\F
\]
on a nonempty Zariski open subset of $B$.
\end{proof}

\begin{remark}
For a very general point $x\in B_0$, the construction gives
\[
 \overline{\bigcup_{k\geq0}E_k(x)}
 =\overline{L_x}
 =\overline{q^{-1}(q(x))}.
\]
Thus the algebraic closure of the chains of the web coincides with  the general fibres of the rational quotient.
\end{remark}

\begin{remark}
It is essential that the fibre products defining the chain
correspondences be taken over $B_0$, so that all intermediate
points of a chain lie in the regular locus of the web.

To illustrate this, consider the pencil of lines through a fixed
point $p\in\mathbb P^2$ and set $B_0=\mathbb P^2\setminus\{p\}$.
For every $x\in B_0$, let $\ell_x$ denote the unique line of the
pencil passing through $x$. Since distinct members of the pencil
are disjoint on $B_0$, we have
\[
E_k(x)=\ell_x\setminus\{p\}
\qquad\text{for all } k\geq 1.
\]
Thus the rational quotient constructed above is precisely the
rational projection
\[
\mathbb P^2\dashrightarrow\mathbb P^1
\]
On the other hand, if one allows chains of complete
members of the pencil, as in Campana's quotient construction,
any two points of $\mathbb P^2$ can be joined by a chain of at
most two lines meeting at $p$. The resulting quotient is
therefore a point.

This distinction is crucial in our setting, since the current
is only known to annihilate the web directions on $B_0$.
\end{remark}

\section{Fibrations associated to closed positive currents}
\subsection{Null directions of positive currents, I}\label{subsec:divcurve} 
We next derive a few important consequences of the considerations above. In the following statement we use the same notation as in the previous section.
\smallskip

\label{subsec:annihilation}
\begin{cor}\label{lem:hessian}
Let $B$ be a projective manifold with the commutative diagram \eqref{diagramadd} and
let $S$ be a closed positive $(1,1)$-current on $B$.
Suppose the restriction of $e^*S$ to $\rho^{-1}(h)$ is zero for almost every\footnote{Here ``almost every'' means
outside a set of Lebesgue measure zero in $H$} $h\in H$, on the open family \eqref{diagramadd}. Then
\[
 \iota_vS=0
\]
for every local holomorphic section $v$ of $\F$ on $B_0$. Consequently $S$ annihilates the vertical directions of the rational quotient in Proposition~\ref{prop:web} on a nonempty Zariski open subset of $B$.
\end{cor}
\begin{proof}
In submersion coordinates $(z,t)$ for $\rho$, we write
$e^*S=\ddc\varphi$. The almost-everywhere fibrewise hypothesis and
Fubini give, distributionally,
\[
 \partial_{z_i}\partial_{\bar z_j}\varphi=0.
\]
For its coefficient densities $(a_{\alpha\bar\beta})$ relative to
a trace measure, positivity gives
\[
 |a_{z_i\bar t_j}|^2\leq
 a_{z_i\bar z_i}a_{t_j\bar t_j}=0.
\]
Thus $e^*S$ annihilates the vertical tangent bundle of $\rho$.
Descent through the étale cover shows that $S$ annihilates all local sections of $\mathcal G$.

Let $v$ and $w$ be two holomorphic vector fields on an open set of $B_0$ such that $\iota_v S = \iota_w S=0$. Let $L$ be the Lie derivative. As $S$ is $d$-closed, by Cartan's formula, we have
$$L_v S=d(\iota_vS)+\iota_v(dS)=0 .$$
Similarly, we have $L_w S=0$. Then
$$ \iota_{[v,w]}S=L_v(\iota_wS)-\iota_w(L_vS)=0 ,$$
namely $S$ annihilates $[v,w]$.  Note that the contraction is also linear. Then $S$ annihilates the sheaf $\F$ on $B_0$.
\end{proof}

\smallskip

\noindent

We now specialize to the case of a covering family of curves, which we will use later.

\begin{cor}\label{cor:null}
Let $B$ be a projective manifold, and let
$\widehat e\colon\widehat U\to B$ be a generically finite surjective
morphism from a smooth projective manifold. Assume that there is
a fibration $\rho\colon\widehat U\to T$ onto a projective manifold
whose general fibre $F_t=\rho^{-1}(t)$ is a smooth connected curve.

Let $S$ be a closed positive $(1,1)$-current on $B$, and let
$D=\sum_{i=1}^N a_iD_i$ be an effective $\mathbb R$-divisor on $\widehat U$
such that $\widehat e^*S-[D]\geq 0$. Assume that, for almost every
$t\in T$,\footnote{Here ``almost every'' means outside a set of
Lebesgue measure zero in $T$.}
\begin{equation}\label{eq:divcurve}
  \left.(\widehat e^*S)\right|_{F_t}
  = \sum_{i=1}^N a_i[D_i|_{F_t}] .
\end{equation}
Then $S$ annihilates the vertical directions of a rational quotient of $B$ of positive relative dimension on a nonempty Zariski open subset of $B$.
\end{cor}
\begin{proof}
It is a direct consequence of Corollary~\ref{lem:hessian} by removing the proper algebraic set $\widehat e(\Supp D)$.
\end{proof}

\begin{remark}
To apply the corollary, it suffices to verify that the cohomological condition
\begin{equation}\label{cohomocon}
  \{\widehat e^*S-[D]\}\cdot F_t=0
\end{equation}
holds for almost every fibre $F_t$. As $\widehat e^*S-[D] \geq 0$, \eqref{cohomocon} implies \eqref{eq:divcurve}.
\end{remark}

\medskip

\subsection{Null directions of positive currents, II}\label{sec:nullcurrents}
When $K_X$ is pseudo-effective and not big, the abundance conjecture suggests looking for a fibration along whose general fibres the residual part of a closed positive current $T\in c_1(K_X)$ vanishes. We develop two criteria for finding such directions.

The first criterion concerns an arbitrary closed positive $(1,1)$-current on a projective manifold with a $K_X$-negative movable class. We use its Siu decomposition
\[
 T=\sum_i a_i[D_i]+T_{\rm res},
\]
where the residual part $T_{\rm res}$ has zero generic Lelong number along every prime
divisor on $X$.

\begin{thm}\label{thm:rational-null}
Let $X$ be a projective manifold and let $T\geq 0$ be a closed positive $(1,1)$-current
on \(X\). Assume that there is a movable class $\eta\in \overline{\rm Mov}_{\rm NS} (X)$ such that
$$ K_X\cdot\eta<0 \qquad\text{and} \qquad  \{T_{\rm res}\}\cdot\eta=0 .$$
Then there exists a smooth modification $\pi:X'\to X$, a covering
family of rational curves on $X'$, and an effective exceptional real
divisor $D$ on $X'$ such that $\pi^*T_{\rm res}-[D]\geq0$ and the restriction of $\pi^*T_{\rm res}-[D]$ to almost every member of this family is zero.
\end{thm}

\begin{proof}
The proof of the theorem is divided into three steps.

\textbf{Step 1: Approximation}
Replacing $T$ by $T_{\rm res}$ if necessary, we can assume that the divisorial part of $T$ vanishes. Fix a
K\"ahler form \(\omega\) in a very ample integral class. By using Demailly's Bergman kernel type regularization \cite{DemReg}, we can find a sequence of currents $T_k$ with analytic singularities such that  $\{T_k\}=\{T\}$, $T_k$ converges to $T$ and
$$T_k +\frac{1}{k} \omega \geq 0 \qquad\text{ on } X.$$
Moreover, the weight of $T_k$ is less singular than $T$. Therefore, for every birational map $\pi: X'\to X$ and every divisor $E \subset X'$, we have
\begin{equation}\label{eq:mult}
 \nu_E(\pi^* T_k)\leq\nu_E( \pi^* T)
\end{equation}

Since $T_k$ has analytic singularities, there exists some birational morphism $\pi_k: X_k\to X$ such that the residual part $(\pi_k ^*T_k)_{\rm Res}$ of $\pi_k ^*T_k$ is smooth. Set
$$P_k : =(\pi_k ^*T_k)_{\rm Res} + \frac{2}{k}\pi_k^*\omega \geq \frac{1}{k}\pi_k^*\omega  .$$ Then $P_k$ is a smooth form on $X_k$.
Now we consider the class $\eta_k :=\pi_k^* \eta $ defined in Definition \ref{pullbackdefn}.  By Proposition~\ref{pullback}, we have $\eta_k \in \overline{\rm Mov}_{\rm NS} (X_k)$. Together with the fact that $\{T_{\rm res}\}\cdot\eta=0$, we have
\[
 P_k\cdot\eta_k \leq \frac{C}{k},\qquad
 K_{X_k}\cdot\eta_k=K_X\cdot\eta<0 .
\]
for some uniform constant $C$.

Thanks to \cite{bdpp}, we can approximate \(\eta_k\) by positive combinations of covering curve
classes. Discard terms with
\(-K_{X_k}\cdot C\leq0\). A weighted average gives a covering
curve \(C_k\) such that
\begin{equation}\label{ratcur}
 \frac{P_k\cdot C_k}{-K_{X_k}\cdot C_k}\leq c_1/k ,
\end{equation}
where $c_1$ is a uniform constant independent of \(k\).

\medskip
\textbf{Step 2: Construction of covering rational curves.}
Note first that, by considering the pairing with $N^{n-1} (X)$, $P_k \in H^{1,1} (X_k, \mathbb R)$ induces a nef real class
\(p_k\in N^1 (X_k)\). We fix an ample line bundle \(A_X\). Then for any a small number $s_k >0$, there exists a rational
ample class \(H_k\) such that \(H_k-p_k-s_k A_X\) and \(p_k+2s_k A_X-H_k\)
are ample. By appling Miyaoka--Mori \cite{MM} to a \(H_k\), we obtain a rational curve \(R_k\) through a general point 
with
\[
 P_k\cdot R_k\leq H_k\cdot R_k
 \leq 2\dim X\,
     \frac{P_k\cdot C_k+2s_k A_X\cdot C_k}{-K_{X_k}\cdot C_k}.
\]
By taking \(s_k\) small enough, thanks to \eqref{ratcur}, 
we obtain
$$P_k\cdot R_k\leq \frac{2c_1}{k} .$$
The covering family has \(-K_{X_k}\cdot R_k\geq2\). Set
\(\overline R_k :=(\pi_k)_*R_k\). Then we have
\begin{equation}\label{eq:small}
 \omega\cdot\overline R_k\leq kP_k\cdot R_k\leq 2c_1 .
\end{equation}
As the bounded degree puts the image curves in finitely many Chow
components, after passing to some subsequence, we can suppose that the   numerical class of $[\overline R_k]$ is independent of $k$,
say \([\overline R_k]=[R]\).

\medskip

\textbf{Step 3: Bounded contacts and exact vanishing}
Now we would like to prove that the covering family of rational curves $R$ satisfies the requirement of the theorem.
Let $N_k$ be the divisorial part of $\pi_k^* T$.
Then we have $(\pi_k^* T -N_k)\cdot R_k \geq 0$.
Together with \eqref{eq:mult}, we obtain
\begin{equation}\label{eq:actualgap}
0\leq  T \cdot R-\sum_{E {\pi_k - \rm exc}}(E\cdot R_k)\nu_E(T) \leq P_k\cdot R_k
 + k^{-1}\omega\cdot R =O(k^{-1}).
\end{equation}

In order to apply Corollary~\ref{cor:exactzero} to \eqref{eq:actualgap}, we first show the uniform boundedness of the number and the log discrepancy $A_X (E)$ for the components $E$ such that $E\cdot R_k \neq 0$.
Note that
$$K_{X_k/X}=\sum_{E\ {\pi_k -\rm exc}}(A_X (E)-1)E .$$ Then we have
\begin{equation}\label{eq:contacts}
 0\leq\sum_{E\ {\pi_k - \rm exc}}(A_X(E)-1)(E\cdot R_k)
 = K_{X_k}\cdot R_k-K_X\cdot R\leq -2-K_X\cdot R.
\end{equation}
Therefore the number of exceptional divisors $E$ such that $E\cdot R_k \neq 0$ is uniformly bounded and the corresponding $A_X (E)$ are uniformly bounded above.
Since \(A_X(E)-1\geq1\) for exceptional primes, the same estimate bounds also the integer weights \(E\cdot R_k\).

If $T\cdot R=0$ the gap is already zero. Otherwise the ACC gap of Corollary~\ref{cor:exactzero} forces the middle expression in \eqref{eq:actualgap} to vanish for large $k$ on the chosen subsequence. Fix one such $k$, put $\pi=\pi_k$ and set
\[
 D=\sum_{\substack{E\ \pi\text{-exceptional}\\ E\cdot R_k>0}}\nu_E(T)\,E .
\]
Then $\pi^*T-[D]\geq0$ and its degree on $R_k$ is zero. Its restriction to the normalisation of almost every member is therefore a positive measure of mass zero, as required.
\end{proof}

\begin{remark}
An analogous conclusion also holds when the numerical class of
$T_{\rm res}$ is nef. Fix an ample class $H$. We can apply the same weighted-average and bend-and-break argument on $X$ by using an ample rational classes
approximating $\{T_{\rm res}\}+k^{-1}H$.
It produces covering rational curves of bounded $H$-degree and the
$\{T_{\rm res}\}$-degree tends to zero. By passing to a subsequence, their numerical
class is fixed, hence this degree is zero. 
By the same argument as above, the positivity of $T_{\rm res}$ implies that $f^*T_{\rm res}=0$ for almost every member of the covering family.
\end{remark}
\smallskip

\subsection{Covering families of curves}
The preceding criterion applies to general positive currents. For a
canonical current there is another way to obtain a null quotient,
using covering curves of small restricted canonical volume.

\begin{thm}\label{prop:curve}
Let $X$ be a projective manifold with pseudo-effective canonical bundle $K_X$. Let $A_X$ be an ample line bundle on $X$.
Assume that for every sufficiently large $k\in \mathbb N$ there exists a covering family of curves with general member $C_k$ satisfying
\[
\qquad g(C_k^\nu)\leq M,\qquad\text{and}\qquad
\lim_{k\to +\infty} \vol_{X\mid C_k}(K_X +\frac{1}{k} A_X)=0
\]
for some uniform constant $M$. Here $C_k^\nu$ is the normalisation of $C_k$ and $g$ is the genus. Then every fixed positive $T\in c_1(K_X)$ has an algebraic null quotient of positive relative dimension on a Zariski open subset of $X$.
\end{thm}

\begin{proof}

\textbf{Step 1: Lower bound of the restricted volume}
Let $N_\sigma(K_X)=\sum_{i=1}^s b_iD_i$ be the negative part of Nakayama’s $\sigma$-decomposition of $K_X$. Given a covering family of curves with general member $C$, there exists a generically finite morphism $q:\widehat X\to X$, and a fibration $p: \widehat X \to Y$ to an $(n-1)$-dimensional $Y$ such that the general fibre $F$ of $p$ is the normalisation of $C$.
\[
\begin{tikzcd}
F \arrow[r, hook] \arrow[d]
  & \widehat{X} \arrow[r, "q"] \arrow[d, "p"]
  & X \\
\{y\} \arrow[r, hook]
  & Y &
\end{tikzcd}
\]
Let $\mathscr S(q)$ consist of the prime divisors on $\widehat X$ contracted by $q$
and those mapping onto a $D_i$.

In this step, we would like to prove that,
\begin{equation}\label{eq:key}
 0\leq \Big(q^*T-\sum_{Z\in\mathscr S(q)}\nu_Z(q^*T)[Z]\Big) \cdot F
 \leq\vol_{X\mid C}( K_X +\frac{1}{k}  A_X)- \frac{1}{k}A_X\cdot C.
\end{equation}
for every $k\in\mathbb N$.
Set $t=1/k$ and $D_t=K_X+tA_X$. By \cite{BCHM}, the section ring of $D_t$ is finitely generated. We can choose $k_0$ sufficiently divisible such that the sections in $H^0(X,k_0D_t)$ generates the sections in 
$H^0 (X,  \ell k_0 D_t)$. 
Pull a basis of $H^0(X,k_0D_t)$ back to $\widehat X$.
Along each divisor, we take the least order of vanishing of the basis sections,
and let $G_0$ be the divisor with these multiplicities.
After division by the canonical section of $G_0$, the common zero locus has dimension
at most $n-2$. Therefore on the generic $F$, the common zeros
are exactly $G_0|_F$. For the pullback of $H^0 (X, lk_0 D_t)$, they are exactly $lG_0|_F$.
The moving-intersection formula
\cite[Theorem~2.13]{ELMNP} now gives
\begin{equation}\label{eq:degreeidentity}
 \vol_{X\mid C}(D_t)=D_t\cdot C-\sum_Z\beta_Z(Z\cdot F),
 \qquad \beta_Z=\operatorname{coeff}_Z(G_0)/k_0.
\end{equation}

Finite generation identifies $\beta_Z$ with the generic Lelong number of the pullback of a metric with minimal singularities on $D_t$. By comparing it with the pullback of $T+t\omega_A$, we obtain $\beta_Z\leq\nu_Z(q^*T)$. If $Z$ maps onto a divisor $D$, then $\beta_Z$ is the ramification index times $\sigma_D(D_t)$, which vanishes unless $D$ occurs in $N_\sigma(K_X)$, since $\sigma_D(D_t)\leq\sigma_D(K_X)$. Thus only primes in $\mathscr S(q)$ contribute to \eqref{eq:degreeidentity}. Therefore \eqref{eq:degreeidentity} and $\beta_Z\leq\nu_Z(q^*T)$ imply \eqref{eq:key}.

\medskip

\textbf{Step 2: Refined formula}
For every covering curve family with generic member $C_j$, we apply the construction in Step 1. We thus obtain a generically finite morphism $q_j:\widehat X_j\to X$ and a fibration $\widehat X_j \to Y_j$ with generic fibre $F_j$ which is the normalisation of $C_j$.
We write $K_{\widehat X_j}=q_j^*K_X+R_j$ with effective ramification divisor $R_j$.
Together with $K_{\widehat X_j} \cdot F_j =2 g(C_j^\nu) -2$, we obtain
\begin{equation}\label{eq:budget}
 0\leq K_X \cdot C_j\leq 2M-2,\qquad
 R_j \cdot F_j \leq 2 M-2.
\end{equation}
Passing to a subsequence, we may assume that the integer
$c := K_X \cdot C_j$ is independent of $j$.

Let $Z \in \mathscr S(q_j)$ be a component.
Since $q_j$ is generically finite, the restriction of $\operatorname{ord}_Z$
to $K(X)$ is a positive integral multiple of a divisorial valuation.
We may therefore choose a smooth modification $\mu \colon X' \to X$
and a  divisor $E_Z \subset X'$ such that the induced rational map
$\widetilde q_j \colon \widehat X_j \dashrightarrow X'$ is well defined at the
generic point of $Z$ and sends it to the generic point of $E_Z$.
In particular, we have $\mu(E_Z)=q_j (Z)$.
Let $r_Z$ be the transverse ramification index of $\widetilde q_j$ at a generic point of $Z$.
At a general point the map is locally $(z_1,z')\mapsto(z_1^{r_Z},z')$ in adapted coordinates. After subtraction of the divisorial part along $E_Z$, the residual potential has Lelong number zero at a general image point. Its pullback still has Lelong number zero, since the image of a ball of radius $\rho$ contains a ball of radius comparable to $\rho^{r_Z}$. Hence
\begin{equation}\label{eq:valuation}
  \nu_Z(q_j ^*T) = r_Z \cdot\nu_{E_Z}(\mu^*T).
\end{equation}
Together with \eqref{eq:key}, we obtain
\begin{equation}\label{refineformula}
 0\leq c-\sum_{Z\in\mathscr S(q_j)}r_Z\nu_{E_Z}(T)(Z\cdot F_j)
 \leq\vol_{X\mid C_j}(K_X +\frac{1}{j}  A_X)\longrightarrow0 .
\end{equation}

\textbf{Step 3: Boundedness and final conclusion}
In order to apply Corollary~\ref{cor:exactzero} to \eqref{refineformula}, we need to bound the number of the components $Z\in\mathscr S(q_j)$ such that \(Z\cdot F_j>0\), the multiplicity $r_Z$ and their discrepancies.

There are two cases. We first treat the components $Z\in \mathscr S(q_j)$ whose image is a divisor $D_i$.
Set $a_i=\nu_{D_i}(T)$. Then we have $a_i\geq b_i$ for every $i$.
As $T-\sum_{i=1}^s a_i[D_i] \geq 0$ and $C_j$ is movable, we have
$$(\sum_{i=1}^s a_i[D_i]) \cdot C_j\le c .$$
for some uniform constant $c$ independent of $j$. In particular, $D_i \cdot C_j$ is uniformly bounded.
Let $Z \in \mathscr S(q_j)$ such that $q_j (Z)=D_i$ for some $i$.
The pullback $q_j^*D_i$ contains $r_Z Z$. Thus $D_iC_j$ bounds the sum of
$r_Z(Z \cdot F_j)$ over these primes. Therefore both the number of components $Z$ with $Z\cdot F_j \neq 0$ and their weights $r_Z$ are uniformly bounded.

We next treat the components $Z\in \mathscr S(q_j)$ which are contracted by $q_j$.
Following the notations in Step 2, we claim that
\begin{equation}\label{eq:dvr}
 \operatorname{coeff}_Z R_j=r_Z \cdot A_X(E_Z)-1.
\end{equation}
In fact, in a suitable local coordinate at a general point,
we can suppose that $w_1=0$ defines $E_Z$ in $X'$ and $z_1=0$ defines $Z \in \widehat{X}_j$.
Then we have $\widetilde q_j ^* w_1=z_1^{r_Z}$.
The Jacobian of $\mu$ has order $A_X(E_Z)-1$ along $E_Z$, and that of $\widetilde q_j$ has order $r_Z-1$ along $Z$. The chain rule gives $r_Z(A_X(E_Z)-1)+(r_Z-1)=r_Z A_X(E_Z)-1$, proving \eqref{eq:dvr}.

Thanks to \eqref{eq:dvr}, we have $[R_j] - \sum_{\cod q_j(Z)\geq2} (r_Z A_X(E_Z)-1) [Z] \geq 0$.
Together with \eqref{eq:budget}, we obtain
\[
 \sum_{\cod q_j(Z)\geq2}
       (r_Z A_X(E_Z)-1) (Z\cdot F_j)\leq R_j\cdot F_j\leq2 M-2 .
\]
Since $A_X(E_Z)\geq2$, the number of the components $Z$ with $Z \cdot F_j >0$, their discrepancies and the integer weights $r_Z (Z \cdot F_j)$ are thus uniformly bounded.
\medskip

If $c=0$, the gap in \eqref{refineformula} is already zero. Otherwise the bounds just proved allow us to apply Corollary~\ref{cor:exactzero}. For all sufficiently large $j$, its restriction to almost every fibre is therefore zero, and hence
\begin{equation}\label{eq:divisorialrestriction}
 q_j^*T|_{F_j}=\sum_{Z\in\mathscr S(q_j)}\nu_Z(q_j^*T)[Z|_{F_j}].
\end{equation}
By applying Corollary~\ref{cor:null}, the theorem is proved. 

\end{proof}

\begin{remark}[The role of the canonical bundle]\label{rem:canonical-null-quotient}{\rm
In Theorem~\ref{prop:curve}, the choice \(L=K_X\) allows us to use
the genus bound on the normalization \(F_j\) of \(C_j\) twice.
Indeed, for the generically finite evaluation map \(q_j\) with
ramification divisor \(R_j\), we have
\[
  2g(F_j)-2=K_X\cdot C_j+R_j\cdot F_j.
\]
Both terms on the right are nonnegative. The first is an integer,
so we can make it constant on a subsequence. The bound on the second
controls the number of exceptional contacts, their multiplicities
and their log discrepancies. Along the finitely many divisors in
\(N_\sigma(K_X)\), the bound on \(K_X\cdot C_j\) controls the
contact multiplicities. These are the bounds needed in the ACC
argument to obtain a residual mass equal to zero.

Here is a counterexample to the statement with an arbitrary
pseudo-effective line bundle provided by Chatgpt. Put
\(E=\mathbb C/(\mathbb Z+i\mathbb Z)\) and \(B=E^4\).
Take line bundles \(M_1,M_2\) on \(B\) whose invariant curvature
matrices form the pencil
\[
  M(u,v)=
  \begin{pmatrix}2u&2v\\2v&u\end{pmatrix}
  \oplus
  \begin{pmatrix}2v&u\\u&v\end{pmatrix}.
\]
Such bundles are obtained by taking tensor products of pullbacks of
a degree-one bundle on \(E\) under coordinate projections and sums
of pairs of coordinates. Let
\(\pi:X=\mathbb P_B(\mathcal O_B\oplus M_1\oplus M_2)\to B\)
be the quotient projective bundle and put \(L=\mathcal O_X(1)\).
Write \(D_0,D_1,D_2\) for the coordinate divisors. In particular,
\(D_0\in |L|\). In the simplex \(u,v\geq0\), \(u+v\leq1\),
the locus where \(M(u,v)\) is positive semidefinite is the segment
\(u=\sqrt{2}\,v\), as follows from the determinants of the two blocks.

Choose \(A_X=L+\pi^*H\) ample, with \(H\) ample on \(B\). For rational
\(t>0\), a fibre monomial of normalized exponents \((u,v)\) in a
section of \(m(L+tA_X)\) has
\[
  u,v\geq0,\qquad u+v\leq1+t,\qquad
  M(u,v)+t\,c_1(H)\succeq0,
\]
where \(c_1(H)\) denotes the invariant curvature matrix. The last
condition follows because a monomial coefficient is a section of a
line bundle on \(B\), where effective classes are nef. For coprime
integers \(p,q\), take the closures in the fibres of \(\pi\) of
the curves \((z_1,z_2)=(a s^p,b s^q)\), \(s\in\mathbb C^*\), in
the fibre coordinates \(z_i=x_i/x_0\). Varying \(a,b\in\mathbb C^*\)
and the base point gives a covering family whose members have
normalization \(\mathbb P^1\). On such a curve the monomials restrict
to Laurent monomials of exponent \(m(pu+qv)\). Counting the possible
integer exponents bounds the restricted volume by the width of
\(pu+qv\) on the displayed region. For fixed \(p,q\), compactness
shows that as \(t\downarrow0\) the width tends to
\(\lvert\sqrt{2}\,p+q\rvert/(1+\sqrt{2})\).
Choose coprime pairs with \(\lvert\sqrt{2}\,p+q\rvert\to0\)
and use each successive pair for a sufficiently late range of \(j\)
with \(t=1/j\). This gives covering curves of genus zero with
restricted volumes tending to zero.

Fix a point \((u,v)\) on the open semipositive segment and let
\(\theta\) be the invariant semipositive form represented by \(M(u,v)\).
The currents
\[
  T_0=[D_0],\qquad
  T_1=(1-u-v)[D_0]+u[D_1]+v[D_2]+\pi^*\theta
\]
belong to \(c_1(L)\), since \(D_i\sim L-\pi^*M_i\) for \(i=1,2\).
If \(\varphi_0,\varphi_1\) are their local weights as singular
metrics on \(L\), the weights
\(\log(e^{\varphi_0}+e^{\varphi_1})\) define a positive current
\(T\in c_1(L)\), smooth off the coordinate divisors. On that open
set its curvature dominates a positive multiple of \(\pi^*\theta\).
On vertical tangent vectors its kernel is given by
\(u\,d\log z_1+v\,d\log z_2=0\), by differentiating the difference
of the two weights.

If \(T\) had an algebraic null quotient of positive relative
dimension, take a complete curve in the closure of a general fibre
meeting the open fibre torus and pass to its normalization. Its
projection to \(B\) is tangent to the kernel of \(\theta\). The
pullbacks of the invariant differentials on \(E^4\) thus satisfy
\(dw_2=-\sqrt{2}\,dw_1\) and \(dw_4=-\sqrt{2}\,dw_3\).
Their periods lie in \(\mathbb Z+i\mathbb Z\), so these relations
force all four differentials to vanish. The projection is constant.
In the resulting projective-plane fibre, the equation
\(u\,d\log z_1+v\,d\log z_2=0\) gives
\(u\,\operatorname{ord}_x(z_1)+v\,\operatorname{ord}_x(z_2)=0\)
at every point of the normalized curve. Since \(u/v=\sqrt{2}\),
both orders vanish everywhere. The two meromorphic functions
\(z_1,z_2\) are therefore constant, a contradiction.

The example is a projective-plane bundle, so it leaves open the
variant in which \(K_X\) is still assumed pseudo-effective.}
\end{remark}
\medskip

\noindent However, by adapting the proof of Theorem~\ref{prop:curve}, we can prove the following two propositions.
\begin{proposition}
Let \(X\) be a projective manifold. Let \(L\) be a
pseudo-effective line bundle and let \(A\) be an ample line bundle on
\(X\).
Assume that for every sufficiently large $k\in \mathbb N$ there exists a covering family of curves with general member $C_k$ such that
\[ g(C_k^\nu)\leq M\qquad
  \operatorname{vol}_{X\mid C_k}(L+\frac{1}{k}A)\longrightarrow 0
  \qquad (k\longrightarrow\infty).
\]
for some uniform constant $M$.
We assume moreover that \(L\cdot C_k\) is uniformly bounded above and \(K_X\cdot C_k\) is uniformly bounded
below.
Then every fixed positive $T\in c_1(L)$ has an algebraic null quotient of positive relative dimension on a Zariski open subset of $X$.
\end{proposition}

\begin{proposition}
Let \(X\) be a projective manifold with pseudo-effective
canonical bundle. Let \(L\) be a pseudo-effective line bundle whose
divisorial negative part \(N_\sigma(L)\) has rational coefficients,
and let \(A\) be an ample line bundle on \(X\). Assume that for every sufficiently large $k\in \mathbb N$ there exists a covering family of curves with general member $C_k$ such that
\[ g(C_k^\nu)\leq M\qquad
  \operatorname{vol}_{X\mid C_k}(L+\frac{1}{k}A)\longrightarrow 0
  \qquad (k\longrightarrow\infty).
\]
for some uniform constant $M$.
Then for every closed positive current \(T\in c_1(L)\) there exists
an algebraic null quotient of positive relative dimension for \(T\)
on a dense Zariski open subset of \(X\).
\end{proposition}
\smallskip

\begin{proof}[Proof of the two propositions]
For a big divisor without finite generation, use the moving intersection formula \cite[Theorem~2.13]{ELMNP} along divisible degrees in Step~1. More explicitly, on the fixed incidence model the divisorial fixed orders divided by the degree decrease along factorial multiples to the asymptotic orders. Only primes in the fixed part of the first nonempty system can occur on this subsequence. The remaining base sets have codimension at least two and are avoided by a very general fibre. This gives \eqref{eq:degreeidentity} with the limiting coefficients. They are bounded by the generic Lelong numbers of $q^*T$ by minimality, and over divisors on $X$ by the coefficients of $q^*N_\sigma(L)$. For the first assertion the two extra bounds replace \eqref{eq:budget}, so Steps~2 and~3 apply unchanged.

For the second assertion put $N=N_\sigma(L)$ and $S=T-[N]\ge0$. Subtract $q_j^*[N]$ first and then remove the exceptional divisorial part of $q_j^*S$. The same comparison gives
\[
0\le (L-N)\cdot C_j-
 \sum_{Z\ {\rm contracted\ by}\ q_j}\nu_Z(q_j^*S)(Z\cdot F_j)
 \le \vol_{X\mid C_j}(L+j^{-1}A).
\]
The exceptional weights and discrepancies are bounded by \eqref{eq:budget} and \eqref{eq:dvr}. The Lelong numbers of $S$ at bounded discrepancy are bounded by \eqref{eq:skoda} and compactness. Thus $(L-N)\cdot C_j$ is bounded and lies in a fixed discrete subgroup of $\mathbb Q$. Pass to a constant subsequence and apply the ACC gap to $S$. Corollary~\ref{cor:null} applies after adding back $q_j^*N$.
\end{proof}

\subsection{Intermezzo (residual currents on Fano manifolds)}

In case $-K_X$ is ample, the numerical hypothesis of Theorem~\ref{thm:rational-null}
has a simple interpretation: every nonzero movable curve class has positive
anticanonical degree. There is also a geometric description of the null
directions in terms of a fibration.

\begin{proposition}
Let $X$ be a Fano manifold and let $T \geq 0$ be a closed positive
$(1,1)$-current. We consider its Siu decomposition
$$T=N(T)+R .$$
If $\alpha=\{R\}$ is not big, there is a dominant rational map
$f:X\dashrightarrow Y$, with connected general fibre and $\dim Y<\dim X$ such that $R=f^*S_Y$ on a dense
Zariski open set of $X$, for some closed positive current $S_Y$ on a Zariski open subset of $Y$.
\end{proposition}

\begin{proof}
Since $X$ is Fano, we have $H^{2,0} (X)=0$ and thus $H^{1,1}(X,\mathbb R)=\mathrm{NS}(X)_{\mathbb R}$. Moreover, it is a Mori dream space
\cite{BCHM,HK00}. As $\alpha$ is movable, there exists
a small $\mathbb Q$-factorial modification
$X\dashrightarrow X'$ on which the transform $\alpha'$ is nef. As $X$ is a Mori dream space, we can express the real class
$\alpha'$ as a positive real combination of semiample Cartier classes.
The corresponding morphisms together induce a fibration $g:X'\to Y$ and an ample real class $\beta$ on $Y$ such that $\alpha'=g^*\beta$. For $\alpha=0$, take $Y$ to be a point. Since the small modifications preserve bigness, we have $\dim Y<\dim X$.

To prove the descent of the current $R$, let $p\colon W\to X$ and
$q\colon W\to X'$ be a common smooth resolution, and set
$h:=g\circ q$. Since the modification is small, we have
\[
    p^*\alpha=h^*\beta+\{E\},
\]
where $E$ is $q$-exceptional.
Set $m:=\dim Y$ and $r:=\dim X-m$.
Let $\omega_{X'}$ and $\omega_Y$ be Kähler forms on $X'$ and $Y$,
respectively. We claim that
\begin{equation}\label{poszero}
    \int_W p^*R\wedge q^*\omega_{X'}^{r-1}
    \wedge h^*\omega_Y^m=0.
\end{equation}
Indeed, the contribution of $h^*\beta$ vanishes for dimensional
reasons, while that of $E$ vanishes since $q_*E=0$.
Since the integrand is a positive measure, \eqref{poszero} vanishes identically.
As a consequence, the current $p^*R$ annihilates the vertical directions of $h=g\circ q$. Then closedness and positivity of $R$
imply that $R=f^*S_Y$ on a dense Zariski open subset of $X$, for
some closed positive $(1,1)$-current $S_Y$ on a dense Zariski
open subset of $Y$.
\end{proof}

\medskip

\section{Bigness and covering curves}
In the first part of this section, we prove two bigness criteria for the adjoint bundle. In the second part, we will explain how to use the bigness of the adjoint bundle to construct covering curves with bounded geometric genus and degree.

\subsection{Two criteria for the bigness of adjoint bundles}\label{sec:signed}
Let $X$ be a projective manifold with pseudo-effective canonical bundle $K_X$.
By induction, we can assume that every proper
positive-dimensional subvariety through a very general
point of $X$ is of general type on resolution. Under this assumption we prove the bigness of $K_X +B$ for some effective divisor $B$ on $X$.

\begin{lemme}\label{lem:bigness-moving-boundary}
Let $X$ be a projective manifold with pseudo-effective canonical bundle $K_X$. Assume that every proper positive-dimensional subvariety through a very general
point of $X$ is of general type on resolution.
Let $W$ be a projective manifold admitting a dominant generically
finite rational map to $X$.
Let $B$ be an effective rational divisor on $W$ with $\kappa(B)\ge1$.
Then $K_W+cB$ is big for every $c>0$.
\end{lemme}

\begin{proof}
Resolve the rational map to $X$ and the base ideal of a sufficiently divisible multiple $|mB|$ with positive-dimensional image. After Stein factorisation write $B\sim_{\Q}q^*A_Z+E$, where $q:W\to Z$ has connected fibres, $A_Z$ is ample and rational, and $E\geq0$. We use the same notation for the pullback of $B$. Adding an effective exceptional divisor to a pullback does not affect bigness, so this reduction is harmless.
The ramification formula makes $K_W$ pseudo-effective. A positive-dimensional very general fibre maps generically finitely onto a proper subvariety through a very general point of $X$, hence is of general type. Thus $K_W$ is relatively big, also when the general fibre is a point. It follows that $K_W+aB$ is big for $a\gg1$.
For $0<c\le a$ we have
\[
 K_W+cB=\frac ca(K_W+aB)+\left(1-\frac ca\right)K_W,
\]
we know that $K_W+cB$ is big.
\end{proof}

\begin{thm}[Bigness on a generically finite cover]\label{prop:signed}
Let $X$ be a projective manifold with pseudo-effective canonical bundle $K_X$. Assume that every proper positive-dimensional subvariety through a very general point of $X$ is of general type on resolution.
Let $W$ be a projective manifold admitting a dominant generically
finite rational map to $X$.

We assume that $\nu(K_X)>0$ and that good log minimal models
exist for projective log canonical pairs of dimension  $\leq \dim X -1$ with real boundary and pseudo-effective adjoint.
Let $D=\sum_i D_i$ be a reduced SNC divisor on $W$. Assume that
\[K_W\sim_{\Q}\sum_i a_iD_i\]
for some $a_i \in\mathbb Q$. Then $K_W+D$ is big.
\end{thm}

The precise versions of special termination and semiampleness on the reduced boundary used here are \cite[Propositions~6.9 and~2.3]{source}, respectively. See also \cite[Propositions~B.4 and~B.3]{source2}. Birkar's argument \cite[Lemma~3.6]{Bir10} assumes the lower-dimensional LMMP with scaling. Proposition~6.9 explains how to work under the inductive hypothesis of this survey. We use \cite[Theorem~1.2]{CP26} for the resulting nef adjoint.

\begin{proof}
Since $W$ is a projective manifold admitting a dominant generically
finite rational map to $X$, $K_W$ is pseudo-effective and every proper positive-dimensional subvariety through a very general point of \(W\) is of general type on resolution.

We now run the MMP on the original pair \((W,D)\).
Set $P :=K_W+D$. Then $P\sim_{\Q}G$ for some divisor $G$ supported on $D$.  Choose a general member $A$ of a sufficiently ample linear system so that $(W,D+A)$ is dlt and $P+A$ is nef. We run a $P$-MMP with scaling of $A$.
At every stage the transform $P_i=K_{W_i}+D_i$ is
$\Q$-linearly equivalent to a divisor supported on $D_i$.
A Cartier multiple of $P_i$ is therefore trivial off $D_i$,
so every $P_i$-negative flipping curve meets $D_i$.
By the inductive hypothesis, special termination holds by \cite[Proposition~6.9]{source}. Hence the flipping loci are eventually disjoint from $\lfloor D_i\rfloor=D_i$, ruling out an infinite sequence of flips.
Moreover, the divisorial contractions lower the Picard number and
pseudo-effectivity of $P$ excludes a Mori fibre space.
We thus obtain a $\Q$-factorial dlt pair $(Z,D_Z)$ with
$L=K_Z+D_Z$ nef and the pushforward $G_Z$ of $G$ represents $L$.

We take a common resolution $a:\widehat W\to W$, $b:\widehat W\to Z$
on which the map to $X$ is also a morphism $f:\widehat W\to X$.
The MMP comparison gives
\[
 a^*P=b^*L+E,\qquad E\geq0\ \text{and } b\text{-exceptional}.
\]
Write $K_{\widehat W}=a^*K_W+F_a$, with $F_a\geq0$ and $a$-exceptional.
Since the MMP extracts no divisors, $F_a$ is also $b$-exceptional.
Thus $K_Z=b_*a^*K_W$ is pseudo-effective.

The ramification formula writes $K_{\widehat W}=f^*K_X+R_f$,
with $R_f\geq0$, and thus we have
$\nu(K_{\widehat W})\geq\nu(K_X)>0$ by pulling back
ample-twisted pluricanonical sections. On the other hand,
\[
 K_{\widehat W}+a^*D=b^*L+E+F_a.
\]
Since $E+F_a$ is effective and $b$-exceptional, adding it to
$b^*L$ preserves the numerical dimension
\cite[Lemmas~2.12 and~2.16]{GL13}. Hence
\[
 0<\nu(K_X)\leq\nu(K_{\widehat W})
 \leq\nu(K_{\widehat W}+a^*D)=\nu(L).
\]
In particular, $D_Z\ne0$, since otherwise the signed representative
$G_Z$ would be zero and $L\sim_{\Q}0$.

By \cite[Proposition~2.3]{source}, $L|_{D_Z}$ is semiample on
the whole reduced scheme $D_Z$. Moreover,
\[
 L-\tfrac12D_Z=K_Z+\tfrac12D_Z
\]
is pseudo-effective, and $L\sim_{\Q}G_Z$ with $G_Z$ supported
on $D_Z$. Thus \cite[Theorem~1.2]{CP26} implies that
\[
 \kappa(W,P)=\kappa(Z,L)=\nu(L)>0,
\]
where the first equality follows from the MMP comparison.

Finally, we choose an effective rational divisor $B\sim_{\Q}P$ from a
sufficiently divisible multiple of $P$. Then $\kappa(W,B)>0$.
By using Lemma~\ref{lem:bigness-moving-boundary}, $K_W+B$
is big. Since $K_W+B+D\sim_{\Q}2 (K_W+D)$, $K_W+D$ is big.
\end{proof}

\begin{cor}
\label{lem:effective-canonical-bigness}
Let $X$ be a projective manifold with pseudo-effective canonical bundle $K_X$. Assume that every proper positive-dimensional subvariety through a very general point of $X$ is of general type on resolution.
We assume that $\nu(K_X)>0$ and that good log minimal models
exist for projective log canonical pairs of dimension  $\leq \dim X -1$ with real boundary and pseudo-effective adjoint.

If \(K_X\equiv D\) for an effective rational divisor \(D\), then \(K_X\) is big.
\end{cor}

\begin{proof}
For sufficiently divisible $m$, the effective divisor $mD$ gives a
nonzero section of $\O_X(mK_X)\otimes\rho$, where
$\rho\in\operatorname{Pic}^0(X)$.
By \cite[Theorem~0.1]{CKPNumEff}, we have $\kappa (X)\geq 0$. We may therefore replace
$D$ by an effective rational divisor $\Q$-linearly equivalent
to $K_X$.

Take a log resolution $\mu:\widehat X\to X$ of $\operatorname{Supp}D$,
and let $B$ be the reduced union of the total transform of
$\operatorname{Supp}D$ and the exceptional divisors. Then
\[
 K_{\widehat X}\sim_{\Q}\mu^*D+K_{\widehat X/X},
 \qquad
 \operatorname{Supp}(\mu^*D+K_{\widehat X/X})\subseteq B .
\]
Since $B$ is reduced SNC, Theorem~\ref{prop:signed} gives the
bigness of $K_{\widehat X}+B$. Its pushforward $K_X+D_{\mathrm{red}}$
is big. Choose $m$ with $mD\ge D_{\rm red}$. Then $(m+1)K_X\sim_{\Q}K_X+D_{\rm red}+(mD-D_{\rm red})$ is big.
\end{proof}

\subsection{Bounded-genus curves}\label{sec:boundedcurveproof}

We use effective birationality for big log canonical divisors \cite{hmx} and the Khovanskii--Teissier inequalities to bound the genus and degree of covering curves.

\begin{thm}[Bounded-genus curves from a big log adjoint]\label{lem:boundedcurves}
Let $f:Y\to W$ be a surjective morphism between two projective manifolds with $d:=\dim Y$ and $w:=\dim W>0$. Let $g: W\to X$ be generically finite
onto its image.
\[
\begin{tikzcd}
Y \arrow[d, "f"'] \arrow[dr, "g\circ f"] & \\
W \arrow[r, "g"'] & X
\end{tikzcd}
\]
Let $B$ be a reduced SNC divisor on $W$ such that $K_W +B$ is big.
Let $N$ be a nef $\mathbb Q$-line bundle on $X$.
Let $Q$ be a nef and big $\mathbb Q$-line bundle on $Y$
and let $a$ be the degree of $Q^{d-w}$ on a general fibre of $f$.
We assume that $ Q-(g\circ f)^*N$ is pseudo-effective and
\[
 \frac{Q^d}{a}\le C_0,\qquad
 (f^* (K_W+B))Q^{d-1}\le C_1Q^d ,
\]
for some constants $C_0,C_1$. Then the image $g(W)$ is covered by curves of bounded geometric genus and
bounded $N$-degree. The bounds depend only on $C_0,C_1$ and the dimension of $W$.
\end{thm}

\begin{proof}
By the effective log birationality
\cite[Theorem~1.3(3)]{hmx}, there is an integer $\ell$ depending
only on $\dim W$ such that $|\ell (K_W+B)|$ defines a birational map.
Thus there exists some modification $\mu:W'\to W$ such that
\[
 \ell\mu^* (K_W+B)=H+E',\qquad E'\geq0,
\]
and a morphism $\phi: W'\to\mathbb P^M$, birational onto its
image, such that $H=\phi^*\mathcal O(1)$. By blowing up $Y$ if necessary, we can assume that there exists a morphism $f': Y \to W'$ such that the following commutative diagram holds.
\[
\begin{tikzcd}
Y \arrow[r, "f'"] \arrow[dr, "f"'] &
W' \arrow[d, "\mu"] \\
& W \arrow[r, "g"] & X
\end{tikzcd}
\]

Since $Q$ is nef, we have $(f')^*E' \cdot Q^{d-1} \geq 0$.
Therefore we have
$$ (f')^* H \cdot Q^{d-1}\leq  \ell (f^* (K_W+B))Q^{d-1} \leq  \ell C_1Q^d .$$
Together with $\int_F Q^{d-w} =a$ for a generic fibre $F$ of $f$, by Khovanskii--Teissier inequality \eqref{mixed}, we obtain
\begin{equation}\label{addbound}
aH^w = ((f')^* H)^wQ^{d-w}\leq(\ell C_1)^w Q^d .
\end{equation}
By the same way, we have also
\begin{equation}\label{eq:relative-curve-degrees}
 a(\mu^*g^*N)H^{w-1} =(f^*g^*N) \cdot  ((f')^*H)^{w-1}Q^{d-w}
 \leq ((f')^*H)^{w-1}Q^{d-w+1}
 \leq(\ell C_1)^{w-1}Q^d ,
\end{equation}
where the first inequality comes from the fact that $Q- (f^*g^*N)$ is pseudo-effective.
\medskip

We now take the intersection of $w-1$ general members of $|H|$ on $W'$. Since $\phi$ is birational onto its image, Bertini's theorem gives a covering family of integral curves $C$ mapped birationally onto curves of degree $e=H^w$. 
Then $ g(C^\nu)\leq \frac{(e-1)(e-2)}{2}$. Together with \eqref{addbound} and the assumption that $\frac{Q^d}{a}\le C_0$, we know that $g(C^\nu)$ is bounded by some constant depending only on $C_0, C_1$ and the dimension of $W$.

Since $g\circ\mu$ is generically finite onto its image, the images $\Gamma=(g\circ\mu)(C)$ of general members form a covering family of curves on $g(W)$.
On normalisations, the map $C^\nu\to \Gamma^\nu$ is finite of some
degree $s\geq1$. Consequently, by Riemann–Hurwitz, we have
\[
 g(\Gamma^\nu)\leq g(C^\nu),\qquad
 s\,N\cdot\Gamma=(\mu^*g^*N)H^{w-1}
 \leq(\ell C_1)^{w-1}C_0 ,
\]
where the last inequality comes from \eqref{eq:relative-curve-degrees} and the assumption $ \frac{Q^d}{a}\le C_0$. The theorem is thus proved.
\end{proof}

\section{Centres of linear series}
\label{section:centres}
In this section, we revisit a powerful method for constructing
covering families of subvarieties, originating in the seminal
work of Ein, K\"uchle and Lazarsfeld \cite{EKL}. We also establish
upper bounds on the degree of a general member of such a family
and on the canonical degree of its resolution.

Let $Y$ be a normal projective variety of dimension $a$, and let
$P$ be a big and semiample $\Q$-divisor on $Y$. Fix a sufficiently
divisible positive integer $k$ such that $kP$ is Cartier.
For a point $x\in Y_{\rm reg}$ and a positive integer $M$, set
\[
\mathcal K_M(x)
:=H^0\bigl(Y,\mathcal O_Y(kP)\otimes\mathfrak m_x^M\bigr).
\]
Equivalently, $\mathcal K_M(x)$ is the kernel of the jet
evaluation map
\[
H^0\bigl(Y,\mathcal O_Y(kP)\bigr)
\longrightarrow
H^0\bigl(Y,\mathcal O_Y(kP)\otimes
\mathcal O_Y/\mathfrak m_x^M\bigr).
\]
Recall that the Seshadri constant of $P$ at $x$ is defined by
\[
\varepsilon(P;x)
:=
\inf_{\substack{C\subseteq Y\ {\rm irreducible\ curve}\\
                x\in C}}
\frac{P\cdot C}{\operatorname{mult}_x C}.
\]

We take a $s$-integer levels
\[
M_0<M_1<\cdots<M_s
\]
and consider the corresponding filtration of the kernels
\[
\mathcal K_{M_s}(x)\subseteq\cdots\subseteq
\mathcal K_{M_1}(x)\subseteq\mathcal K_{M_0}(x).
\]

\medskip

\subsection{Two sources of centres}
\label{sec:centre-sources}

We describe two situations in which, for every $0\leq i\leq s$,
the linear system $\mathcal K_{M_i}(x)$ is nonzero and its base
locus contains a positive-dimensional irreducible component
passing through $x$. Both situations will arise in the sequel.
\medskip

\noindent \paragraph{\bf Excess vanishing.}
Suppose that \(\mathcal K_{M_s}(x)\ne0\) and \(M_0>k(P^a)^{1/a}\).

If $x$ were isolated in the base locus of $\mathcal K_{M_i}(x)$, then $a$ general members of this same system would have local intersection multiplicity at least $M_i^a$ at $x$. This multiplicity is at most $k^aP^a$ by the degree argument of Subsection~\ref{sec:adjoint}. This contradicts
the choice of \(M_0\).
\smallskip

\noindent \paragraph{\bf A gap between the Seshadri constant and the volume.}
Suppose that
$$\varepsilon(P;x)< (P^a)^{1/a} .$$
Recall that the upper bound
$\varepsilon(P;x)\leq (P^a)^{1/a}$ always holds
\cite[Remark~1.8]{EKL}.
Choose real numbers
$$\varepsilon(P;x)< \eta<\tau_0<\cdots<\tau_s<(P^a)^{1/a}, $$
and set $M_i :=\lceil k\tau_i\rceil$.
We now prove that, for $k\gg 1$, the linear system $\mathcal K_{M_i}(x)$ is nonzero and its base locus contains a positive-dimensional irreducible component passing through $x$.

Since $P$ is big and nef, asymptotic Riemann--Roch gives
\[
h^0\bigl(Y,\mathcal O_Y(kP)\bigr)
=\frac{k^a}{a!}P^a+O(k^{a-1}).
\]
Moreover,  the number of
jet conditions imposed by vanishing to order at least $M_i$
at $x$ is at most $\binom{M_i+a-1}{a}
=\frac{k^a}{a!}\tau_i^a+O(k^{a-1})$.
Consequently,
\[
\dim\mathcal K_{M_i}(x)
\geq \frac{k^a}{a!}\bigl(P^a-\tau_i^a\bigr)+O(k^{a-1}).
\]
Since $\tau_i^a<P^a$, it follows that
$\mathcal K_{M_i}(x)\neq 0$ for every $0\leq i\leq s$
and for $k\gg 1$.

 We now prove that the base locus of $\mathcal K_{M_i}(x)$ contains a positive-dimensional irreducible component passing through $x$.
Since $\varepsilon(P;x) < \tau_i$,  there exists a curve $C$ passing through $x$ such that \(P\cdot C<\tau_i \operatorname{mult}_x C\).
Let $s\in \mathcal K_{M_i}(x)$. If $C$ is not contained in $\Div (s)$,
we have
\[
 kP\cdot C\ge M_i\operatorname{mult}_x C
 \ge k\tau_i\operatorname{mult}_x C
\]
which contradicts the above inequality.
Here the multiplicity on \(C\) is the sum of the orders of
the pulled-back maximal ideal on its normalization. As a consequence, we know that the curve $C$ lies in the base locus of  $\mathcal K_{M_i}(x)$ for every $i$.

\subsection{Multiplicity at a centre common to two levels}
\label{sec:movingcentre}

Throughout this subsection, we assume that $s+1\ge a=\dim Y$ and $\mathcal K_{M_s}(x)\ne0$ at a general point.
Following the differentiation argument of  \cite[Proposition~2.3]{EKL}, we explain here how to construct a covering family of positive-dimensional subvarieties of $Y$ that occur as irreducible components of the base loci at two consecutive levels.  We show also that the gap between these two levels yields a lower bound on the multiplicity of the
corresponding linear system along these subvarieties.

\paragraph{\textbf{Relative base loci.}}
Put \(L=\O_Y(kP)\) and let \(Y^\circ\) be the smooth locus of \(Y\).
Let \(p_i\) be the projections of \(Y^\circ\times Y\) to the $i$-th factor. Let \(\Delta\) be the diagonal of $Y^\circ\times Y$.
For every integer $M\ge 1$, we consider the jet evaluation map
\[
j^{M-1}\colon
H^0(Y,L)\otimes\O_{Y^\circ}
\longrightarrow J^{M-1}(L),
\]
where
\[
J^{M-1}(L):=(p_1)_*\left(
p_2^*L\otimes
\frac{\O_{Y^\circ\times Y}}{\mathcal I_\Delta^M}
\right)
\]
is the bundle of principal parts of order $M-1$, of rank
$\binom{a+M-1}{a}$.
Its fibre at
$x\in Y^\circ$ is the natural evaluation map
\[
H^0(Y,L)\longrightarrow L_x/\mathfrak m_x^M L_x,
\]
and the kernel is precisely
\[
\mathcal K_M(x)
=H^0(Y,L\otimes\mathfrak m_x^M).
\]

We choose a dense open set \(\mathcal U\subset Y^\circ\) on which all
\(j^{M_i-1}\) have constant rank. Then
\(\mathscr K_i=\ker(j^{M_i-1}|_{\mathcal U})\) is a subbundle with
fibre \(\mathcal K_{M_i}(x)\) over \(x\). On \(\mathcal U\times Y\), we consider the evaluation map
\[
 \operatorname{ev}_i:p_1^*\mathscr K_i
 \lhook\joinrel\longrightarrow H^0(Y,L)\otimes\O_{\mathcal U\times Y}
 \longrightarrow p_2^*L .
\]
We define the relative base ideal and the corresponding
reduced base locus by
\(\mathfrak b_i=(\operatorname{im}\operatorname{ev}_i)\otimes p_2^*L^{-1}\) and \(\mathcal B_i=V(\mathfrak b_i)_{\mathrm{red}}\). In
particular, as a set, we have
\[
 \mathcal B_i=\{(x,z)\in\mathcal U\times Y\mid
             s(z)=0\ \text{for every }s\in\mathcal K_{M_i}(x)\}.
\]
The inclusions \(\mathscr K_{i+1}\subseteq\mathscr K_i\) give
\(\mathfrak b_{i+1}\subseteq\mathfrak b_i\) and hence
\(\mathcal B_i\subseteq\mathcal B_{i+1}\). Since \(M_i\ge1\),
each \(\mathcal B_i\) contains the diagonal
\(\Delta_{\mathcal U}\).
\medskip

\paragraph{\textbf{A common component at two consecutive levels.}}
From now on, we assume that, for a general point $x\in Y$,
the fibre of $\mathcal B_0$ over $x$ has a positive-dimensional
irreducible component passing through $x$. This assumption is
satisfied in either of the two situations discussed in
Subsection \ref{sec:centre-sources}.

It follows that $\mathcal B_0$ has an irreducible
component $\mathcal V_0$ containing $\Delta_{\mathcal U}$
and of positive relative dimension over $\mathcal U$.
Starting with such a component $\mathcal V_0$, we inductively
choose an irreducible component $\mathcal V_{i+1}$ of
$\mathcal B_{i+1}$ containing $\mathcal V_i$.
We thus obtain an increasing sequence
\[
\Delta_{\mathcal U}
\subseteq\mathcal V_0\subseteq\mathcal V_1
\subseteq\cdots\subseteq\mathcal V_s.
\]
All the relative dimensions lie between $1$ and $a-1$, since the kernels are nonzero and the base loci are proper. As $s+1\ge a$, some index $i$ satisfies $\dim\mathcal V_i=\dim\mathcal V_{i+1}$.
Then the irreducibility implies that
$\mathcal V_i=\mathcal V_{i+1}$. We denote it by $\mathcal V$.
After shrinking \(\mathcal U\), we may assume that the fibres of \(\mathcal V\to\mathcal U\) are equidimensional and generically smooth.
It follows that, for general $u\in\mathcal U$, every
irreducible component $V$ of $\mathcal V_u$ is a common
irreducible component of both \(\operatorname{Bs}\mathcal K_{M_i}(u)\) and \(\operatorname{Bs}\mathcal K_{M_{i+1}}(u)\).

\medskip

\paragraph{\textbf{Multiplicity along the common component.}}
Let $V$ be an irreducible component of $\mathcal V_u$ for a generic point $u\in Y$. We now show that the gap between the two consecutive levels
$M_i$ and $M_{i+1}$ gives a lower bound on the multiplicity
of $\mathcal K_{M_{i+1}}(u)$ along $V$.

\smallskip

Set \(\ell=M_{i+1}-M_i\). Following the parameter-differentiation argument of \cite[Proposition~2.3]{EKL}, we now prove that,
for a generic point $\eta_V$ of $V$, we have
\begin{equation}\label{centre:gap}
(\mathfrak b_{\mathcal K_{M_{i+1}}(u)})_{\eta_V}
   \subseteq (\mathcal I_V^{\ell+1})_{\eta_V} .
\end{equation}

Let \(u\mapsto s_u\) be a local section
of \(\mathscr K_{i+1}\) and write \(s(u,z)=s_u(z)\). We differentiate $s$ with respect to \(u\). In a fixed basis of
\(H^0(Y,L)\), this differentiates only the coefficients of \(s_u\). So
\(\partial_u^\beta s(u,\cdot)\) is again a global section of \(L\).
Near the diagonal the Taylor expansion of
\(s(u,z)\) in \(z-u\) starts in degree \(M_{i+1}\). Therefore we have
\[
 \ord_{z=u}\bigl(\partial_u^\beta s(u,\cdot)\bigr)
   \ge M_{i+1}-|\beta|\ge M_i
\]
for every $|\beta|\le\ell$.
All these sections $\partial_u^\beta s(u,\cdot)$ belong to \(\mathcal K_{M_i}(u)\), so their values
vanish on \(\mathcal V\).
\medskip

We claim that \(\mathfrak b_{i+1}\subseteq\mathcal I_{\mathcal V}^{\,\ell+1}\) near a general point of \(\mathcal V\).
Recall that both projections of \(\mathcal V\) are dominant. We choose a point \((u,z)\in\mathcal V_{\mathrm{reg}}\) such that both projections are submersions. Put \(c=\operatorname{codim}_{\mathcal U\times Y}\mathcal V\). Surjectivity of the differential of the second projection gives
\[
T_{(u,z)}\mathcal V+(T_u\mathcal U\oplus 0)
   =T_u\mathcal U\oplus T_zY.
\]
Thus we may choose local coordinates \(u=(u',u'')\) so that the first \(c\) coordinate vectors map to a basis of the normal space to \(\mathcal V\). By the implicit function theorem, \(\mathcal V\) is locally the graph \(u'=\gamma(u'',z)\). In the coordinates
$(w:=u'-\gamma(u'',z),u'', z)$,
its ideal is \((w_1,\ldots,w_c)\). At fixed \((u'',z)\), differentiation in \(w\) is differentiation in \(u'\). Hence the coefficient of \(w^\beta\) in the Taylor expansion of \(s\) is
\[
\frac{1}{\beta!}(\partial_{u'}^\beta s)
       \bigl(\gamma(u'',z),u'',z\bigr)=0
       \qquad (|\beta|\leq\ell).
\]
Consequently \(s\in\mathcal I_{\mathcal V}^{\,\ell+1}\). Applying this to a local frame of \(\mathscr K_{i+1}\) proves the claim.

Let  \(u\in Y\) be a general point  and  \(V\) be an irreducible component of \(\mathcal V_u\). At a generic point $\eta_V$ of \(V\), the first projection is smooth, so restricting the equations \(w=0\) to \(\{u\}\times Y\) gives the ideal of \(V\) there. By restricting the ideal inclusion to this fibre, we obtain \eqref{centre:gap}.
\medskip

Finally, we explain how to obtain a covering family of subvarieties of $Y$ whose general members satisfy \eqref{centre:gap}.
After shrinking \(\mathcal U\), there exist a finite étale cover \(\pi:\mathcal U'\to\mathcal U\) and an irreducible component \(\mathcal V'\) of the fibered product \(\mathcal U'\times_{\mathcal U}\mathcal V\) with the following property. For general \(u'\in\mathcal U'\), the fibre \(\mathcal V'_{u'}\subset Y\) is an irreducible component of \(\mathcal V_{\pi(u')}\) containing the mark \(\pi(u')\). In particular, the graph \(u'\mapsto (u',\pi(u'))\) lies in \(\mathcal V'\). Its projection to \(Y\) covers \(\mathcal U\), so the second projection \(\mathcal V'\to Y\) is dominant. The general fibres of \(\mathcal V'\to\mathcal U'\) satisfy the required condition.

\subsection{Degree and adjunction}\label{sec:mass}\label{sec:adjoint}

Let $\mathcal L\subset |kP|$ be a nonempty linear system, and let $V$ be a positive-dimensional irreducible component of its base locus meeting $Y_{\rm reg}$. Suppose that the base ideal has order at least $h\ge1$ at the generic point of $V$. In the preceding construction $\mathcal L$ is the projectivisation of $\mathcal K_{M_{i+1}}(x)$ and $h=M_{i+1}-M_i+1$ by \eqref{centre:gap}. We state the estimates for arbitrary systems because we will also apply this version alter.

\begin{proposition}
Set $a:=\dim Y$, $d:=\dim V$ and $c:=a-d$.
We have
\begin{equation}\label{I:main}
P^d\cdot V\le \frac{k^c}{h^c}P^a.
\end{equation}
\end{proposition}

\begin{proof}
Recall that $V$ is an irreducible component of
$\operatorname{Bs}\mathcal L$ that is not contained in
$Y_{\rm sing}$. By hypothesis we have
\[
\ord_V(\mathfrak b_{\mathcal L})\ge h.
\]
Set $Z_0:=[Y]$. We construct the cycles $Z_j$ inductively
for $1\le j<c$ as follows. Given $Z_{j-1}$, we choose a general member
$G_j\in\mathcal L$ meeting $Z_{j-1}$ properly, and write
\[
G_j\cdot Z_{j-1}
=\sum_W m_W[W]
=B_j+Z_j,
\]
where $W$ runs over the irreducible components of
$|G_j|\cap\operatorname{Supp}Z_{j-1}$ and $m_W$ denotes
the corresponding intersection multiplicity. Here $B_j$ is the sum of the terms for which
$W\subseteq\operatorname{Bs}\mathcal L$ and $Z_j$ is
the sum of the remaining terms.
Finally, we choose a general member $G_c\in\mathcal L$ meeting
$Z_{c-1}$ properly.

Note that every irreducible component of $\operatorname{Supp}B_j$
has dimension $a-j> \dim V$. Since $V$ is an irreducible component
of $\operatorname{Bs}\mathcal L$, no such component can contain
$V$. Therefore we have $V\subseteq\operatorname{Supp}Z_j$ for every $1\le j<c$.

We take a general smooth $c$-dimensional slice transverse to
$V$ at a general point of $V$. Then the restrictions of $G_1,\ldots,G_c$ to this slice have an isolated common zero
at that point, and each vanishes there to order at least $h$.
By the local B\'ezout inequality, we obtain
\begin{equation}\label{bezout}
\operatorname{mult}_V(G_c\cdot Z_{c-1})\ge h^c.
\end{equation}
On the other hand, since $G_j\sim kP$ and $P$ is nef,
for every $1\le j<c$, we have
$$
P^{a-j}\cdot Z_j =kP^{a-j+1}\cdot Z_{j-1}-P^{a-j}\cdot B_j \le kP^{a-j+1}\cdot Z_{j-1}.
$$
By using \eqref{bezout} and iterating the above inequality, we conclude that
$$ h^c(P^d\cdot V)\le P^d\cdot G_c\cdot Z_{c-1}=kP^{d+1}\cdot Z_{c-1}\le \cdots \le k^cP^a.
$$
\end{proof}

\noindent \paragraph{\bf Log canonical centres and subadjunction.}
In the remainder of this subsection, we establish an upper bound
on the canonical degree of a resolution of $V$.

We begin by recalling a version of the subadjunction theorem
due to Fujino--Hashizume \cite[Theorem~1.2]{FH23}.
Let $Y$ be a normal projective variety, and let $\Gamma\ge 0$
be an $\mathbb R$-divisor such that $K_Y+\Gamma$ is
$\mathbb R$-Cartier. Suppose that $V$ is a log canonical
centre of $(Y,\Gamma)$, and let $\nu\colon V^\nu\to V$
denote the normalization. Then there exist a resolution of
singularities $u\colon Z\to V^\nu$ and $\mathbb R$-divisors
$B_Z$ and $M_Z$ on $Z$ such that
\begin{equation}\label{subajt}
K_Z+B_Z+M_Z\sim_{\mathbb R}
(\nu\circ u)^*\bigl((K_Y+\Gamma)|_V\bigr),
\qquad
u_*B_Z\ge 0,\quad M_Z\ \text{is nef}.
\end{equation}

This version of the subadjunction theorem applies to an
arbitrary log canonical centre of $(Y,\Gamma)$.
The original subadjunction theorem for minimal log canonical
centres is due to Kawamata \cite[Theorem~1]{KawamataSA}.
For a version of the subadjunction theorem for generalized
Kähler pairs, see Hacon--P{\accent21 a}un \cite{HP24}.
\medskip

\noindent We recall next the following elementary statement, which will be used later.
\begin{lemme}[The free part of a finitely generated linear series]
\label{lem:sectionimage}
Let $X$ be a projective manifold, and let $D$ be a big
$\Q$-divisor on $X$ with finitely generated section ring.
Resolving the base ideal of the linear system $|mD|$ for a
sufficiently divisible positive integer $m$, we obtain
\[
p\colon W\to X,\qquad \phi\colon W\to Y,\qquad
p^*D=\phi^*P+F,
\]
where $Y$ is the normalized section image, $P$ is an ample
$\Q$-divisor on $Y$, and $F$ is the fixed part of $p^*D$.
Then $\phi$ is birational and we have
\[
P^{\dim X}=\vol_{X}(D),
\]
and every irreducible component of $F$, as well as every
$p$-exceptional prime divisor, is $\phi$-exceptional.

Suppose further that $(X,\Delta)$ is klt and that
\[
K_{X}+\Delta\sim_{\Q}\alpha D
\]
for some $\alpha\in\Q_{>0}$. Let $\Delta^{\rm str}$ denote
the strict transform of $\Delta$ on $W$, and set
$\Delta_Y:=\phi_*\Delta^{\rm str}$. Then
\[
K_Y+\Delta_Y\sim_{\Q}\alpha P,
\qquad (Y,\Delta_Y)\ \text{is klt}.
\]
\end{lemme}


\medskip


Now we apply the construction of Subsection \ref{sec:movingcentre} to the pair $(Y, P)$ constructed in Lemma \ref{lem:sectionimage}. Recall that we have
\[
K_Y+\Delta_Y\sim_{\mathbb Q}\alpha P.
\]
Let $M_0 < M_1 \cdots < M_s$ be the level set and we consider $$\mathcal{K}_{M_i} (x):= H^0\bigl(Y,\mathcal O_Y(kP)\otimes\mathfrak m_x^M\bigr) .$$ 
Let $V$ be the moving center constructed in Subsection \ref{sec:movingcentre} with respect to $M_{i+1}$. 
Let \(c=\operatorname{codim}_Y V\) and \(\ell=M_{i+1}-M_i+1\). 
Let $\mathcal L\subset |kP|$ be the linear system defined by the
jet kernel $\mathcal K_{M_{i+1}}(x)$.
By \eqref{centre:gap}, every member of \(\mathcal L\) vanishes to order at least \(\ell\) along \(V\) at its general point. 

We fix an integer \(r_0>\frac{c}{\ell}\) and choose $r_0$ general members
\(G_1,\ldots,G_{r_0}\in\mathcal L\), and set
\[
 G=\frac{1}{r_0}\sum_{j=1}^{r_0}G_j\sim_{\Q}kP,\qquad
 \lambda=\operatorname{lct}_{\eta_V}(Y,\Delta_Y;G).
\]
Here \(\eta_V\) is the generic point of $V$ and
\(\lambda\) is the largest coefficient for which
\((Y,\Delta_Y+\lambda G)\) is log canonical at \(\eta_V\).
We have the following proposition.

\begin{proposition}
In the above setting, we have  $\lambda \le\frac{c}{\ell}$ and
\(V\) is an lc centre of \((Y,\Delta_Y+\lambda G)\).
Moreover, there exists $\tau\colon Z\to V$ a resolution of singularities such that
\begin{equation}\label{canonicalbound}
 K_Z\cdot Q^{d-1}\le (\alpha+k\lambda)Q^d
       \le \left(\alpha+\frac{ck}{\ell}\right)Q^d ,
\end{equation}
 where $Q:=\tau^*(P|_V)$.
\end{proposition}

\begin{proof}
Since $V$ meets $Y_{\rm reg}$ and is contained neither in $\Supp\Delta_Y$ nor in any other component of the base locus,
there exists a neighbourhood $U$ of $\eta_V$
such that $V\cap U$ is smooth, $\Delta_Y\cap U=\varnothing$ and $\operatorname{Bs}\mathcal L\cap U=V\cap U$.

If $c\ge 2$, let $E$ be the exceptional divisor of the
blow-up of $U$ along $V\cap U$. If $c=1$, take $E=V$.
In either case, the log discrepancy of $E$ with respect
to $(Y,\Delta_Y)$ is equal to $c$. Moreover, by the assumed order of the base ideal, we have
\[
\ord_E(G)
=\frac{1}{r_0}\sum_{j=1}^{r_0}\ord_E(G_j)
\ge \ell.
\]
As $V\cap U$ is smooth and $\Delta_Y\cap U=\varnothing$, we have
\[
0<\lambda
\le\frac{A_{Y,\Delta_Y}(E)}{\ord_E(G)}
\le\frac{c}{\ell}<r_0.
\]
\medskip

We claim that $V$ is an lc centre of
$(Y,\Delta_Y+\lambda G)$. Indeed, since $\mathcal L$ is
base point free on $U\setminus V$, by Bertini, $\sum_{j=1}^{r_0}G_j$ has simple normal crossings
on $U\setminus V$. As $\lambda/r_0<1$, the pair $(U,\Delta_Y+\lambda G)$ is klt on $U\setminus V$.
Let $T$ be a prime divisor over $Y$ computing the log
canonical threshold $\lambda$ at $\eta_V$. Then
\[
A_{Y,\Delta_Y+\lambda G}(T)=0,
\qquad
V\subseteq\operatorname{cent}_Y(T).
\]
If $V\subsetneq\operatorname{cent}_Y(T)$, it would meet $U\setminus V$, contradicting
the fact that the pair is klt on this open set. Hence
$\operatorname{cent}_Y(T)=V$, proving the claim.

\medskip

We next apply \cite[Thm 1.2]{FH23} to \(\Gamma=\Delta_Y+\lambda G\).
Let $\tau\colon Z\to V$ be a resolution of singularities required in \cite[Thm 1.2]{FH23}. Set $Q:=\tau^*(P|_V)$. Since \(K_Y+\Gamma\sim_{\Q}(\alpha+k\lambda)P\),
by \eqref{subajt}, we have
\[
 K_Z+B_Z+M_Z\sim_{\mathbb R}(\alpha+k\lambda)Q ,
\]
where the push-forward of $B_Z$ is effective and $M_Z$ is nef.
Since $Q$ comes from a nef class on the normalization $V^\nu$ of $V$, 
we have $B_Z\cdot Q^{d-1}\ge0$.  As $M_Z$ is nef, we obtain
\begin{equation}
 K_Z\cdot Q^{d-1}\le (\alpha+k\lambda)Q^d
       \le \left(\alpha+\frac{ck}{\ell}\right)Q^d .
\end{equation}
\end{proof}

\part{Proof of the canonical non-vanishing theorem}\label{part:proof}

\section{The Albanese map and a non-vanishing criterion}

\subsection{Strictly positive irregularity}\label{sec:nonvanishing}

Let $X$ be a projective manifold with pseudo-effective canonical bundle $K_X$.
We assume that the non-vanishing theorem holds for $\leq \dim X -1$. 
If the irregularity $q(X)>0$, then we have $\kappa (X) \geq 0$ by the following reason.

To begin with, we consider the Stein factorisation of the Albanese map and obtain
an algebraic fiber space $p: \widehat X\to Y$. As $q (X) >0$, we have $\dim Y \geq 1$ and the base $Y$ admits a generically finite map onto a subvariety
of an abelian variety, and therefore $\kappa(Y)\geq 0$. 

Let $F$ be a generic fiber of $p$. 
Since $K_F=K_{\widehat X}|_F$ is pseudo-effective, the induction hypothesis gives $\kappa(F)\geq 0$.
By using \cite{CPAlb, HPSAlb}, We obtain
\[
 \kappa(X)=\kappa(\widehat X)\ge\kappa(F)+\kappa(Y)\ge0.
\]
The case \(q(X)>0\) is therefore completed.

\subsection{A criterion in terms of covering curves}\label{sec:criteria}
The following criterion reduces the non-vanishing theorem to the construction of covering curves.
\begin{thm}[Non-vanishing and covering curves]\label{thm:small-moving-degree}
Let $X$ be smooth projective with $K_X$ pseudo-effective and not big.
Assume $q(X)=0$ and that the desingularisation of every proper positive-dimensional subvariety
through a very general point of $X$ is of general type.
Fix an ample line bundle $A_X$. Suppose that for each sufficiently large
$k$ there is a covering family of curves with general member $C_k$ such that
the normalisations $C_k^\nu$ have uniformly bounded genus and moreover
\[
 \lim_{k\to\infty}\vol_{X\mid C_k}(K_X+k^{-1}A_X)=0
\]
holds. Then $\kappa(X)=0$.
\end{thm}

\noindent The proof of Theorem~\ref{thm:small-moving-degree} relies on the following statement of independent interest.

\begin{proposition}\label{thm:positive}
Let $X$ be a projective manifold with pseudo-effective canonical bundle $K_X$. Assume that $K_X$ is not big and $q(X)=0$. We assume that every proper positive-dimensional subvariety through a very general point of $X$ is of general type on resolution.

Let $T$ be a closed positive current in $c_1(K_X)$. Suppose there is a rational quotient $X\dashrightarrow B$ with connected general fibre and $\dim B<\dim X$ such that the pullback of $T$ annihilates its vertical directions on a dense Zariski open subset of a resolved graph. Then
\[
 T=[D],\qquad D\geq0\text{ rational},\qquad K_X\sim_{\Q} D,
 \qquad\kappa(X)=0.
\]
\end{proposition}

\begin{proof}[Proof of Proposition~\ref{thm:positive}]
\smallskip
We divide the proof into three steps.

\textbf{Step 1: Minimal quotient and descent of the current.}
We may assume that $B$ has minimal dimension among the manifolds satisfying
the hypotheses of the proposition. By Hironaka's flattening theorem, after
replacing $B$ by a birational model if necessary, we can find a birational
morphism $p\colon W\to X$ and a fibration $h\colon W\to B$ such that every divisor $E\subset W$ with $\operatorname{codim}_B h(E)\geq 2$ is
$p$-exceptional. We have the following diagram.
\[
\begin{tikzcd}
W \arrow[r, "p"] \arrow[dr, "h"'] & X \arrow[d, dashed] \\
                                 & B
\end{tikzcd}
\]
The aim of this step is to show that there exists a positive current $T_B$ on $B$ such that
\begin{equation}\label{eq:descent}
 T=p_*h^*T_B+[D_X]
\end{equation}
for some positive divisorial current $[D_X]$ on $X$.
\medskip

Suppose first that $\dim B>0$. Choose a dense Zariski-open subset
$B^0\subset B$ over which $h$ is smooth with connected fibres. Let
$W^0\subset h^{-1}(B^0)$ be the Zariski-open subset on which $p^*T$
annihilates the vertical directions. After shrinking $B^0$ if necessary,
we may assume that $W^0$ meets every fibre over $B^0$.

In submersion coordinates \((y,z)\) on \(W^0\), contraction with
vertical vector fields shows that \(p^*T\) has only horizontal
coefficients \(a_{ij}(y,z)\,dy_i\wedge d\bar y_j\).
As $T$ is closed, the distributions $a_{ij}(y,z)$ are thus independent of \(z\).
As the fibers are connected, there exists thus a closed positive current \(S^0\) on \(B^0\) such that 
$$p^*T=h^*S^0 \qquad\text{ on } W^0 .$$

To see that $S^0$ has locally finite mass across $B\setminus B^0$, we fix a Kähler form $\omega$ on $W$ and put $r=\dim W-\dim B$. 
Then the positive current $h_*(p^*T\wedge\omega^r)$ dominates $vS^0$ over $B^0$, where $v=\int_{W_b}\omega^r>0$ is constant. Indeed, the omitted analytic subset of each smooth fibre has zero fibre volume, so integration on $W^0$ already gives $vS^0$. The Skoda--El Mir theorem now gives a closed positive trivial extension $S$ to $B$.
The closed current $p^*T-h^*S$ has order zero and is supported on the proper analytic subset $W\setminus W^0$. The support theorem therefore gives
\[
 p^*T=h^*S+[H_o]+[H_v]\quad\text{on }W.
\]
Here $[H_o]$ and $[H_v]$ are divisor-type currents
with finitely many components, $h$-horizontal and $h$-vertical respectively.
Since the pullback of a current from $B$ has zero generic
Lelong number along each horizontal prime divisor, the coefficients of $H_o$ coincide with the generic Lelong numbers of $p^*T$ along those components. In particular, $[H_o]\geq 0$; notice that this might not be the case for $[H_v]$.

\noindent Let $\Delta_j$ be the irreducible components
of codimension one of $B\setminus B^0$. We define
\[
 T_B:= S-\sum_j\nu_{\Delta_j}(S)[\Delta_j] \geq 0.
\]
We next show that $T_B$ satisfies \eqref{eq:descent}. By construction,
$p^*T-h^*T_B$ is divisorial, and we can write
\[
 p^*T-h^*T_B=[H_o]+\sum_i a_i[E_i],
\]
where the $E_i$ are vertical prime divisors with
$h(E_i)\subset B\setminus B^0$. We need to prove that $p_* (\sum_i a_i[E_i]) \geq 0$.  If $h(E_i)$ has codimension one, then
$h(E_i)=\Delta_j$ for some $j$. Since $\nu_{\Delta_j}(T_B)=0$, we have
$a_i\geq 0$. If $h(E_i)$ has codimension at least two, then $E_i$ is
$p$-exceptional by construction. Then we have always $p_* (\sum_i a_i[E_i]) \geq 0$. \eqref{eq:descent} is thus proved.

\medskip

\textbf{Step 2: Negative canonical degree when \(\dim B>0\).}
Since $K_X$ lies on the boundary of the pseudo-effective cone, duality gives a nonzero class
$\gamma\in \overline{Mov}_{\rm NS} (X)$ such that $c_1 (K_X)\cdot \gamma =0$. Then $T \cdot \gamma =0$.
Set $\eta= h_* p^*\gamma$. Then $\eta\in \overline{Mov}_{\rm NS} (B)$.
Thanks to \eqref{eq:descent}, we have $p_* h^* T_B \cdot \gamma=0$.
Then we have
\begin{equation}\label{eq:null}
 \{T_B\}\cdot\eta=0.
\end{equation}

By assumption, the general fibre $F$ of $h$ is of general type, since it is birational to its image in $X$.
Thanks to \cite{KP}, we obtain
\[
 \kappa(K_{W/B})\geq\dim F\geq 1.
\]
Together with Lemma~\ref{lem:bigness-moving-boundary}, we know that $K_W + K_{W/B}$ is big. Then $c_1 (K_W + K_{W/B}) \cdot p^*\gamma >0$.
As $K_X\cdot\gamma=0$, then $K_W \cdot p^*\gamma=0$.
Therefore we obtain
\begin{equation}\label{eq:negative}
 -K_B \cdot \eta = h^* (-K_B) \cdot p^* \gamma =(K_W + K_{W/B}) \cdot p^*\gamma >0.
\end{equation}

\medskip

\textbf{Step 3: Conclusion} Consider the Siu decomposition
$$T_B=N(T_B)+{T_B}_{\rm res}$$
of the current $T_B$. As $\eta \in \overline{Mov}_{\rm NS} (B)$, every component $D$ of $N(T_B)$ satisfies $\eta D=0$.

We first show that $N(T_B)$ has finite support. Otherwise, we choose
distinct components $D_i$ of $N(T_B)$ whose pullbacks via $h$ have nonzero pushforward to $X$. Modulo finitely many base divisors can have
entirely $p$-exceptional pullback, we can ask that the effective divisors
\[
 E_i=p_*h^*D_i
\]
are distinct for different $i$.
Choose more such divisors than the Picard number of $X$. A rational
dependence among their numerical classes, after clearing denominators
and separating positive and negative coefficients, gives distinct
effective integral divisors
\[
 E_+=\sum_i a_iE_i,\qquad E_-=\sum_i b_iE_i,\qquad
 E_+\equiv E_-.
\]
Both sums are nonzero, since every nonzero effective divisor has
positive degree against the appropriate power of an ample divisor.
As $q(X)=0$, we have $E_+\sim_{\Q}E_-$ on $X$. A common multiple
therefore gives two distinct members of the same complete linear
system, so $\kappa(X,E_+)\ge1$. Lemma~\ref{lem:bigness-moving-boundary}
shows that $K_X+E_+$ is big. This contradicts
\[
 (K_X+E_+)\cdot\gamma=K_X\cdot\gamma+\sum_i a_i E_i\cdot\gamma=0.
\]

We have \(\{(T_B)_{\rm res}\}\cdot\eta=0\). By
\eqref{eq:negative}, Theorem~\ref{thm:rational-null} gives a
covering family on a modification of \(B\) on which the complete
restrictions of the pulled-back residual current are given by a
fixed effective divisor. Pull this equality back to the resolved
incidence and apply Corollary~\ref{cor:null}. It gives a null
quotient of \(B\) of positive relative dimension and \((T_B)_{\rm res}\) annihilates the vertical directions on a Zariski
open set. We get thus a contradicting with the minimality of $\dim B$.
This excludes the case \(\dim B>0\). 

If $\dim B=0$, \(T\) vanishes on a dense Zariski open of $X$.
The support theorem gives $T=\sum a_i[D_i]$ for some $a_i >0$.
Hence $\kappa (X) \geq 0$ by \cite{CKPNumEff}. Finally $\kappa(K_X)\geq 1$ would imply bigness by Lemma~\ref{lem:bigness-moving-boundary}, contrary to hypothesis. Thus $\kappa(X)=0$.
\end{proof}
\medskip

\noindent Now Theorem~\ref{thm:small-moving-degree} follows immediately.

\begin{proof}[Proof of Theorem~\ref{thm:small-moving-degree}]
Fix a positive current \(T\) in the class \(c_1(K_X)\).
Theorem~\ref{prop:curve} gives an algebraic null quotient for \(T\),
and Proposition~\ref{thm:positive} gives \(\kappa(X)=0\).
\end{proof}

\section{Vanishing order of pluricanonical sections}\label{section:scalar}
\noindent The main result of this section is the following.

\begin{thm}\label{scalar}
Let $X$ be a projective manifold of dimension $n$, and let $A_X$ be an
ample line bundle on $X$. Assume that every proper subvariety through a
very general point of $X$ is of general type after resolution. Assume
also that $K_X$ is pseudo-effective but not big, so that
\[
 \mu_t := \vol_X(K_X+tA_X)^{1/n}\longrightarrow 0
 \qquad (t\downarrow 0).
\]
Fix a sufficiently small rational number $\varepsilon_0>0$ and choose
positive integers $r(t)$ such that $r(t)\mu_t\to\varepsilon_0$ as
$t\downarrow 0$. Set
\[
 D_t := r(t)(K_X+tA_X).
\]

Then there exists a constant $C(n)$ depending only on $n$ such that,
for every sufficiently small rational number $t>0$ and very
general point $x\in X$, for $k$ sufficiently large and divisible, every nonzero section
$\sigma\in H^0(X,kD_t)$ satisfies
\begin{equation}\label{conclusion}
 \frac{1}{k}\ord_x\sigma
 \leq C(n)\vol_X(D_t)^{1/n}
 \leq 2C(n)\varepsilon_0.
\end{equation}
\end{thm}

\begin{proof}
For each rational $t>0$, \cite{BCHM} implies that the section ring of
$D_t$ is finitely generated. We apply Lemma~\ref{lem:sectionimage} to
$(X,D_t)$ and let $Y_t$ be the normalised image with its ample rational
polarization $P_t$. Then
\begin{equation}\label{normalization}
 \lim_{t\to0}(P_t^n)^{1/n}=\lim_{t\to0}r(t)\mu_t=\varepsilon_0.
\end{equation}

For $n=1$ the bound follows from the degree, with $C(1)=1$. Suppose $n\ge2$. To justify the adjunction coefficient below, choose a general effective $\Q$-divisor $\Delta\sim_{\Q}tA_X$ with $(X,\Delta)$ klt, by dividing a general member of a sufficiently divisible very ample system. Then $K_X+\Delta\sim_{\Q}D_t/r(t)$. Lemma~\ref{lem:sectionimage} supplies the corresponding boundary on $Y_t$. The two models agree at a very general point and the fixed factor is a unit there, so passing to $Y_t$ preserves the vanishing order.
For each integer $1\leq d<n$, fix an integer $b_d$ such
that $|b_dK_W|$ induces a birational map for every smooth projective
$d$-fold $W$ of general type. By \cite{HM}, $b_d$ can be chosen to
depend only on $d$. Choose a positive constant $B(n)$ depending only
on $n$ and set $C(n)$ so that
\begin{equation}\label{B}
 B(n)^n>\bigl(2(n-d)b_d\bigr)^d
 \quad\text{for all }1\leq d<n,
 \qquad
 C(n)=1+(n-1)B(n).
\end{equation}

 Suppose, for a contradiction, that there is a nonzero section
$\sigma\in H^0(Y_t,kP_t)$ such that
\[
 M_* := \ord_x\sigma > C(n)k(P_t^n)^{1/n}
\]
at a very general point $x\in Y_t$.
We apply the construction in Section~\ref{section:centres} to
$(Y_t,P_t)$.  For $k$ large enough, we have
\[
 \ell := \left\lfloor B(n)k(P_t^n)^{1/n}\right\rfloor\geq 1.
\]
We define $n$ levels by
\[
 M_i=M_*-(n-1-i)\ell,\qquad 0\leq i\leq n-1.
\]
Since $C(n)-(n-1)B(n)=1$, we have $M_0>k(P_t^n)^{1/n}$.
The excess-vanishing construction of
Subsections~\ref{sec:centre-sources}--\ref{sec:movingcentre} then gives
a covering centre $V$ at two consecutive levels. Set $d:=\dim V$,
so that $1\leq d<n$. The higher jet kernel has transverse multiplicity
at least
\[
 h=\ell+1>B(n)k(P_t^n)^{1/n}.
\]

Let $\tau\colon\widetilde V\to V$ be a resolution of singularities.
The class $Q=\tau^*(P_t|_V)$ is nef and big, and $\widetilde V$ is
of general type by assumption. The bounds \eqref{I:main} and
\eqref{canonicalbound}, with $\alpha=1/r(t)$, give
\begin{equation}\label{twoestimates}
 \begin{aligned}
 0<Q^d&<\frac{(P_t^n)^{d/n}}{B(n)^{n-d}},\\
 K_{\widetilde V}\cdot Q^{d-1}
 &\leq
 \left(\frac{1}{r(t)}
       +\frac{n-d}{B(n)(P_t^n)^{1/n}}\right)Q^d.
 \end{aligned}
\end{equation}
Applying Lemma~\ref{F:lower} below to $\widetilde V$ with $b=b_d$
and using the second line of \eqref{twoestimates}, we obtain
\begin{equation}\label{onedirect}
 1\leq b_d^d
 \left(\frac{1}{r(t)}
       +\frac{n-d}{B(n)(P_t^n)^{1/n}}\right)^d Q^d.
\end{equation}

By the first line of \eqref{twoestimates} and \eqref{normalization}, the right-hand side of \eqref{onedirect} is strictly less than
\[
 \frac{b_d^d}{B(n)^{n-d}}
 \left(\mu_t+\frac{n-d}{B(n)}\right)^d
 \leq\frac{\bigl(2(n-d)b_d\bigr)^d}{B(n)^n}<1,
\]
where we have taken $t$ so small that $\mu_t\le 1/B(n)$.
This contradicts \eqref{onedirect}. The theorem is thus proved.
\end{proof}

To complete the proof of Theorem~\ref{scalar}, it remains to prove
the following lemma.

\begin{lemme}\label{F:lower}
Let $X$ be an $n$-dimensional projective manifold of general type,
and let $Q$ be a nef and big $\mathbb{Q}$-line bundle on $X$.
Let $b$ be a positive integer such that the linear system $|bK_X|$
induces a birational map. If
\[
 K_X\cdot Q^{n-1}\leq A Q^n
\]
for some constant $A>0$, then
\begin{equation}\label{F:minimum}
 Q^n\geq (bA)^{-n}.
\end{equation}
\end{lemme}

\begin{proof}
Choose a resolution $\pi\colon X'\to X$ of the base locus of
$|bK_X|$, and write
\[
 b\pi^*K_X=H+F,\qquad F\geq 0,
\]
where $H$ is the base-point-free moving part and $F$ is the fixed
part. The morphism defined by $|H|$ is birational onto its image.
Therefore
\begin{equation}\label{F:integer}
 H^n=\deg(\text{image of the morphism defined by }|H|)\geq 1.
\end{equation}

Since $Q$ is nef, we have
\begin{equation}\label{F:KT1}
 H\cdot(\pi^*Q)^{n-1}
 =bK_X\cdot Q^{n-1}-F\cdot(\pi^*Q)^{n-1}
 \leq bA Q^n.
\end{equation}
The Khovanskii--Teissier inequalities for the nef classes $H$ and
$\pi^*Q$ give
\begin{equation}\label{F:KT}
 H^n\leq
 \frac{\bigl(H\cdot(\pi^*Q)^{n-1}\bigr)^n}{(Q^n)^{n-1}}.
\end{equation}
Combining \eqref{F:integer}, \eqref{F:KT1}, and \eqref{F:KT}, we
obtain
\[
 1\leq H^n\leq (bA)^nQ^n.
\]
This proves the lemma.
\end{proof}

\section{The projective bundle and the Wronskian}\label{section:wronskian}\label{section:polarization}

Throughout this section we use the same notation $X$, $A_X$, $\mu_t$, $\varepsilon_0$ and $r(t)$ as in
Theorem~\ref{scalar}.  We consider the product $X\times X$ and let $\pi_i : X\times X \to X$ be the projection to the $i$-th factor.
We consider the vector bundle
$$\O_X(K_X)_1\oplus\O_X(K_X)_2 := \pi_1 ^* K_X \oplus \pi_2 ^* K_X\qquad\text{on } X\times X.$$
We define the projective bundle
$$ Z_X:=\P\bigl(\O_X(K_X)_1\oplus\O_X(K_X)_2\bigr) .$$
Let $p_i : Z_X \to X$ be the natural projection to the $i$-th factor.
Fix an integer $q\ge2$. For sufficiently small rational $t>0$, write $r=r(t)$ and put
\[
 L:=r(t)(K_X+tA_X),\qquad M:=p_1 ^* L+ p_2 ^* L+q\xi, \qquad \xi :=\O_{Z_X}(1) .
\]

The main objective in this section is to show that for every fixed integer $q\ge2$, the moving Seshadri constant of $M$ at a generic point of $Z_X$ cannot exceed $2n+2$ when $t$ is small enough.
This will be a consequence of Theorem~\ref{scalar}, combined with a Wronskian argument.

\subsection{Geometry of the projective bundle}\label{geometricimput}
We first record some basic properties of $Z_X$.
Write \(\pi:Z_X\to X\times X\) for the bundle projection and
\(p_i=\operatorname{pr}_i\circ\pi\) for the two maps to \(X\).
Then the morphisms
\[
p_i^*\O_X(K_X) \to p_1^*\O_X(K_X)\oplus p_2^*\O_X(K_X)
 \longrightarrow \O_{Z_X}(1)
\]
induces two sections
\[
 u_i\in H^0\bigl(Z_X,\O_{Z_X}(1)\otimes p_i^*\O_X(-K_X)\bigr).
\]
We denote their zero divisors by \(D_0=(u_1=0)\) and
\(D_\infty=(u_2=0)\).
Then the following equivalences hold
\[
 \begin{aligned}
 D_0&\sim\xi- p_1 ^* K_X,\\
 D_\infty&\sim\xi- p_2 ^* K_X,\\
 D_0+D_\infty
   &\sim2\xi-\bigl(p_1 ^* K_X+ p_2 ^* K_X\bigr).
 \end{aligned}
\]

The relative Euler sequence gives
$$K_{Z_X/(X\times X)}\sim-2\xi+\pi^*\det \bigl(\O_X(K_X)_1\oplus\O_X(K_X)_2\bigr) .$$
Therefore we have
\begin{equation}\label{eq:bundle-canonical}
 \begin{aligned}
 K_{Z_X}&\sim_{\Q}-2\xi+2\bigl(p_1 ^* K_X +p_2 ^* K_X\bigr),\\
 K_{Z_X}+D_0+D_\infty&\sim_{\Q} p_1 ^* K_X +p_2 ^* K_X .
 \end{aligned}
\end{equation}
The second identity is the starting point for the adjoint construction
in Section~\ref{section:jet}.

\medskip

To bound the volume of $M$, note first that we have
\begin{equation}\label{eq:bundle-sections}
 H^0(Z_X,kM)=\bigoplus_{j=0}^{kq}
 H^0(X,kL+jK_X)\otimes H^0(X,kL+(kq-j)K_X).
\end{equation}
For fixed $q$ we obtain the following estimate, proved in Section~\ref{section:jet} by counting the summands in \eqref{eq:bundle-sections} independently of the Wronskian argument. Put $C_n=(2n+1)!/(n!)^2$. For all sufficiently small $t$,
\begin{equation}\label{boundvol}
 \tfrac12 C_n q\ep_0^{2n}\leq\vol(M)\leq 2C_nq\ep_0^{2n},
 \qquad \vol(M)\longrightarrow C_nq\ep_0^{2n}.
\end{equation}

\medskip

Let $s_1$ and $s_2$ be sections of $kL+jK_X$ and $kL+(kq-j)K_X$, respectively.
In \eqref{eq:bundle-sections}, the map from the \(j\)-th summand sends \(s_1\otimes s_2\) to
\[
 u_1^ju_2^{kq-j}\,p_1^*s_1\,p_2^*s_2.
\]
Set \(L_q=L+qK_X\). For \(j=0\) the coefficient space is
\(H^0(X,kL)\otimes H^0(X,kL_q)\), and for \(j=kq\) it is
\(H^0(X,kL_q)\otimes H^0(X,kL)\). In the first of these summands,
fix a nonzero section \(\sigma\in H^0(X,kL_q)\) on the second
factor. As \(s\) varies in \(H^0(X,kL)\), the sections
\[
 u_2^{kq}\,p_1^*s\,p_2^*\sigma
\]
form a subsystem of \(\lvert kM\rvert\). The factor
\(u_2^{kq}p_2^*\sigma\) contributes a common divisor of zeros.
After resolving the base ideal on the first factor and removing
the fixed divisor, the free part of this subsystem is therefore
the pullback of the free part of \(\lvert kL\rvert\). Using the
summand \(j=kq\) and fixing a section of \(kL\) on the second
factor gives the corresponding comparison with \(\lvert kL_q\rvert\).
Exchanging the factors gives the same comparisons for \(p_2\).
\medskip

\noindent To keep track of these free parts as \(k\) varies, we will use the following simple statement.

\begin{lemme}[Free parts of the coefficient systems]\label{lem:coefficient-free-parts} The following hold.
\begin{enumerate}

\item Set $L_0 :=L$ and $L_q :=L+qK_X$. There exist
a birational morphism $\nu:X'\to X$ with $X'$ smooth, such that for
every $a\in\{0,q\}$, $\nu^* L_a$ admit a $\mathbb Q$-Zariski decomposition
$$\nu^* L_a = N_a + F_a,$$
where $N_a$ is a big semiample $\Q$-divisor on $X'$ and $F_a$ is the fixed part. In particular, there exists an integer $k_0>0$ such that, for $a\in\{0,q\}$ and every multiple $k$ of $k_0$, the free part
of $|\nu^* kL_a|$ is $|kN_a|$.

\item Consider the fibered product \[
 \widetilde Z_X=Z_X\times_{X\times X}(X'\times X'),
\]
let $\rho:\widetilde Z_X\to Z_X$ be the natural morphism, and let
$p_i':\widetilde Z_X\to X'$ be the bundle projection followed by
the projection onto the $i$-th factor. For every multiple $k$ of
$k_0$ and every $(i,a)\in\{1,2\}\times\{0,q\}$, there is a linear
subsystem $\Lambda_{i,a}\subseteq |kM|$ such that, after removing
the fixed divisor of $\rho^*\Lambda_{i,a}$ on $\widetilde Z_X$,
the resulting linear system is exactly the pullback
$(p_i')^*|kN_a|$.
\end{enumerate}
\end{lemme}

\begin{proof}
By \cite{BCHM}, the section rings of \(L_0=r(K_X+tA_X)\) and
\(L_q=(r+q)(K_X+\frac{rt}{r+q}A_X)\) are finitely generated. Thus there exists a birational modification $\nu:X'\to X$, such that $\nu^* L_a$ admits a $\mathbb Q$-Zariski decomposition for
every $a\in\{0,q\}$.
Moreover, each \(N_a\) is semiample and big.

For the first projection, the summands \(j=0\) and \(j=kq\) in
\eqref{eq:bundle-sections} give the two subsystems
\[
 \begin{aligned}
 &u_2^{kq}\,p_2^*\sigma_q\cdot p_1^*H^0(X,kL_0),\\
 &u_1^{kq}\,p_2^*\sigma_0\cdot p_1^*H^0(X,kL_q),
 \end{aligned}
\]
where \(0\ne\sigma_a\in H^0(X,kL_a)\) is fixed. Removing the
divisor of the displayed fixed factor in each row leaves the
pullback of \(|kL_0|\) and \(|kL_q|\), respectively. Their free
parts are therefore \((p'_1)^*|kN_0|\) and \((p'_1)^*|kN_q|\).
Interchanging the two factors gives the assertion for \(p'_2\).
\end{proof}

\subsection{An upper bound for the Seshadri constants}

To begin with, we recall the notion of the moving Seshadri constant of a big line bundle.
\begin{defn}[Moving Seshadri constant]
Let $X$ be a projective manifold and let $L$ be a big line bundle on $X$. Let
$z\notin\mathbf B_+(L)$. Let $s(kL;z)$ denote the largest jet
order separated by $\lvert kL\rvert$ at $z$. The moving Seshadri constant is defined as
$$
 \ep_{\rm mov}(L;z)
 =\limsup_{k\to\infty}\frac{s(kL;z)}{k}.
$$
\end{defn}
We use the same definition for rational divisors, taking sufficiently divisible $k$. For a finitely generated big series this is the ordinary Seshadri constant of the ample polarisation on the normalised section image at corresponding very general points. Indeed, the fixed factor is a unit there and the divisible systems agree. In contrast with the volume in \eqref{boundvol}, the following bound is independent of the fixed fibre degree $q$.

\begin{thm}[Upper bound for the moving Seshadri constant]\label{thm:wronskian-section} Under the assumptions of Theorem~\ref{scalar} the following inequality
\[
 \ep_{\rm mov}(M;z)\le 2n+2
\]
holds at a very general point $z\in Z_X$, provided that we choose $\varepsilon_0>0$ small enough
that $\varepsilon_0<1/100$ and $16C(n)\varepsilon_0<1$, where $C(n)$ is the constant in Theorem \ref{scalar}. 
This holds for any fixed integer
$q\ge2$ and all sufficiently small rational numbers $t>0$.
\end{thm}
The idea of the proof of Theorem~\ref{thm:wronskian-section} is as follows. Suppose that \(|kM|\) separates jets of order \(m_k:=(2n+2)k\) at a general point. We may then choose sections with nonzero Wronskian.
Along the inverse image of the diagonal, the free part of $L$ bounds the rank of the $2m_k$-jet map. The resulting rank drop forces the Wronskian to vanish to high order there. Expanding it in the fibre coordinate and restricting a nonzero coefficient to a general slice gives a section on $X$. After multiplication in a suitable degree, this contradicts Theorem~\ref{scalar}.

\begin{proof}
Fix $t$ sufficiently small that $r(t)\geq 4(2n+2)$ and $r (t)>q+1$.
As above, we set $m_k:=(2n+2)k$ and let
$R_k:=\binom{2n+1+m_k}{2n+1}$ be the rank of the $m_k$-jet bundle of $Z_X$.

\medskip
\noindent\emph{Step 1. The degree estimates on the diagonal.}

Let $\Delta \subset X\times X$ be the diagonal.
Since $\pi_1 ^* K_X$ is isomorphic to $\pi_2 ^* K_X$ over the diagonal $\Delta$, we have $\pi^{-1}(\Delta) =\Delta \times \mathbb P^1$. For each $[a:b]\in\mathbb P^1$, consider
$$\Gamma := \Delta \times [a : b] \subset \pi^{-1}(\Delta) \subset Z_X .$$
Then $\Gamma \simeq X$.
In the first two steps we bound the rank of the pointwise evaluation of $2m_k$-jets at a general point of $\Gamma$ by $R_k/2$. We do this by filtering the infinitesimal neighbourhood of $\Gamma$ by powers of its ideal.
\medskip

Note first that
\[
 \xi|_\Gamma\simeq\O_X(K_X),\qquad M|_\Gamma\sim_{\Q}2L+qK_X.
\]
To estimate sections on the infinitesimal neighbourhoods of $\Gamma$,
we will use a pull-back of $M$ by $\nu\times\nu:X'\times X'\to X\times X$,
where $\nu:X'\to X$ is the resolution in Lemma~\ref{lem:coefficient-free-parts}.
We denote by $\Gamma'\simeq X'$ the corresponding diagonal section and
$\mathcal N^*$ its conormal bundle in $\widetilde Z_X$.
We have the exact sequence
\begin{equation}\label{extensionseq}
 0\longrightarrow\Omega^1_{X'}\longrightarrow\mathcal N^*
     \longrightarrow\O_{X'}\longrightarrow0 .
\end{equation}
We denote by $F_L$ the normalized fixed part corresponding to $L$ so that
$\nu^*L\sim_{\Q}N_0+F_L$, and by $K_{X'/X}=K_{X'}-\nu^*K_X$ the relative canonical bundle of $\nu$.
By Lemma~\ref{lem:sectionimage}, both $F_L$ and $K_{X'/X}$ are
exceptional over the normalised section image of $L$. The projection formula gives
\[
 F_L\cdot N_0^{n-1}=K_{X'/X}\cdot N_0^{n-1}=0,\qquad
 \nu^*L\cdot N_0^{n-1}=N_0^n=\vol_X(L).
\]
Using $\nu^*L=r(t)(\nu^*K_X+t\nu^*A_X)$ and the nefness of $N_0$ and
$\nu^*A_X$, we obtain
\[
 \begin{aligned}
 K_{X'}\cdot N_0^{n-1}
 &=\nu^*K_X\cdot N_0^{n-1}
   =N_0^n/r(t)-t\,\nu^*A_X\cdot N_0^{n-1}
   \le N_0^n/r(t),\\
 \nu^*(2L+qK_X)\cdot N_0^{n-1}
 &=2N_0^n+q\,\nu^*K_X\cdot N_0^{n-1}
   \le(2+q/r(t))N_0^n .
 \end{aligned}
\]
Since $N_0^n\to\varepsilon_0 ^n$ as $t\downarrow0$, we can choose an ample rational class $H$ sufficiently close to $N_0$ so that we have
\begin{equation}\label{wr:eq:finite}
 H^n\le (2\varepsilon_0)^n,\qquad
 K_{X'}\cdot H^{n-1}\le 2H^n/r,\qquad
 \nu^*(2L+qK_X)\cdot H^{n-1}\le 4H^n.
\end{equation}
\medskip

We now apply the generic
cotangent semipositivity \cite{CP} to $\Omega^1_{X'}$. We take a
curve $C$ obtained as a complete intersection of general members of $|\ell H|$, where $\ell$ is an integer sufficiently large and divisible.
Generic semipositivity \cite{CP} gives nonnegative minimal slope for
$\Omega^1_{X'}|_C$. Together with \eqref{extensionseq}, $\mathcal N^*$ has nonnegative minimal slope, and its maximal slope is at most its total degree. We thus obtain
\begin{equation}\label{maixslop}
 \mu_{\min}(\mathcal N^*|_C)\ge0,\qquad
 \mu_{\max}(\mathcal N^*|_C)\le\deg(\mathcal N^*|_C)=K_{X'}\cdot C .
\end{equation}

\medskip
\noindent\emph{Step 2. The rank of the jet map along the diagonal.}
On the pulled-back bundle, the
graded pieces of the restriction of $kM$ to the neighbourhood cut
out by $\mathcal I_{\Gamma'}^{\,2m_k+1}$ are the bundles
\[
 \mathcal F_{k,j}=\O_{X'}\bigl(k\nu^*(2L+qK_X)\bigr)
                    \otimes\operatorname{Sym}^j\mathcal N^*,
 \qquad 0\le j\le 2m_k.
\]
Thanks to \eqref{maixslop}, the maximal slope of $\operatorname{Sym}^j\mathcal N^*|_C$ is at
most $jK_{X'}\cdot C$. It follows from
\eqref{wr:eq:finite} and $r(t)\ge 4(2n+2)$ that
\begin{equation}\label{maxslope}
 \mu_{\max}(\mathcal F_{k,j}|_C)
 \le(4k+2j/r)\ell^{n-1}H^n\le5k\ell^{n-1}H^n .
\end{equation}

We claim that
\begin{equation}\label{dimbound}
h^0 (X', \mathcal F_{k,j} ) \leq \binom{n+j}{n}\bigl(5^nH^nk^n+O(k^{n-1})\bigr) ,
\end{equation}
where the term $O(k^{n-1})$ is
independent of $j$, but depends on everything else - in particular, on the non-effective constant $\ell$. We postpone the proof of \eqref{dimbound} to Lemma~\ref{dimcountlem} and first complete the proof of the theorem.

Fix a point $z=(x,x,[a:b]) \in Z_X$ where $x$ is
in the isomorphism locus of $\nu$. Let $\mathrm{ev}^{2m_k}_z$ be
 the evaluation map
$$
    \mathrm{ev}_{2m_k, z} : H^0 (Z_X, k M) \to H^0 (Z_X, k M \otimes \mathcal{O}_{Z_X} / \mathfrak m_z^{2m_k+1})
$$
At points of $\Gamma'$ over the isomorphism locus of $\nu$, $\mathrm{ev}_{2m_k, z}$ factors, after pullback, through the restriction
to the neighbourhood defined by $\mathcal I_{\Gamma'}^{2m_k+1}$.
Indeed this ideal is contained in the $(2m_k+1)$-st power of the
maximal ideal at each such point. Then we have
\[
 \begin{aligned}
 \operatorname{rk}\mathrm{ev}_{2m_k, z}
 &\le \sum_{j=0}^{2m_k} h^0(X',\mathcal F_{k,j})\\
 &\le (5^nH^nk^n+O(k^{n-1}))\binom{n+1+2m_k}{n+1}.
 \end{aligned}
\]
Dividing by $R_k=\binom{2n+1+m_k}{2n+1}$ and using
$m_k=(2n+2)k$, we obtain
\[
 \limsup_{k\to\infty}\frac{\operatorname{rk}\mathrm{ev}_{2m_k,z}}{R_k}
 \le 5^nH^n\,\frac{2^{n+1}(2n+1)!}{(n+1)!(2n+2)^n}
 \le 2(20\varepsilon_0)^n<\frac12.
\]

In particular, for a very general point $x\in X$ and all sufficiently large $k$ with $kM$ Cartier, the $2m_k$-jet evaluation map
\begin{equation}\label{diagorder}
    \mathrm{ev}_{2m_k, z} : H^0 (Z_X, k M) \to H^0 (Z_X, k M \otimes \mathcal{O}_{Z_X} / \mathfrak m_z^{2m_k+1})
\end{equation}
has rank less than $\frac{R_k}{2}$ at every
point $z =(x,x,[a:b]) \in Z_X$.

\medskip
\noindent\emph{Step 3. Form the Wronskian and estimate its
coefficients along the diagonal.}

Suppose, for a contradiction, that $\ep_{\rm mov}(M;z)>2n+2$ at a very general point $z\in Z_X$.
Then the $m_k$-jet map
\begin{equation}
    \mathrm{ev}_{m_k, z} : H^0 (Z_X, k M) \to H^0 (Z_X, k M \otimes \mathcal{O}_{Z_X} / \mathfrak m_z^{m_k+1})
\end{equation}
has full rank at a general point $z\in Z_X$ for arbitrarily large $k$. Fix such a $k$ for which Step~2 applies,
and choose sections $s_1,\ldots,s_{R_k}\in H^0(Z_X,kM)$ whose
$m_k$-jets are independent at a very general point. Their Wronskian
\[
 \mathcal W_k=j^{m_k}(s_1)\wedge\cdots\wedge j^{m_k}(s_{R_k}) \in H^0 (Z_X, \det J^{m_k}_{Z_X}(\mathcal O_{Z_X}(kM)))
\]
is a nonzero section.

We now estimate the vanishing order of $\mathcal W_k$ along the diagonal $\pi^{-1} (\Delta)$. Fix a very general point $x\in X$ and an arbitrary point $[a:b]\in \mathbb P^1$. Take $z=(x,x,[a:b]) \in \pi^{-1} (\Delta)$. By \eqref{diagorder},
more than $R_k/2$ elements of a basis of
$\operatorname{Span}(s_1,\ldots,s_{R_k})$ can be chosen in the
kernel of the $2m_k$-jet map at $z$. Each of these sections
vanishes to order at least $2m_k+1$ at $z$, so all entries in its
column of the $m_k$-jet matrix vanish to order at least $m_k+1$.
A change of basis multiplies $\mathcal W_k$ by a nonzero constant. Thus the estimate holds for the original determinant. For each fixed $[a:b]$ the order condition is closed in $x$, so it holds everywhere on $\Gamma$. We conclude that
\[
 \ord_z\mathcal W_k\ge \frac{R_k}{2}(m_k+1)\ge kR_k
 \qquad\text{for }z=(x,x,[a:b]), \qquad\text{for every }x\in X, [a:b]\in \mathbb P^1.
\]

Note that the jet bundle $J^{m_k}_{Z_X}(\mathcal O_{Z_X}(kM))$
is filtered by the graded pieces
$\mathcal O_{Z_X}(kM)\otimes\operatorname{Sym}^j\Omega_{Z_X}^1$
for $0\le j\le m_k$. Since
\[
 \binom{2n+1+m_k}{2n+2}=kR_k,
\]
by taking determinants,  we obtain
\[
 \det J^{m_k}_{Z_X}(\mathcal O_{Z_X}(kM))
 \simeq \mathcal O_{Z_X}\bigl(kR_k(M+K_{Z_X})\bigr) .
\]
Set $d_k:=kR_k(q-2)$. The splitting in
\eqref{eq:bundle-sections} gives
\[
 \mathcal W_k
 =\sum_{e=0}^{d_k}u_1^eu_2^{d_k-e}\,\pi^*F_{k,e},
\]
where
\[
 F_{k,e}\in H^0\!\left(X\times X,\,
 \bigl(kR_k(L+2K_X)+eK_X\bigr)\boxtimes
 \bigl(kR_k(L+2K_X)+(d_k-e)K_X\bigr)\right).
\]
In local frames on the chart $u_2\ne0$, write $y$ for the base
coordinates and $u=u_1/u_2$. The local expression of
$\mathcal W_k$ is $\sum_e F_{k,e}(y)u^e$. For every base
multi-index $\beta$ with $|\beta|<kR_k$, the vanishing along
the fibre over $(x,x)$ gives
\[
 \sum_{e=0}^{d_k}
 \bigl(\partial_y^\beta F_{k,e}\bigr)(x,x)\,u^e=0
 \qquad\text{for all }u\in\mathbb C.
\]
Then each coefficient of this polynomial is zero. We thus obtain
\[
 \ord_{(x,x)}F_{k,e}\ge kR_k
 \qquad\text{for all }e.
\]
Since $\mathcal W_k\ne0$, some $F_{k,e}$ is nonzero.

\medskip
\noindent\emph{Step 4. Apply the scalar vanishing bound on $X$.}

By step $3$, we obtain a non zero section $F_{k,e}$ with $\ord_{(x,x)}F_{k,e}\ge kR_k$.  By construction, we have
$$
 F_{k,e}=\sum_i \pi_1^*s_i\otimes\pi_2^*t_i,
$$
where $s_i\in H^0\!\left(X,kR_k(L+2K_X)+eK_X\right)$ and
$t_i\in H^0\!\left(X,kR_k(L+2K_X)+(d_k-e)K_X\right)$.
Since $\ord_{(x,x)}F_{k,e}\ge kR_k$,
a Taylor expansion argument shows that either a linear combination of $\{s_i\}$ or $\{t_i\}$ vanishes to order at least $\frac{kR_k}{2}$ at $x$.
Consequently, there is a nonzero section
$$
 s\in H^0\!\left(X,kR_k\bigl(L+(2+\lambda)K_X\bigr)\right)
$$
that vanishes to order at least $\frac{kR_k}{2}$ at $x$.
Here $\lambda$ is either $\frac{e}{kR_k}$ or $\frac{d_k-e}{kR_k}$.
In particular, $0\le \lambda\le q-2$.
This contradicts Theorem~\ref{scalar}, which bounds the
vanishing order of $s$ at $x$ by $kR_k \cdot 8C(n)\varepsilon_0$.
Indeed, the small constant $\varepsilon_0$ was chosen so that
$8C(n)\varepsilon<\frac{1}{4}$.
\end{proof}

It remains to prove \eqref{dimbound}.
\begin{lemme}\label{dimcountlem}
In the setting of Step 2, we have
\begin{equation}\label{dimbound1}
h^0 (X', \mathcal F_{k,j} ) \leq \binom{n+j}{n}\bigl(5^nH^nk^n+O(k^{n-1})\bigr) .
\end{equation}
\end{lemme}

\begin{proof}

We begin with the following simple observation.
Let $V$ be a vector bundle of rank $e$ on a smooth curve $C$, and suppose that its maximal slope is at most $B$, where $B\ge 0$.
Then the evaluation map at $\lfloor B\rfloor+1$ distinct points is injective.
Indeed, its kernel is the space of global sections of $V$ twisted by the negative of the sum of those points. This twisted bundle has negative maximal slope, so it has no nonzero global sections. Consequently,
\begin{equation}
h^0(C,V)\leq e\bigl(\lfloor B\rfloor+1\bigr).
\end{equation}

Fix a sufficiently large and divisible integer $\ell$ and set $A_\ell:=\ell H$.
Assume that the curve $C$ above is the last member of the sequence
$X'=X_0\supset X_1\supset\cdots\supset X_{n-1}=C$,
where $X_i$ is the complete intersection of $i$ general members of $|A_\ell|$.
For a vector bundle $\mathcal E$ on $X_i$, we have the exact sequence
$$
0\longrightarrow\mathcal E(-(m+1)A_\ell)
\longrightarrow\mathcal E(-mA_\ell)
\longrightarrow(\mathcal E|_{X_{i+1}})(-mA_\ell)
\longrightarrow 0.
$$
Since $A_\ell$ is ample, $H^0(X_i,\mathcal E(-mA_\ell))=0$ for all sufficiently large $m$.
Summing the inequalities obtained from the exact sequence over $m\geq 0$ gives
$$
h^0(X_i,\mathcal E)
\leq
\sum_{m\geq 0}
h^0\bigl(X_{i+1},(\mathcal E|_{X_{i+1}})(-mA_\ell)\bigr).
$$

Starting with $\mathcal E=\mathcal F_{k,j}$ on $X_0$ and applying this inequality successively to the resulting twisted restrictions, we obtain
$$
h^0(X',\mathcal F_{k,j})
\leq
\sum_{m_1,\ldots,m_{n-1}\in\mathbb Z_{\geq 0}}
h^0\bigl(C,\mathcal F_{k,j}|_C(-(m_1+\cdots+m_{n-1})\ell H)\bigr).
$$
Since $\ell H\cdot C=\ell^nH^n$ and
$\mu_{\max}(\mathcal F_{k,j}|_C)\leq 5k\ell^{n-1}H^n$ by \eqref{maxslope},
the twisted bundle on $C$ has negative maximal slope whenever
$\sum_i m_i>5k/\ell$, uniformly in $j$.
Thus at most $(1+5k/\ell)^{n-1}$ tuples contribute to the sum.
By the curve estimate above, each contributing term is at most
$\binom{n+j}{n}(5k\ell^{n-1}H^n+1)$.
Therefore,
$$
h^0(X',\mathcal F_{k,j})
\leq
\binom{n+j}{n}(5k\ell^{n-1}H^n+1)(1+5k/\ell)^{n-1}
=
\binom{n+j}{n}\bigl(5^nH^nk^n+O(k^{n-1})\bigr).
$$
\end{proof}

\section{Construction of covering curves I: the nef case}\label{nefcase}
We next discuss the last important step in the proof of the main statement in the introduction. Since this is one of the most technically demanding part of the survey, we have decided to first discuss the particular case below, which already contains most of the important ideas of the proof. Hopefully this will make the reading of the next section easier to digest.

\begin{thm}\label{coveringnef}
Assume the hypotheses of Theorem~\ref{scalar}. Suppose also that $K_X$ is nef and that
good log minimal models exist for projective log canonical pairs
of dimension at most $n-1$ with real boundary and pseudo-effective
adjoint divisor.
Suppose that \(q(X)=0\)
	and \(0<\nu(K_X)<n\).

    Then for every small rational number $t>0$, there is a covering family of curves on \(X\)
	whose general member \(C_t\) satisfies
	\[
	g(C_t^\nu)\leq \delta_0,\qquad
	\vol_{X\mid C_t}(K_X+tA_X)\leq \frac{\delta_1}{r(t)},
	\]
	where \(\delta_0, \delta_1\) are independent of \(t\), and \(r(t)\) is as in
	Theorem~\ref{scalar}. In particular the restricted volumes tend to
	zero as \(t\downarrow0\).
\end{thm}
We first give the argument in the nef case. The general case follows in Section~\ref{section:jet}. Choose $\varepsilon_0$ as in Theorem~\ref{thm:wronskian-section}, small enough that $(n+1)\varepsilon_0^n<1$.
For sufficiently small rational $t>0$, set
\[
 L=r(t)(K_X+tA_X),\qquad M=p_1^*L+p_2^*L+q\xi,\qquad
 \xi=\O_{Z_X}(1).
\]
Here we recall that $r(t)$ is chosen so that
$r(t)\vol_X(K_X+tA_X)^{1/n}\to\varepsilon_0$.
Fix an integer $q\in \mathbb N$ such that
\begin{equation}\label{choixq}
q \cdot \ep_0 ^{2n} \geq  (8n +12)^{2n+1}
\end{equation}

   \begin{proof}

   	\textbf{Step 1: Construction of the covering family on $Z_X$}

As $K_X$ is nef, $\O_X(K_X)_1\oplus\O_X(K_X)_2$ is nef on $X\times X$.
Thus $\xi$ is nef and relatively ample, and $M$ is ample. By \eqref{boundvol} and \eqref{choixq}, for sufficiently small $t$ we have
\begin{equation}\label{lowerbound}
 (4n+6)^{2n+1}\leq\tfrac12 C_nq\ep_0^{2n}
 \le M^{2n+1}\le 2C_nq\ep_0^{2n}.
\end{equation}
For adjunction we may take $\alpha=3/r$ with $r=r(t)$. Indeed,
\[
 \alpha M-K_{Z_X}\sim_{\Q}
 (2+3q/r)\xi+\sum_{i=1}^2 p_i^*(K_X+3tA_X)
\]
is ample. A general effective rational representative with sufficiently small coefficients gives the required klt boundary. Let $t$ small enough such that $\alpha\le1$.

By Theorem~\ref{thm:wronskian-section}, we have $\ep(M;x)\leq 2n+2$ at a very general point $x\in Z_X$.
Take $\tau_i=2n+4+i$ for every $0\leq i\leq 2n+1$.
Then the conditions required in Subsection~\ref{sec:centre-sources} are satisfied, namely
\[
  \ep(M;x)\leq 2n+2<\tau_0<\cdots<\tau_{2n+1}
  <(M^{2n+1})^{1/(2n+1)}.
\]
Thus, the jet kernels are nonzero by the volume bound, while the
Seshadri bound forces their base loci to have positive-dimensional
components through the marked point. The constructions in
Subsections~\ref{sec:centre-sources}--\ref{sec:movingcentre}
give a moving centre $V\subset Z_X$ at two consecutive levels.
The higher kernel has transverse multiplicity at least
\[
  h=\lceil k\tau_{i+1}\rceil-\lceil k\tau_i\rceil+1
  >k.
\]

Let $\widetilde V\to V$ be a smooth resolution of the centre
$V\subset Z_X$, and let $M_{\widetilde V}$ be the pullback of $M$ to
$\widetilde V$. Set $d:=\dim V$ and $c:=2n+1-d$. Applying
\eqref{I:main} and \eqref{canonicalbound} with adjoint coefficient
$3/r(t)$, we obtain
\begin{equation}\label{centreestimatesnef}
  0< M_{\widetilde V}^d
  \leq M^{2n+1}, \qquad\text{and}\qquad
  K_{\widetilde V}\cdot M_{\widetilde V}^{d-1}
  \leq (1+c)M_{\widetilde V}^d.
\end{equation}

   	\medskip

We denote by $\widetilde{p}_i: \widetilde{V} \to X$ the induced projection in the $i$-th direction. There are two cases:

Case $(i)$: The general fibres of both $\widetilde{p}_1$ and $\widetilde{p}_2$ are zero-dimensional.

Case $(ii)$: The general fibres of at least one of the morphisms $\widetilde{p}_1$ and $\widetilde{p}_2$ have dimension at least one.

We discuss these two cases separately in the next two steps.
   \medskip

\textbf{Step 2. Analysis of case $(i)$}

In this case, we have $\dim \widetilde{V} \leq \dim X = n$. There are two possibilities.

\textbf{Case $(i.1)$} If $\dim \widetilde{V} < n$, then for each $i$, the image $p_i(V) \subset X$ is a proper subvariety passing through a very general point. By assumption, a desingularisation of $p_i(V)$ is of general type. It follows that $\widetilde{V}$ is also of general type. Using \eqref{centreestimatesnef}, we can apply Theorem~\ref{lem:boundedcurves} to $\widetilde{p}_i \colon \widetilde{V} \to X$. Thus $X$ is covered by curves $C_t$ satisfying
$$
g(C_t^\nu) \leq \delta_0
\qquad \text{and} \qquad
r(t)(K_X + tA_X) \cdot C_t \leq \delta_1
$$
for some uniform constants $\delta_0$ and $\delta_1$. Since $K_X + tA_X$ is nef, \eqref{degreeint} gives
$$
\vol_{X\mid C_t}(K_X+tA_X) \leq \frac{\delta_1}{r(t)}.
$$
This proves the theorem in this case.

\medskip

\textbf{Case $(i.2)$} If $\dim \widetilde{V} = n$, then $p_1(V) = p_2(V) = X$. We have
\begin{equation}\label{eq:correspondence-ramificationnef}
    K_{\widetilde{V}} = (\widetilde{p}_i)^*K_X + R_i,
    \qquad R_i \geq 0,
\end{equation}
where $R_i$ is the ramification divisor.

Take a smooth family $p:\mathcal U\to S$ of resolutions of general centres with dominant evaluation $e:\mathcal U\to Z_X$. We may cut the parameter space by general hyperplanes until $\dim S=n+1$, preserving dominance. Put $e_i=p_i\circ e$.
\[
\begin{gathered}
\begin{tikzcd}[column sep=large, row sep=large]
\widetilde{V}=p^{-1}(s)
  \arrow[r, hook, "i"]
& \mathcal{U}
  \arrow[d, "p"']
  \arrow[r, "e"]
& Z_X
  \arrow[r, "p_1"]
  \arrow[d, "p_2"']
& X \\
& S & X
\end{tikzcd}
\\[0.75em]
e_i := p_i \circ e,
\qquad \rho_i := e_i \circ i
\qquad (i=1,2).
\end{gathered}
\]
Given a vector $\eta \in T_sS$, we take a local lift $\widetilde{\eta}$ under $dp$, and define
$$
\sigma_i := \widetilde{\eta} -
(d\rho_i)^{-1}de_i(\widetilde{\eta}).
$$
On the locus where $d\rho_i$ is invertible, this formula gives the unique lift satisfying $dp (\sigma_i) = \eta$ and $de_i(\sigma_i) = 0$. The lift extends meromorphically with poles bounded by $R_i$. Set $R := R_1 + R_2$. The difference $\sigma_1 - \sigma_2$ then defines the map
\begin{equation}\label{eq:correspondence-tangentnef}
    T_sS \longrightarrow
    H^0(\widetilde{V}, T_{\widetilde{V}} \otimes \O_{\widetilde{V}}(R)),
    \qquad \eta \longmapsto \sigma_1 - \sigma_2.
\end{equation}

We now show that the evaluation map
\begin{equation}\label{surjnef}
    H^0(\widetilde{V}, T_{\widetilde{V}} \otimes \O_{\widetilde{V}}(R))
    \longrightarrow
    (T_{\widetilde{V}} \otimes \O_{\widetilde{V}}(R))_x
\end{equation}
is surjective for a general point $x \in \widetilde{V}$. At such a point, both $d\rho_i$ are invertible and $d(e_1,e_2)$ is surjective. Given a vector $v \in T_x \widetilde{V}$, we choose $u \in T_x\mathcal U$ such that $de_1(u) = 0$ and $de_2(u) = d\rho_2(v)$. Then $u$ and $u-v$ are the respective lifts of $dp(u)$, so their difference is $v$. Thus the sections arising from \eqref{eq:correspondence-tangentnef} span $T_x\widetilde{V}$, and the evaluation map \eqref{surjnef} is surjective.

We now take $n$ general sections
$$
s_1, \ldots, s_n \in
H^0(\widetilde{V}, T_{\widetilde{V}} \otimes \O_{\widetilde{V}}(R)).
$$
The surjectivity of \eqref{surjnef} implies that their wedge product $s := s_1 \wedge \cdots \wedge s_n$ is a nonzero section of $H^0(\widetilde{V}, nR - K_{\widetilde{V}})$. Hence
\begin{equation}\label{correspondence-signednef}
    K_{\widetilde{V}} \sim nR - \operatorname{Div}(s).
\end{equation}
Set $B_0 := (R + \operatorname{Div}(s))_{\mathrm{red}}$. Since $B_0 \leq R + \operatorname{Div}(s)$, \eqref{correspondence-signednef} gives
\begin{equation}\label{eq:correspondence-degreenef}
\begin{aligned}
 (K_{\widetilde V}+B_0)M_{\widetilde V}^{n-1}
 &\le(n+1)R M_{\widetilde V}^{n-1}\\
 &\le 2(n+1)K_{\widetilde V} M_{\widetilde V}^{n-1}
 \le 2(n+1)(n+2)M_{\widetilde V}^n .
\end{aligned}
\end{equation}

Finally, take a log resolution $\mu \colon \widehat V \to \widetilde{V}$ of $(\widetilde{V}, B_0)$ and let $B$ be the reduced union of the strict transform of $B_0$ and the exceptional divisors of $\mu$. Then
$$
K_{\widehat V}
\sim n\mu^*R - \mu^*\operatorname{Div}(s)
  + K_{\widehat V/\widetilde{V}},
$$
and the right-hand side is supported on $B$. By Theorem~\ref{prop:signed}, $K_{\widehat V} + B$ is big. Its degree against $(\mu^*M_{\widetilde{V}})^{n-1}$ equals the left-hand side of \eqref{eq:correspondence-degreenef}. Applying Theorem~\ref{lem:boundedcurves} to $\widehat V \to X$ and $K_{\widehat V} + B$, the same argument as at the end of Case $(i.1)$ completes the proof.
\medskip

\textbf{Step 3. Analysis of Case $(ii)$}
Put $r_i=\dim V-\dim p_i(V)$. After exchanging the factors we can suppose that $1\le r_1\le n$. Indeed, if $r_1=n+1$, then $V=p_1^{-1}(p_1(V))$ and $r_2=1+\dim p_1(V)\le n$.

Choose a very general point $z$ of the moving incidence on $V$ and put $y=p_1(z)$. The slice and its polarisation are
\[
 Z_{X,y}=\P(\O_X\oplus\O_X(K_X)),\qquad
 M_y=\pi_y^*L+q\xi_y,
\]
where $\pi_y: Z_{X,y} \to X$ is the projection to $X$. Let $F_0$ be the component of $V\cap Z_{X,y}$ through $z$. Set $e:=\dim F_0$. 
We now restrict the linear system to $M_y |_{F_0}$. 
Its base ideal still has radical $\mathcal I_{F_0}$ locally at $z$ and is contained in $\mathcal I_{F_0}^h$, by restriction of the corresponding inclusions on $Z_X$. In particular the restricted system is nonzero since $e<n+1$.

Let $F\to F_0$ be a resolution and $Q$ the pullback of $M_y|_{F_0}$. By applying the degree and adjunction estimates in subsection \ref{sec:adjoint} to $M_y|_{F_0}$, we obtain
\[
 0<Q^e\le M_y^{n+1},\qquad K_F\cdot Q^{e-1}\le (1+n+1-e)Q^e.
\]
As $M_y^{n+1} \sim (n+1)q\varepsilon_0^n<q$, $F_0$ cannot be a fibre of $\pi_y$.
\medskip

Set $W:=\pi_y(F_0)$ and $w:=\dim W>0$. There are three cases.

If $e=w<n$, then $F$ is of general type. We can thus produce a covering family of curves as in the Case $(i.1)$.

If $e=w=n$, since $F_0$ lies in a fiber of $\widetilde{p}_1$, by the construction in Section \ref{geometricimput}, we have
$$
K_{F_0} = \widetilde{p}_2^*K_X + [R_2]
\qquad\text{and}\qquad
\widetilde{p}_2^*K_X = [D_0]-[D_\infty]
\qquad\text{on } F_0,
$$
where $R_2 \geq 0$ is a ramification divisor. For a general fiber $F_0$, neither $F_0$ is contained in $[D_0]$ nor in $[D_\infty]$. Hence, we obtain
$$
K_{F_0} = [D_0 \cap F_0]-[D_\infty \cap F_0]+[R_2]
\qquad\text{on } F_0.
$$
Set
$$
B_0 := \bigl([D_0 \cap F_0]+[D_\infty \cap F_0]+[R_2]\bigr)_{\rm red}.
$$
Let $\mu : \widehat{F} \to F_0$ be a log resolution of $(F_0,B_0)$, and let $B$ be the reduced union of the strict transforms of the components of $B_0$ and the exceptional divisors of $\mu$. By the same argument as in Case $(i.2)$, we know that $K_{\widehat{F}}+B$ is big and we can produce a covering family of curves as in the Case $(i.1)$.

If $e>w$, then $F_0=\pi_y^{-1}(W)$ and $e=w+1$. Let $\tau:\widetilde W\to W$ be a desingularisation and take $F=\P_{\widetilde W}(\O\oplus\tau^*\O_X(K_X))$. Since $w<n$, $K_{\widetilde W}$ is big. Then
\[
 K_F+(3/q)Q\sim_{\Q} \pi_y ^*(K_{\widetilde W}+\tau^*K_X+(3/q)\tau^*L).
\]
is big. Moreover we have $f^*K_{\widetilde W}\cdot Q^{e-1}\le (K_F+(3/q)Q)\cdot Q^{e-1}$. Then we can produce a covering family of curves as in the Case $(i.1)$.
\end{proof}

\section{Construction of covering curves II: the general case}\label{section:jet}

\noindent The aim of this section is to prove the following theorem in full generality.

\begin{thm}[Covering curves of small restricted canonical volume]\label{prop:83}
Let $X$ be a projective manifold of dimension $n$ such that every proper positive-dimensional subvariety through a very general point of $X$ is of general type after resolution. We assume moreover that good log minimal models exist for projective log canonical pairs of dimension less than $n$ with real boundary and pseudo-effective adjoint. Fix an ample line bundle $A_X$ on $X$ and assume that $K_X$ is pseudo-effective.

Suppose that \(q(X)=0\) and \(0<\nu(K_X)<n\). For all sufficiently large integers \(j\),
with \(t=1/j\), there is a covering family of curves on \(X\)
whose general member \(C_t\) satisfies
\[
  g(C_t^\nu)\leq \delta_0,\qquad
  \vol_{X\mid C_t}(K_X+tA_X)\leq \frac{\delta_1}{r(t)},
\]
where \(\delta_0, \delta_1\) are independent of \(t\), and \(r(t)\) is as in
Theorem~\ref{scalar}. In particular the restricted volumes tend to
zero as \(t\downarrow0\).
\end{thm}

We keep the notation of Section~\ref{section:polarization} and write $\varepsilon=\varepsilon_0$. For small positive rational $t$ put
\[
 L=r(t)(K_X+tA_X),\qquad
 M=p_1^*L+p_2^*L+q\xi,\qquad \xi=\O_{Z_X}(1).
\]
Here we recall that $r(t)$ is chosen so that
$r(t)\vol_X(K_X+tA_X)^{1/n}\to\varepsilon$.
\medskip

\noindent Before starting the proof of Theorem~\ref{prop:83}, we will need the preliminary results of Subsections~\ref{sec:curve-parameters}--\ref{sec:fiber-polarization}.

\subsection{Choice of parameters}\label{sec:curve-parameters} To start with, we
fix a small constant $\varepsilon>0$ as in Theorem~\ref{thm:wronskian-section}, and
choose a rational number $\delta$ and an integer $q\ge\delta$ with the following properties
\begin{equation}\label{deltachoice}
 \delta>2,\qquad \delta^n > 2(n+1)\varepsilon^n,
\end{equation}
and
\begin{equation}\label{qchoice}
 \frac{(2n+1)!}{4(n!)^2}q\varepsilon^{2n}>
 \bigl(2n+4+(2n+1)\delta\bigr)^{2n+1}.
\end{equation}

\subsection{Volume of the bundle polarization}
As we have already seen, the bundle $M$ is big, and its volume can be made
arbitrarily large by increasing $q$. To quantify this, we use the following
elementary argument to bound the dimensions in \eqref{eq:bundle-sections}.

Fix a rational number $\eta$ with $0<\eta<t$ such that $L-q\eta A_X$
is big. Since $K_X+\eta A_X$ is big and $A_X$ is ample, we can choose
an integer $b>0$ such that
$$
 b(K_X+\eta A_X),\qquad b\eta A_X,\qquad b(t-\eta)A_X
$$
are Cartier divisors, each with a nonzero section. Fix an ample line
bundle $H$ such that $H+sK_X$ has a nonzero section for every integer
$0\le s<b$.

Let $k$ be a sufficiently divisible positive integer with $b\mid k$.
For each integer $0\le j\le kq$, write $j=b\ell+s$ with $0\le s<b$.
Then
$$
\begin{aligned}
 (kL+jK_X)-\bigl(k(L-q\eta A_X)-H\bigr)
 &=\ell b(K_X+\eta A_X)
   +\left(\frac{kq}{b}-\ell\right)b\eta A_X+(sK_X+H),\\
 \bigl(k(1+q/r)L+H\bigr)-\bigl(kL+(kq-j)K_X\bigr)
 &=\ell b(K_X+\eta A_X)
   +\left(\frac{kq}{b}-\ell\right)b\eta A_X\\
 &\quad+\frac{kq}{b}\,b(t-\eta)A_X+(sK_X+H).
\end{aligned}
$$
Every summand on the right-hand sides has a nonzero section. Using
the first identity as written and the second with $kq-j$ in place
of $j$, we obtain
\begin{equation}\label{eq:coefficient-count}
 h^0(X,k(L-q\eta A_X)-H)
 \le h^0(X,kL+jK_X)
 \le h^0(X,k(1+q/r)L+H)
\end{equation}
for every integer $0\le j\le kq$.

Combining \eqref{eq:bundle-sections} and \eqref{eq:coefficient-count}
gives
\begin{equation}\label{twobound}
 \frac{(2n+1)!}{(n!)^2}q\,\vol_X(L-q\eta A_X)^2
 \le \vol_{Z_X}(M)
 \le \frac{(2n+1)!}{(n!)^2}q(1+q/r)^{2n}\vol_X(L)^2.
\end{equation}
First let $\eta\downarrow0$ for fixed $t$ in the lower bound, using continuity of volume.
Recall that $0<\eta<t$, that $\vol_X(L)\to\varepsilon^n$ as $t\to 0$,
and that $r(t)\to\infty$ as $t\to 0$. For fixed $q$,
\eqref{twobound} therefore yields
\begin{equation}\label{volumebounds}
 \lim_{t\to 0}\vol_{Z_X}(M)
 =\frac{(2n+1)!}{(n!)^2}q\varepsilon^{2n}.
\end{equation}

\subsection{Finite generation} We exhibit a klt boundary whose adjoint is $\Q$-linearly equivalent to $(r+1)M/r^2$, where $r=r(t)$. Finite generation then gives an ample polarisation on the section image, preserving both the volume and the moving Seshadri constant at a very general point. The coefficient $(r+1)/r^2$ tends to zero, which will control the canonical degrees of the centres.

\begin{lemme}\label{finitgen}
Fix $q\geq1$ and recall that $r=r(t)$.
For every sufficiently small rational $t>0$, there is an effective
rational divisor
\[
 \Xi\sim_{\Q}\xi+
 \frac{r(r+1)t}{2r+q(r+1)}\bigl((A_X)_1+(A_X)_2\bigr)
\]
containing neither $D_0$ nor $D_\infty$, such that the boundary
\[
 \Delta_0=\left(1-\frac1r\right)(D_0+D_\infty)
             +\frac{2r+q(r+1)}{r^2}\Xi
\]
satisfies
\[
 (Z_X,\Delta_0)\text{ is klt},\qquad
 K_{Z_X}+\Delta_0\sim_{\Q}\frac{r+1}{r^2}M.
\]
Moreover, we have
\[
 \left(Z_X,D_0+D_\infty+\frac{2r+q(r+1)}{r^2}\Xi\right)
 \quad\text{is plt}.
\]
\end{lemme}

\begin{proof}
Since the two axes $D_0$ and $D_\infty$ are smooth and disjoint, we infer that
$(Z_X,D_0+D_\infty)$ is plt.
We now construct $\Xi$. Set $c :=\frac{r(r+1)t}{2r+q(r+1)}$ and $A:=(A_X)_1+(A_X)_2$.
Then $(K_X)_1+cA$ and $(K_X)_2+cA$ are big on
$X\times X$.
Choose a sufficiently divisible integer $N$
and nonzero sections
\[
a_i\in H^0\bigl(X\times X,
  N(K_X)_i+NcA\bigr),\qquad i=1,2.
\]
In local homogeneous fibre coordinates $[u_1:u_2]$, we define
\[
s=a_1u_1^N+a_2u_2^N \in H^0 (Z_X, N(\xi+cA)) .
\]
Set
$$\Xi :=\frac{1}{N}\operatorname{div}(s) .$$
The restriction of $\Xi$ to
$D_0=\{u_1=0\}$ is defined by $a_2u_2^N$, and its
restriction to $D_\infty=\{u_2=0\}$ by $a_1u_1^N$.
Neither is identically zero, so $\Xi$ contains neither $D_0$ nor $D_\infty$.

For sufficiently small $t$, we have
\[
 \begin{aligned}
 \mu_t&\geq t(A_X^n)^{1/n},\\
 c= \frac{r(r+1)t}{2r+q(r+1)}
 &\leq\frac{rt}{q}
 \leq\frac{2\ep}{(A_X^n)^{1/n}}.
 \end{aligned}
\]
On the smooth bundle and on each axis, the degrees of $\Xi$ and
its effective restrictions against fixed very ample classes are
bounded. This bounds their multiplicities and gives a uniform
positive lower bound for their log canonical thresholds by
$\operatorname{lct}\geq1/\operatorname{mult}$.
Set
\[
 \theta :=\frac{2r+q(r+1)}{r^2}.
\]
As $\theta \to 0$ when $t\to 0$, the threshold bounds above imply that \((Z_X,2\theta\Xi)\) and \((D_0,2\theta\Xi|_{D_0})\), \((D_\infty,2\theta\Xi|_{D_\infty})\) are klt for sufficiently small \(t\).
\medskip

The pair \((Z_X,2\theta\Xi)\) is klt on $Z_X \setminus (D_0 \cup D_\infty)$.
It remains to study the singularity near $D_0 \cup D_\infty$.
Since  $D_0$ and $D_\infty$ are smooth and disjoint, it suffices to work near a point of
them, with local coordinates \(D_i=(z_1=0)\). Let \(s\) be a
local equation of \(N \cdot \Xi\) and put
\[
 \varphi=\frac{2\theta}{N}\log|s|^2.
\]
For every integer $\ell \in\mathbb N$, we consider the ramification map
\(\pi_\ell(w,z')=(w^\ell,z')\) near $(z_1=0)$.  As \((D_i,2\theta\Xi|_{D_i})\) is klt,
the restriction of
\(e^{-\varphi\circ\pi_\ell}\) to \(w=0\) is locally integrable. By Ohsawa--Takegoshi \cite{OT87}, the constant function $1$ on $w=0$ extends locally to a holomorphic function $F$ with $|F|^2e^{-\varphi\circ\pi_\ell}$ integrable. Since $F$ is a unit at the point in question, $e^{-\varphi\circ\pi_\ell}$ is locally integrable there. Now
\[
\pi_\ell^*\!\left(
   |z_1|^{-2(1-1/\ell)}e^{-\varphi}\,dV_{z_1,z'}
 \right)
 =\ell^2 e^{-\varphi\circ\pi_\ell}\,dV_{w,z'}.
\]
Thus the weight \(|z_1|^{-2(1-1/\ell)}e^{-\varphi}\) is locally
integrable for every \(\ell\in\mathbb N\).
Therefore $(Z_X, \Delta_0)$ is klt and the pair
$$(Z_X,D_0+D_\infty+2\theta\Xi)$$
is log canonical.
For every exceptional divisor the log discrepancy at coefficient
\(\theta\) is the average of those at \(0\) and \(2\theta\), and
is strictly positive because \((Z_X,D_0+D_\infty)\) is plt.
Hence \((Z_X,D_0+D_\infty+\theta\Xi)\) is plt. The lemma is thus proved.
\end{proof}

Lemma~\ref{finitgen} together with \cite{BCHM} implies that the section ring of $M$ is finitely generated. Now we can apply Lemma~\ref{lem:sectionimage} to $(Z_X, M)$.
Let $Z$ be the normalized section image and let $P$ be its ample
polarization. On a resolution $p:\widehat Z\to Z_X$, with induced
map $g:\widehat Z\to Z$, Lemma~\ref{lem:sectionimage} gives the Zariski decomposition
\begin{equation}\label{generatorcomparison}
 p^*M\sim_{\Q}g^*P+E_{\mathrm{fix}},\qquad E_{\mathrm{fix}}\geq0.
\end{equation}
Thus we have
\begin{equation}\label{movingcomparison}
 P^{2n+1}=\vol(M),\qquad
 \ep_{\rm mov}(M;z)=\ep(P;\Phi(z)),
\end{equation}
where \(\Phi:Z_X\dashrightarrow Z\) is the rational map defined by $|kM|$.

\subsection{The fibre polarization}\label{sec:fiber-polarization}
Fix a very general point \(y\in X\). We write \(Z_{X,y}=p_1^{-1}(y)\)
and denote by \(\pi_y:Z_{X,y}\to X\) the projection to the second
factor. After trivializing the line bundles from the first factor
at \(y\), we have
\[
 Z_{X,y}\simeq\mathbf P\bigl(\O_X\oplus\O_X(K_X)\bigr),
 \qquad
 M_y:=M|_{Z_{X,y}}\sim_{\Q}\pi_y^*L+q\xi_y,
 \qquad \xi_y=\O_{Z_{X,y}}(1).
\]
The pair \((Z_{X,y},\Delta_0|_{Z_{X,y}})\) is klt, and adjunction gives
\[
 K_{Z_{X,y}}+\Delta_0|_{Z_{X,y}}
 \sim_{\Q}\frac{r+1}{r^2}M_y.
\]
Thus the section ring of \(M_y\) is finitely generated by \cite{BCHM}.
As in Lemma~\ref{lem:sectionimage}, for every sufficiently divisible
\(k\) we write
\[
 \Phi_y:Z_{X,y}\dashrightarrow Z_y
\]
for the rational map defined by \(|kM_y|\), with \(Z_y\) the
normalisation of its image. Let \(P_y\) be the ample rational divisor
on \(Z_y\) such that \(kP_y\) is the pullback of the hyperplane class.
In particular, \(P_y^{n+1}=\vol(M_y)\).

The splitting of the bundle gives
\begin{equation}\label{isomsys}
 H^0(Z_{X,y},kM_y)
 =\bigoplus_{j=0}^{kq}
 u_1^{kq-j}u_2^j\,\pi_y^*H^0(X,kL+jK_X).
\end{equation}
Summing \eqref{eq:coefficient-count} over \(j\), dividing by
\(k^{n+1}/(n+1)!\), and letting first \(k\to\infty\) and then
\(\eta\downarrow0\), we obtain
\begin{equation}\label{fibervol}
 (n+1)q\vol(L)\le P_y^{n+1}
 \le (n+1)q(1+q/r)^n\vol(L)
 \le 2(n+1)q\varepsilon^n,
\end{equation}
where the last inequality holds for fixed \(q\) and sufficiently
small \(t\).
\medskip

We next compare degrees on \(Z_y\) with the restricted volumes needed
in Theorem~\ref{prop:83}. Let $\nu:X'\to X$ be a desingularisation which
resolves the base ideals of \(|kL|\) and \(|kL_q|\), where \(L_q=L+qK_X\).
Let $k N_0$ (resp. \(kN_q\)) be the free part of $\nu^* kL$ (resp. $\nu^* kL_q$).
We consider a covering family of curves on $X$ of general member $C_X$.
Let \(\Gamma\subset X'\) be the strict transform of $C_X$. We have
\begin{equation}
 \vol_{X\mid C_X}(K_X+tA_X)
 =\frac{\vol_{X\mid C_X}(L)}{r(t)}
 =\frac{N_0\cdot\Gamma}{r(t)}.
\end{equation}
As $r(t)\to +\infty$, to prove Theorem~\ref{prop:83}, it suffices to bound \(N_0\cdot\Gamma\) uniformly in \(t\).

We consider two subsystems
\[
 U_1=u_1^{kq}\pi_y^*H^0(X,kL),\qquad
 U_2=u_2^{kq}\pi_y^*H^0(X,kL_q).
\]
in  $H^0(Z_{X,y},kM_y)$ via the isomorphism \eqref{isomsys}.

Let \(F_0\subset Z_{X,y}\) be an irreducible subvariety which contains an open set where \(\Phi_y\) is an isomorphism onto its image, both
\(U_i\) are base point free, and \(\nu^{-1}\circ\pi_y\) is defined.
Choose a resolution \(F\to F_0\) on which \(\Phi_y|_{F_0}\) and
\((\nu^{-1}\circ\pi_y)|_{F_0}\) can be lifted to be morphisms
\[
 g:F\to Z_y,\qquad h:F\to X'.
\]
Set \(Q=g^*P_y\). Denote by \(B,B_1,B_2\) the fixed part
on \(F\) of the restricted linear system from \(|kM_y|,U_1,U_2\).
The full series has free part $kQ$. Removing the coordinate factors and the fixed parts of the coefficient series from $U_1$ and $U_2$ leaves \(kh^*N_0\) and \(kh^*N_q\).
Since all three linear systems belong to the same line bundle on \(F\), we have
\[
 kQ+B\sim kh^*N_0+B_1\sim kh^*N_q+B_2.
\]
and \(B_i\ge B\) for every $i$. Consequently,
\begin{equation}\label{eq:s27-powers}
 Q\sim_{\Q}h^*N_0+E_1,\qquad
 Q\sim_{\Q}h^*N_q+E_2,\qquad
 E_i=\frac{B_i-B}{k}\ge0 .
\end{equation}
In particular, if a curve \(C\subset F\) maps onto a curve $\Gamma \subset X'$ and
\(C\not\subset\Supp E_1\), the projection formula gives
\begin{equation}
 \deg(C\to\Gamma)\,N_0\cdot\Gamma
 = (Q-E_1)\cdot C
 \le Q\cdot C.
\end{equation}

\subsection{Proof of Theorem~\ref{prop:83}}
The goal is to construct curves of uniformly bounded genus and restricted \(L\)-volume.
Since \(L=r(t)(K_X+tA_X)\) and \(r(t)\to\infty\), a uniform bound with respect to $L$ will provide the required restricted-volume estimate.

The main ideas in the proof are as follows. The gap between the volume and the
Seshadri constant on the bundle gives two consecutive orders of
vanishing with a common base-locus component \(V\). The difference
between these orders gives a lower bound for the multiplicity
along \(V\), hence upper bounds for its degree and, by subadjunction,
its canonical degree. To obtain curves on \(X\), we project either
\(V\) itself or a component of a general fibre of one projection
via the other projection. Then we use Theorem~\ref{prop:signed} which constructs a big log adjoint on the said component.
Theorem~\ref{lem:boundedcurves} then applies, giving the degree estimates in either case.
\medskip

\noindent To begin with, we fix $q$ and $\delta$ as in Subsection~\ref{sec:curve-parameters},
and fix a sufficiently small rational $t>0$.

\medskip
\noindent\textbf{Step 1. Construct the centers and bound their degrees.}\label{sec:centreconstruction}
Take $k$ sufficiently large and divisible for the section rings of $M$,
$M_y$ and the coefficient series of $L$ and $L_q$, as in
Subsection~\ref{sec:fiber-polarization}.

By Theorem~\ref{thm:wronskian-section} and \eqref{movingcomparison},
we have \(\ep(P;x)\le2n+2\) at a very general point \(x\) of the image of the rational map $\Phi$.
Take \(\tau_i=2n+4+i\delta\), \(0\le i\le2n+1\).
The choice of \(q\) in \eqref{qchoice} and the volume comparisons
\eqref{volumebounds} and \eqref{movingcomparison} give
\[
 \tau_i\le \tau_{2n+1}
 <\left(\frac{(2n+1)!}{4(n!)^2}q\varepsilon^{2n}\right)^{1/(2n+1)}
 \le \bigl(\vol(M)\bigr)^{1/(2n+1)}
 = (P^{2n+1})^{1/(2n+1)}.
\]
Together with the Seshadri bound, this provides the conditions
required in Subsection~\ref{sec:centre-sources},
\[
 \ep(P;x)\le 2n+2<\tau_0<\cdots<\tau_{2n+1}
 <(P^{2n+1})^{1/(2n+1)}.
\]
Thus the jet kernels are nonzero by the volume bound, while the
Seshadri bound forces their base loci to have positive-dimensional
components through the mark. The construction of
Subsections~\ref{sec:centre-sources}--\ref{sec:movingcentre}
gives a general centre \(V\subset Z\) at consecutive levels.
Its strict transform \(V_0\subset Z_X\) meets the common open
off \(\Supp\Delta_0\), and these transforms cover a dense open.
The higher kernel has transverse multiplicity at least
\[
 h=h_{k,\delta}=\lceil k\tau_{i+1}\rceil-\lceil k\tau_i\rceil+1
   >k\delta .
\]
\medskip

\noindent\emph{Degree and adjunction estimates.}\label{sec:curveprojection}
Let \(\widetilde V\to V\) be a smooth resolution of the centre
\(V\subset Z\), and let \(P_V\) be the pullback of \(P|_V\).
Put \(d=\dim V\) and \(c=2n+1-d\). The base ideal of the higher
jet system has order at least \(h>k\delta\) along \(V\). Applying
\eqref{I:main} and \eqref{canonicalbound} with adjoint coefficient
\((r+1)/r^2\), we obtain
\begin{equation}\label{expanded:centreestimates}
 \begin{aligned}
  0<P_V^d
  &\le (k/h)^c P^{2n+1}
   \le \delta^{-c}P^{2n+1},\\
  K_{\widetilde V}\cdot P_V^{d-1}
  &\le \left(\frac{r+1}{r^2}+\frac{ck}{h}\right)P_V^d
   \le \left(\frac{r+1}{r^2}+\frac{c}{\delta}\right)P_V^d .
 \end{aligned}
\end{equation}
For fixed \(q\), \eqref{volumebounds} bounds \(P^{2n+1}\)
uniformly as \(t\downarrow0\).
\bigskip

\noindent\emph{Comparing with the polarization on \(X'\).}
Let \(\Phi:Z_X\dashrightarrow Z\) be the birational map to the
normalised image of the complete linear system \(|kM|\) on
\(Z_X\), for sufficiently divisible \(k\). Let \(V_0\subset Z_X\)
be the closure of the inverse image of \(V\) on the open set
where \(\Phi\) is an isomorphism.
Let $\widetilde V \to V$ be a birational modification such that
\(\rho:\widetilde V\to V_0\) is well defined and
the maps \(p_i|_{V_0}:V_0\to X\) lift to \(h_i:\widetilde V\to X'\).
Then we have
\[
 \nu\circ h_i=p_i|_{V_0}\circ\rho,\qquad i=1,2.
\]

To compare $P_V$ with $h_1^*N_0$, we fix a nonzero section $\sigma\in H^0(X,kL_q)$ and consider the subsystem
\begin{equation}\label{eq:one-projection-subsystem}
 u_2^{kq}\bigl(H^0(X,kL)\otimes\CC\sigma\bigr)
 \subset H^0(Z_X,kM).
\end{equation}
Note that a general centre $V$ intersects the locus where $u_2^{kq}p_2^*\sigma$ is
nonzero. On its resolution the restricted subsystem has free
part $kh_1^*N_0$, and the restricted full series has free part
$kP_V$ by \eqref{generatorcomparison}.  By the same argument as in \eqref{eq:s27-powers}, the fixed part of the restricted subsystem contains the fixed part of the restricted complete
series. Their difference is therefore effective and is
\(\Q\)-linearly equivalent to \(k(P_V-h_1^*N_0)\).
Thus we have
\begin{equation}\label{eq:ambient-projection-polarizations}
 P_V-h_i^*N_0\sim_{\Q} E_i^{\mathrm{amb}},\qquad
 E_i^{\mathrm{amb}}\ge0,\qquad i=1,2 .
\end{equation}

\medskip

\noindent\textbf{Step 2. Restricting the centres to a fibre.}
Let \(V_0\subset Z_X\) be the strict transform of a general centre
\(V\subset Z\), and put \(W_i=p_i(V_0)\) and
\(r_i=\dim V_0-\dim W_i\). If \(r_1=r_2=0\), both projections are
generically finite onto their images and we retain the whole centre.
Otherwise we may exchange the factors so that
$$   1\le r_1\le n. $$
Indeed, we can suppose without loss of generality that \(r_1>0\). The only case
to consider is \(r_1=n+1\). In this case, we have \(V_0=p_1^{-1}(W_1)\) by dimension. As \(V_0\subsetneq Z_X\), we have
\(W_1\subsetneq X\), whereas \(p_2(V_0)=X\). Hence
\(r_2=1+\dim W_1\in[1,n]\).

Let \(S\) parametrize the covering family of $V_0$. For $s\in S$, the corresponding subvariety is denoted by $V_{0,s}$.  For each general \(s\in S\), write \(x_s\in Z\) for the marked
point and \(\mathcal L_s\subset H^0(Z_X,kM)\) for the subsystem
corresponding to
\[
 H^0\!\left(Z,\O_Z(kP)\otimes\mathfrak m_{x_s}^{M_{i+1}}\right),
 \qquad M_{i+1}=\lceil k\tau_{i+1}\rceil .
\]
On a dense open subset of the incidence
\(\mathcal V_0=\{(s,z)\mid z\in V_{0,s}\}\), the projection
\(p_1|_{V_{0,s}}\) is smooth at \(z\) over the smooth locus of its
image, and the construction of the centre gives
\[
 \sqrt{(\mathfrak b_{\mathcal L_s})_z}=\II_{V_{0,s},z},
 \qquad
 (\mathfrak b_{\mathcal L_s})_z\subseteq\II_{V_{0,s},z}^{\,h},
 \qquad h=M_{i+1}-M_i+1>k\delta .
\]

Since the evaluation \((s,z)\mapsto z\) is dominant, the image of
this open subset contains a dense open subset of \(Z_X\). Thus,
for very general \(y\in X\) and general \(z\in Z_{X,y}=p_1^{-1}(y)\),
we may choose \(s\) satisfying the preceding conditions at \(z\).
We also take \(z\) outside \(\Supp(\Delta_0|_{Z_{X,y}})\), in the
open set where the map \(\Phi_y:Z_{X,y}\dashrightarrow Z_y\)
defined by \(|kM_y|\) is an isomorphism onto its image and both subsystems
\(U_1,U_2\) are base point free.

Let \(F_0\) be the component of \(V_{0,s}\cap Z_{X,y}\) through
\(z\). The intersection is smooth at \(z\), so this component
is unique there and
\[
 d_F:=\dim F_0=r_1,\qquad
 \II_{F_0,z}=(\II_{V_{0,s}}\O_{Z_{X,y}})_z.
\]
Let \(\mathcal L_y\) be the image of \(\mathcal L_s\) in
\(H^0(Z_{X,y},kM_y)\). Its base ideal is generated by the
restrictions of the generators of \(\mathfrak b_{\mathcal L_s}\).
Consequently,
\[
 \begin{aligned}
 \sqrt{(\mathfrak b_{\mathcal L_y})_z}&=\II_{F_0,z},\\
 (\mathfrak b_{\mathcal L_y})_z
   &=(\mathfrak b_{\mathcal L_s}\O_{Z_{X,y}})_z
     \subseteq\II_{F_0,z}^{\,h}.
 \end{aligned}
\]
Since \(d_F\le n<\dim Z_{X,y}\), the first equality also shows
that \(\mathcal L_y\ne0\).

Let \(F_y\subset Z_y\) be the closure of the image of \(F_0\)
under \(\Phi_y\). Near \(z\), the map \(\Phi_y\) is an isomorphism
and the fixed factor of \(|kM_y|\) is a unit. The two local
relations above therefore show that \(F_y\) is a component of
the base locus of the induced subsystem of \(|kP_y|\), with
vanishing order at least \(h\) along \(F_y\).

Now we choose a common resolution \(F\) of \(F_0\) and \(F_y\) such that the projection to \(X\) also lifts to \(X'\). Let \(Q\) be the
pullback of \(P_y|_{F_y}\) on $F$. Then \eqref{eq:s27-powers} holds on \(F\). Since \(\codim_{Z_y}F_y=n+1-d_F\), the degree and
adjunction estimates \eqref{I:main} and \eqref{canonicalbound} give
\begin{equation}\label{eq:fiber-centre-estimates}
 \begin{aligned}
  0<Q^{d_F}
  &\le \delta^{-(n+1-d_F)}P_y^{n+1},\\
  K_F\cdot Q^{d_F-1}
  &\le \alpha_{d_F}Q^{d_F},\qquad
  \alpha_{d_F}:=\frac{r+1}{r^2}+\frac{n+1-d_F}{\delta}.
 \end{aligned}
\end{equation}

As the above construction applies to a general point $z\in Z_{X,y}$, after a generically finite cover of the parameter space, we may therefore choose a family of components \(F_0\) whose evaluation dominates \(Z_{X,y}\). Composing with \(\pi_y:Z_{X,y}\to X\), we see that
their images cover a dense open subset of \(X\).
\medskip

\noindent\textbf{Step 3. Constructing curves by projection of the centres.}\label{sec:projectioncases} For a very general pair
$(V_0,z)$ of the covering incidence let
\[r_i:=\dim V_0-\dim p_i(V_0)\]
by the dimension of the fibre of the restriction $p_i|_{V_0}$. We introduce the following notations.

\noindent $\bullet$ If $r_1=r_2=0$, we will consider the whole centre $V_0$ and its first projection. In this case let
\(\Phi:Z_X\dashrightarrow Z\) be the map defined by \(\lvert kM\rvert\).
Then \(V=\overline{\Phi(V_0)}\subset Z\) is the centre of Step~1.
Take \(\Xi\) to be the common smooth model of \(V_0\) and \(V\)
chosen there, and let \(Q\) be the pullback of \(P|_V\).

\noindent $\bullet$ Otherwise order the factors as in Step~2 so that $1\le r_1\le n$,
put $y=p_1(z)$, and use the component $F_0$ of $V_0\cap Z_{X,y}$
through $z$, with the second projection $p_2|_{F_0}$. Let
\(\Phi_y:Z_{X,y}\dashrightarrow Z_y\) be the map defined by
\(\lvert kM_y\rvert\). Take \(\Xi\) to be the smooth model of
\(F_0\) chosen in Step~2, on which \(\Phi_y|_{F_0}\) induces
a morphism \(\Xi\to Z_y\), and let \(Q\) be the pullback of \(P_y\)
by this morphism.
\smallskip

\noindent In both cases, we denote by
$\pi:\Xi\to X$ the chosen projection. Its lift to the model
$\nu:X'\to X$ carrying $N_0$ is denoted by $h$, so $\pi=\nu\circ h$, as follows
\[
\begin{tikzcd}
  & X' \arrow[d, "\nu"] \\
  \Xi \arrow[ur, "h"] \arrow[r, "\pi"'] & X
\end{tikzcd}
\qquad \pi=\nu\circ h.
\]
Put $W=\pi(\Xi)$ and $d=\dim\Xi$. We seek curves on $h(\Xi)$
whose geometric genus and $N_0$-degree are bounded independently of $t$.
The comparison with $N_0$ is the same in both cases:
\[
 Q-h^*N_0\sim_{\Q} E,\quad E\ge0,
\]
by \eqref{eq:ambient-projection-polarizations} in the whole-centre case and
\eqref{eq:s27-powers} in the fibre case. Thus for a curve $C\subset\Xi$
mapping onto $\Gamma=h(C)$ and not contained in $\Supp E$, we have
\[
 N_0\cdot\Gamma\le h^*N_0\cdot C\le Q\cdot C .
\]

For the whole centre case, \eqref{expanded:centreestimates} bounds
both \(Q^d\) and \(K_\Xi\cdot Q^{d-1}/Q^d\) uniformly as
\(t\to 0\). For the fibre case, the same bounds follow from \eqref{eq:fiber-centre-estimates}. We use the same notation
on higher smooth models: for any birational morphism
$\mu:\widehat\Xi\to\Xi$, the projection formula gives
\[
 (\mu^*Q)^d=Q^d,\qquad
 K_{\widehat\Xi}\cdot(\mu^*Q)^{d-1}=K_\Xi\cdot Q^{d-1},
\]
since $K_{\widehat\Xi/\Xi}$ is exceptional.
\smallskip

\noindent Two things can happen:

\medskip
\noindent\textbf{1. Assume that $W\subsetneq X$.}
The point $p_1(z)$ on the whole centre, or $p_2(z)$ on the slice,
belongs to $W$ and is very general in $X$. Hence $W$ intersects the
isomorphism locus of $\nu$, and $h(\Xi)$ is its strict transform.
Let $\overline W\to h(\Xi)$ be a smooth projective resolution.
Over its isomorphism locus $h$ lifts to $\overline W$; resolving
the closure of the graph of this lift gives a morphism
$\bar\pi:\Xi\to\overline W$ on a higher smooth model of $\Xi$.

\begin{claim}\label{claim1}
We have $\dim W>0$, and therefore the canonical bundle $K_{\overline W}$ is big.
\end{claim}

\begin{proof}[Proof of the Claim]
It would be sufficient to show that $\dim W> 0$, and then use our hypothesis on subvarieties of $X$. This is what we do next, by analyzing a few cases.
\smallskip

\noindent $\bullet$ If the general fibre of $\pi$ is finite, then $\dim W=d>0$, equal to the dimension of centres, and our Claim is clear.
\smallskip

\noindent $\bullet$ Suppose that the general fibre of \(\pi:\Xi\to W\) has positive
dimension. Then the chosen centre is the fibre
component \(F_0\).
We denote by \(\pi_y\) the second projection \(p_2\) restricted to the whole fibre \(Z_{X,y}=p_1^{-1}(y)\).
For a general point \(x\in W\), the intersection
\(F_0\cap\pi_y^{-1}(x)\) is a positive-dimensional closed subset
of \(\pi_y^{-1}(x)\simeq\mathbf P^1\), hence is the entire fibre.
Taking the closure gives \(F_0=\pi_y^{-1}(W)\). In particular,
if \(w=\dim W\), then \(d=w+1\).

We need to evaluate the degree of the free part \(kQ\) on a general fibre
\(\ell=\pi_y^{-1}(x)\). The restriction of \(kM_y\) to \(\ell\)
has degree \(kq\), so it suffices to show that the restricted
linear system has no base points on \(\ell\). For this we use
\(U_1\) and \(U_2\), the two summands corresponding to the pure
powers of the fibre coordinates. Since \(W\) contains the very
general point \(p_2(z)\), a general \(x\in W\) lies outside the
base loci of both \(\lvert kL\rvert\) and \(\lvert kL_q\rvert\).
Choose sections \(s_0\) and \(s_q\) of these two systems with
\(s_0(x)\ne0\) and \(s_q(x)\ne0\). The sections
\[
 u_1^{kq}\pi_y^*s_0\in U_1,
 \qquad
 u_2^{kq}\pi_y^*s_q\in U_2
\]
restrict on \(\ell\) to nonzero multiples of \(u_1^{kq}\) and
\(u_2^{kq}\), respectively. Each is nonzero at the unique zero
of the other. Thus the complete system has no base points on
\(\ell\), and \(kQ\) has degree \(kq\) on the corresponding
general fibre of \(\Xi\to\overline W\).

If \(w=0\), the fibre is the entire centre and \(d=1\).
The centre estimate in codimension \(n\) then gives
\[
 q=\deg_{\Xi}Q
 \le \delta^{-n}P_y^{n+1}
 \le 2(n+1)q\varepsilon^n\delta^{-n}<q
\]
by \eqref{deltachoice}. We obtain a contradiction. Therefore $w>0$.
Since \(W\subsetneq X\)
contains a very general point of \(X\), the general-type
hypothesis gives bigness of \(K_{\overline W}\).
\end{proof}
\smallskip

\noindent By the claim, \(K_{\overline W}\) is big, and \eqref{eq:s27-powers} gives the
required comparison with \(h^*N_0\) in the fibre case; on the
whole centre we use \eqref{eq:ambient-projection-polarizations}. It remains to establish the following.

\begin{claim}\label{claim2}
The intersection number \(\bar\pi^*K_{\overline W}\cdot Q^{d-1}\) admits a bound independent of $t$.
\end{claim}

\begin{proof}[Proof of Claim~\ref{claim2}]
If \(\bar\pi\) is generically finite, then we have
\(\bar\pi^*K_{\overline W}\le K_\Xi\).
If \(\bar\pi\) is not generically finite, its general fibre is \(\ell\simeq\P^1\), and
we have \(Q\cdot\ell=q\). Hence
$K_\ell+(2/q)Q|_\ell\sim_{\Q}0$. Choose $m$ sufficiently divisible that $(2m/q)Q$ is base point free and equip it with a smooth semipositive metric. The fibrewise adjoint $mK_\ell+(2m/q)Q|_\ell$ has a nonzero section of finite $L^{2/m}$ norm. Over a general point this section extends locally by cohomology and base change, since the dimension is constantly one. The relative Bergman kernel theorem \cite[Theorem~0.1]{BPsub} gives pseudo-effectivity of $K_{\Xi/\overline W}+(2/q)Q$. In either case, putting $b_d=(r+1)/r^2+(2n+1-d)/\delta$ as a common upper bound for the ambient and slice coefficients, we obtain
\[
 \bar\pi^*K_{\overline W}\cdot Q^{d-1} \leq (K_{\Xi} + (2/q)Q) \cdot Q^{d-1}
 \le \left(b_d+\frac2q\right)Q^d.
\]
\end{proof}

Therefore the centre degree estimate bounds \(Q^d\) uniformly, and the
degree on a general fibre is at least \(1\) in the generically
finite case and equals \(q\) in the second case. By applying
Theorem~\ref{lem:boundedcurves} to
\(\Xi\to\overline W\to X'\), we obtained the required covering curves on the $W$.
As the marked centre varies, its image \(W\) forms a covering
family on \(X\). Since the curves constructed above cover a
general \(W\), their union contains the very general points of \(X\).
\medskip

\noindent\textbf{2. Assume that $W=X$.}
In this case we have $d=n$.  Hence $\pi:\Xi\to X$ is generically finite.
We will apply Theorem~\ref{lem:boundedcurves} on $\Xi$ with polarization $Q$.
It remains to construct a reduced SNC divisor $B$ such that $K_{\Xi}+B$ is big and $(K_{\Xi}+B)\cdot Q^{n-1}/Q^n$ is uniformly bounded. There are two possibilities.

\smallskip
\noindent\emph{Case 1: The slice case.}
Pull back the tautological quotient on
$Z_{X,y}=\P(\O_X\oplus\O_X(K_X))$ to $\Xi$ and denote its quotient
line bundle by $H$. Its components are sections
$u_1\in H^0(\Xi,H)$ and $u_2\in H^0(\Xi,H-\pi^*K_X)$.
Both are nonzero since $F_0$ contains the very general point $z$.
Their zero divisors $A_0$ and $A_\infty$ are disjoint. Taking their
difference and then the determinant of $d\pi$ gives
\begin{equation}\label{ramification:comparison}
 A_0-A_\infty\sim \pi^*K_X,\qquad K_{\Xi}\sim\pi^*K_X+R,\qquad R\geq0 .
\end{equation}
Take a resolution \(\Xi\) on which the generically finite map
\(f:\Xi\to X\) lifts to \(h:\Xi\to X'\), and on which
\(B=(A_0+A_\infty+R)_{\rm red}\) has simple normal crossings.
Here \(A_0=(u_1=0)\) and \(A_\infty=(u_2=0)\) are the pullbacks
of the coordinate divisors, and \(R\) is the ramification divisor
of \(f=\nu\circ h\). Since
\[
 A_0-A_\infty\sim f^*K_X,\qquad K_\Xi\sim f^*K_X+R,
\]
the divisor \(A_0-A_\infty+R\) represents \(K_\Xi\) and is
supported on \(B\). Thus \(K_\Xi+B\) is big by Theorem~\ref{prop:signed}.
\smallskip

We need to bound the degree of \(K_\Xi+B\). Note first that
\[
 B\le A_0+A_\infty+R\sim K_\Xi+2A_\infty.
\]
As we already have an upper bound for \(K_\Xi\cdot Q^{n-1}\), it remains to bound \(A_\infty\cdot Q^{n-1}\).

Every section of \(U_2\) contains the factor \(u_2^{kq}\), hence
vanishes along \(kqA_\infty\). To obtain a bound in terms of \(Q\),
we must check that this vanishing survives after removing the
fixed divisor of the full series. For this we use \(U_1\): along
\(A_\infty\), its coordinate factor \(u_1^{kq}\) is a unit, so
only its coefficient sections contribute to its fixed order.

For sufficiently divisible \(k\), write \(kG_0\) and \(kG_q\)
for the fixed divisors on \(X'\) of the pullbacks of \(|kL|\)
and \(|kL_q|\), respectively. We have
\[
 L_q+qtA_X=(1+q/r)L,\qquad G_q\ge(1+q/r)G_0\ge G_0.
\]
Indeed, in sufficiently divisible degree \(k\), multiplication
by a section of \(kqt\,\nu^*A_X\) nonvanishing at the generic
point of a prescribed prime divisor embeds the series of \(kL_q\)
in that of \(k(1+q/r)L\) without changing the order there.

Fix a component \(\Gamma\) of \(A_\infty\). For sufficiently
divisible \(k\), write \(k b_\Gamma\) for the multiplicity along
\(\Gamma\) of the fixed divisor of the full series on \(\Xi\). Since the full series contains \(U_1\), we have
\[
 b_\Gamma\le\operatorname{ord}_\Gamma h^*G_0
            \le\operatorname{ord}_\Gamma h^*G_q.
\]
Thus the coefficient sections of \(U_2\) alone already vanish to
the common fixed order. More precisely, for the divisor \(E_2\)
of \eqref{eq:s27-powers}, we obtain
\[
 \operatorname{ord}_\Gamma E_2
 =q\,\operatorname{ord}_\Gamma A_\infty
   +\operatorname{ord}_\Gamma h^*G_q-b_\Gamma
 \ge q\,\operatorname{ord}_\Gamma A_\infty.
\]
It follows that \(qA_\infty\le E_2\). Thanks to the nefness of \(h^*N_q\), we get
\[
 qA_\infty\cdot Q^{n-1}
 \le E_2\cdot Q^{n-1}
 =(Q-h^*N_q)\cdot Q^{n-1}\le Q^n.
\]
The required estimate now follows from adjunction for the centre:
\[
 (K_\Xi+B)\cdot Q^{n-1}
 \le (2K_\Xi+2A_\infty)\cdot Q^{n-1}
 \le (2\alpha_n+2/q)Q^n .
\]
\medskip

\noindent\emph{Case 2: The whole centre case}\label{sectiontransverse}
In this case, we have $r_1=r_2=0$ and both projections are onto $X$.
\begin{equation}\label{correspondence}
 p_1(V_0)=p_2(V_0)=X,\qquad \dim V_0=n.
\end{equation}
\label{sec:directcorrespondences}
Resolve the incidence family together with its maps to the section image
and to $X'$. After a parameter change and restriction to a smooth open
subset $S$, write $p:\mathcal U\to S$ for the resulting smooth family
of models of the centres, and let
$e:\mathcal U\to Z_X$ be evaluation. Set $e_i=p_i\circ e$.
For a general $s\in S$, write $\Xi=p^{-1}(s)$ and
$\rho_i=e_i|_{\Xi}$.  We have
\begin{equation}\label{eq:correspondence-ramification}
 K_{\Xi}\sim\rho_i^*K_X+R_i
\end{equation}
for some ramification divisor $R_i\ge 0$.

Take $\eta\in T_sS$ and a local lift $\widetilde\eta$ under $dp$. Set
\[
 \sigma_i(\eta) :=\widetilde\eta-
 (d\rho_i)^{-1}de_i(\widetilde\eta).
\]
This formula on the regular locus of $d\rho_i$ gives the
unique lift satisfying $dp\,\sigma_i(\eta)=\eta$ and
$de_i\,\sigma_i(\eta)=0$. It extends meromorphically with poles
bounded by $R_i$. Set $R:=R_1+R_2$. Then the
difference $\sigma_1(\eta)-\sigma_2(\eta)$ defines
\begin{equation}\label{eq:correspondence-tangent}
 T_sS\longrightarrow H^0(\Xi,T_{\Xi}\otimes\O_{\Xi}(R)),\qquad
 \eta\longmapsto\sigma_1(\eta)-\sigma_2(\eta).
\end{equation}

Now we show that the restriction
$$H^0(\Xi,T_{\Xi}\otimes\O_{\Xi}(R)) \to (T_{\Xi}\otimes\O_{\Xi}(R))_x$$
is surjective at a generic point $x\in \Xi$.
In fact, let $x\in \Xi$ be a point such that both $d\rho_i$ are invertible and
$d(e_1,e_2)$ is surjective. Let $v\in T_x\Xi$. Choose
$u\in T_x\mathcal U$ with $de_1(u)=0$ and $de_2(u)=d\rho_2(v)$. Then $u$ and $u-v$ are the respective lifts of $dp(u)$, so their difference is $v$. Thus the sections constructed in \eqref{eq:correspondence-tangent} span $T_x\Xi$ at $x$.

Wedging $n$ sections whose values at $x$ are independent gives a nonzero section $s\in H^0(\Xi,nR-K_\Xi)$. Set $D=\Div(s)$. Then
\begin{equation}\label{eq:correspondence-signed}
 K_{\Xi} \sim nR-D .
\end{equation}
Set $B_0=(R+D)_{\rm red}$. Since $B_0\le R+D$, \eqref{eq:correspondence-signed} and pseudo-effectivity of each $\rho_i^*K_X$ give
\begin{equation}\label{eq:correspondence-degree}
 (K_\Xi+B_0)\cdot Q^{n-1}
 \le (n+1)R\cdot Q^{n-1}
 \le 2(n+1)K_\Xi\cdot Q^{n-1}
 \le \frac{2(n+1)(n+2)}{\delta}Q^n .
\end{equation}
For the last inequality use \eqref{expanded:centreestimates} in
codimension $n+1$ and $(r+1)/r^2\le1/\delta$.

Let $\mu:\widehat\Xi\to\Xi$ be a log resolution of $B_0$ and let $B$ be
the reduced union of its strict transform and the exceptional primes.
Then $n\mu^*R-\mu^*D+K_{\widehat\Xi/\Xi}$ represents $K_{\widehat\Xi}$
and is supported on $B$. Theorem~\ref{prop:signed} makes
$K_{\widehat\Xi}+B$ big, and its degree against $(\mu^*Q)^{n-1}$
equals the left-hand side of \eqref{eq:correspondence-degree}.
Theorem~\ref{lem:boundedcurves} now gives covering curves on $\Xi$ of bounded
genus and $Q$-degree in both constructions with $W=X$. A general
curve maps under $h$ to a curve in $X'$ of at most the same geometric
genus and of $N_0$-degree at most its $Q$-degree.

\medskip

\noindent\textbf{Step 4. Choose covering families and let the restricted volumes tend to zero.}
For fixed $t$ the curves just constructed cover very general points of $X'$ and have uniformly bounded geometric genus and $N_0$-degree. Stratify the countably many Hilbert schemes of integral curves by geometric genus, using generic flatness and simultaneous normalisation on a dense open followed by Noetherian induction. The degree against the fixed rational divisor $N_0$ is constant on each connected stratum. If no such stratum dominated $X'$, the closures of their evaluation images would form a countable collection of proper closed subsets. Choose the original incidence point so that its relevant projection lifts outside their union. The corresponding irreducible projected centre then lies in none of them, yet a dense open subset of it is covered by the bounded curves. This contradicts uncountability over $\mathbb C$. We may take an irreducible family in this stratum. A general member $\Gamma$ maps birationally to its image $\Gamma_X$ on $X$.
In sufficiently divisible degrees, since the fixed factor can be removed and the section map is birational along a general curve, we know that the restricted volume of $L$ is computed by $N_0$. Thus the restricted-volume formula gives
\begin{equation}\label{expanded:normalizeddegree}
 \vol_{X\mid\Gamma_X}(K_X+tA_X)
 =\frac{1}{r(t)}N_0\cdot\Gamma=O(\frac{1}{r(t)}).
\end{equation}
Together with the uniform genus bound, this proves Theorem~\ref{prop:83}.
\hfill$\square$

\section{Non-vanishing theorem}\label{sec:general-nonvanishing}
In this section, we prove the non-vanishing theorem stated in the introduction. To begin with, we first consider the following case.

\begin{thm}\label{dichotomy}
Let $X$ be a projective manifold of dimension $n\geq1$ with $K_X$ pseudo-effective.
Assume that every proper positive-dimensional subvariety through a very general point of $X$ is of general type after resolution and that good log minimal models exist for projective log canonical pairs of dimension $\leq n-1$ with real boundary and pseudo-effective adjoint.
Then either $K_X$ is big or $\nu(K_X)=0$.
\end{thm}

\begin{proof}
We suppose by contradiction that $0<\nu(K_X)<n$. We first show that $\kappa(X)\geq 0$. If $q(X)>0$, Subsection~\ref{sec:nonvanishing} provides a pluricanonical section. If $q(X)=0$, we fix an ample line bundle $A_X$. Theorem~\ref{prop:83} gives the covering families required by Theorem~\ref{thm:small-moving-degree}. Applying the latter theorem, we obtain $\kappa(X)\geq 0$ and $K_X\equiv D$ for some effective rational divisor $D$.

Since $\nu(K_X)>0$, Corollary~\ref{lem:effective-canonical-bigness} implies that $K_X$ is big, contradicting $\nu(K_X)<n$.
\end{proof}

\begin{proof}[Proof of Theorem~\ref{non-vanishing}]

Theorem~\ref{dichotomy} gives non-vanishing under the hypothesis on
subvarieties of general type. In Subsection~\ref{sec:nonvanishing},
we proved that $\kappa(X)\geq 0$ whenever $q(X)>0$. It remains to
treat the case in which $q(X)=0$ and there is a covering family of
proper positive-dimensional subvarieties whose general member is
not of general type after resolution. We follow the argument in
\cite[Proposition~F.3]{source2}.
\medskip

Let $V$ be a generic member of the covering family, and let
$\widetilde{V}$ be a desingularisation of $V$. Then
$K_{\widetilde{V}}$ is pseudo-effective, and the assumption on the
existence of good minimal models in lower dimensions implies that
$\widetilde{V}$ has a good minimal model. Since the general member
is not of general type after resolution, we have $0\leq \kappa(\widetilde{V})<\dim V$.
The general Iitaka fiber $G$ of $\widetilde{V}$ has positive dimension
and satisfies $\kappa(G)=0$. After shrinking the parameter space,
the relative pluricanonical map gives a covering family of Iitaka
fibers $G$. By slicing the parameter space of this family and
resolving as in Proposition~\ref{prop:web}, we obtain the diagram
\[
\begin{array}{ccc}
Y & \xrightarrow{e} & X \\[4pt]
\big\downarrow{\scriptstyle \rho} & & \\[4pt]
H & &
\end{array}
\]
where $e$ is the generically finite evaluation map and the general
fiber of $\rho$ is $G$. Let $R_e$ be the ramification divisor of $e$.
We next apply Proposition~\ref{prop:web} to this family. On a smooth birational
model $\widehat{X}$ of $X$, we obtain a quotient
\[
p\colon\widehat{X}\longrightarrow B
\]
whose general fibers are generated by chains of members of the
family of $\rho$. There are two cases.
\medskip

\noindent\textbf{Case 1 ($\dim B=0$).}
Let $T$ be a closed positive current in the class $c_1(K_X)$.
For almost every fiber $G$ of $\rho$, the restriction $(e^*T)|_G$
is well defined and positive, and
\[
(e^*T)|_G+[R_e|_G]\in c_1(K_G).
\]
By lower dimensional assumption, $G$ has a good minimal model with torsion canonical
class, and every positive current in the class $c_1(K_G)$ is supported
on the zero locus of the canonical $\mathbb{Q}$-section of $K_G$.
Let $s_G\in H^0(G,mK_G)$ be a nonzero section for some sufficiently
divisible $m$. The preceding argument shows that, for almost every
fiber $G$ of $\rho$,
\[
0\leq (e^*T)|_G
\leq (e^*T)|_G+[R_e|_G]
=\frac{1}{m}[\operatorname{div}(s_G)].
\]
In particular, $(e^*T)|_G$ vanishes on $G\setminus\{s_G=0\}$.
By Corollary~\ref{lem:hessian}, $T$ annihilates the vertical
directions of $p$ on a Zariski open subset of $X$. Since $B$ is a
point, $T$ vanishes on a dense Zariski open subset of $X$. The support
theorem then gives
\[
T=\sum_i a_i[D_i]
\]
for some prime divisors $D_i$ and real numbers $a_i\geq 0$.
Since $[T]=c_1(K_X)$, the coefficients in the cohomological equality
can be chosen to be nonnegative rational numbers. Thus
$\kappa(X)\geq 0$.
\medskip

\noindent\textbf{Case 2 ($\dim B\geq 1$).}
Let $F$ be a general fiber of $p$. Then $0<\dim F<\dim X$, and
$K_F=K_{\widehat{X}}|_F$ is pseudo-effective. By assumption, $F$ has
a good minimal model. We claim that
\begin{equation}\label{kodzero}
\kappa(F)=0.
\end{equation}
Let $s_1,s_2\in H^0(F,mK_F)$ be nonzero sections. For a general web
member $G$ mapping into $F$, pulling back the sections along the
evaluation map and multiplying by the $m$-th power of the
ramification section gives two sections of $H^0(G,mK_G)$.
Since $\kappa(G)=0$, we have
\[
(e^*s_1)|_G=c_G \cdot (e^*s_2)|_G
\]
for some constant $c_G$. The ratio $s_1/s_2$ is therefore constant
along each general web member and hence along the chains that
generate $F$. Thus $s_1/s_2$ is constant on $F$, proving the claim.

Since $F$ has a good minimal model, \eqref{kodzero} implies that $\nu(K_F)=0$.
By applying \cite[Corollary~4.5]{GL13} to $p$, the existence of a good minimal
model on $\widehat{X}$ reduces to the existence of a good minimal model
for a klt adjoint bundle on a birational model of $B$. Applying the
lower dimensional assumption to the base $B$, \cite[Corollary~4.5]{GL13} gives $\kappa(X)\geq 0$.
\end{proof}

\end{document}